\documentclass[reqno]{amsart}
\usepackage{amsfonts}
\usepackage{amsmath}
\usepackage{amssymb}
\usepackage{mathtools}
\usepackage[hidelinks]{hyperref}

\newtheorem{theorem}{Theorem}[section]
\theoremstyle{plain}

\newtheorem{corollary}[theorem]{Corollary}

\newtheorem{definition}[theorem]{Definition}
\newtheorem{example}[theorem]{Example}

\newtheorem{lemma}[theorem]{Lemma}

\newtheorem{proposition}[theorem]{Proposition}
\newtheorem{remark}[theorem]{Remark}

\numberwithin{equation}{section}
\newcommand{\func}[1]{\operatorname{#1}}
\begin{document}
\title[Gromov--Hausdorff limits of substitution graphs]{Gromov--Hausdorff
limits of substitution graphs defined by infinite words}
\author{Qingcheng Zeng}
\address{School of Mathematical Sciences, Beihang University, Beijing
100083, P. R. China}
\email{qczeng@buaa.edu.cn}
\thanks{}

\begin{abstract}
In recursive graph constructions, the choice of attachment vertices can
affect the limiting geometry of the graphs.\ We study substitution graphs in
which the choice of root may vary from level to level.\ To ensure
compatibility across levels, we take the successive prefixes of an infinite
word as roots.\ We characterize Gromov--Hausdorff convergence of the
normalized graphs by an arithmetic condition on the positions at which this
word differs from its first letter.\ When the graph diameters grow
exponentially, we determine from the control word alone the least modulus
for which the normalized graphs converge along every residue class.\ The
convergence is exponentially fast, and the limits along distinct residue
classes are nonisometric but bi-Lipschitz equivalent compact real trees.\
Our approach combines a spectral analysis of the distance recursion with a
geometric decomposition of these trees.\ We obtain explicit formulas for
their Hausdorff, box and spectral dimensions, each of which is independent
of the residue class. Each limit tree has finite critical Hausdorff measure, which is 
positive if and only if the control word is nonrecurrent and the
root of the limit tree is nonperiodic under the map induced by
the left shift. 
\end{abstract}

\maketitle


\section{Introduction}

Several classical fractals arise as Gromov--Hausdorff (GH) limits of finite
graphs with rescaled shortest-path metrics. The standard approximations to
the Sierpi\'{n}ski gasket start with the boundary graph of a unit
equilateral triangle. The graph at level $n+1$ is the union of three copies
of the graph at level $n$, each scaled by a factor of $1/2$ about a
different corner of the initial triangle. The copies at any two corners meet
at the midpoint of the side joining them. With edges of length $2^{-n}$ at
level $n,$ the vertex sets converge in GH to the Sierpi\'{n}ski gasket with
its intrinsic path metric \cite{LLL21}.

The Sierpi\'{n}ski gasket also occurs as a limit of normalized vertex
substitutions \cite{PV03}. In Previte's construction \cite{Previte98}, the
replacement graph $H$ is symmetric about its $k$ boundary vertices. At each
step, every vertex of degree $k$ is replaced by a copy of $H$, with its
incident edges attached to distinct boundary vertices of the copy. For
finite initial graphs, Previte \cite{Previte98} characterized when the
resulting sequence of diameter-normalized graphs converges in GH. When
several replacement graphs are allowed, the degree of each replaceable
vertex determines which graph is used. In this setting, Previte et al. \cite%
{PPV07} gave sufficient conditions for GH convergence, and Previte \cite%
{Previte07} computed the Hausdorff and box dimensions of the limit spaces. 

Iterated function systems \cite{Hutchinson81} have also inspired
constructions of self-similar graphs by edge substitutions. In the
construction of Xi et al.~\cite{Xi17}, a copy of a fixed graph with two
marked vertices $A,B$ replaces each directed edge $u\rightarrow v,$ with $A$
identified with $u$ and $B$ with $v.$ Ye and Xi \cite{YX19} obtained a
self-similar scaling limit for a class of substitution networks. Li, Yu and
Xi \cite{LYX18} allowed the replacement graph to depend on the colour of the
edge. Neroli \cite{Neroli24} formulated such substitutions as
(deterministic) iterated graph systems. In the irreducible case, Neroli \cite%
{Neroli24} gave an explicit formula for the common Hausdorff and box
dimensions of their GH scaling limit. For a class of reducible systems, Li,
Hu and Britz \cite{LHB26} determined which edges generate cells of positive
diameter in the GH limit.

Edge replacements also arise in the study of diffusion. Hambly and Kumagai 
\cite{HK10} constructed a diffusion on the scaling limit of the critical
percolation cluster in the diamond hierarchical lattice. The lattice itself
is generated by an edge iterated graph system that replaces each edge with
two parallel paths of length two. For a class of such systems, Neroli \cite%
{Neroli26} proved that suitably rescaled simple random walks converge in
distribution to a diffusion on the limit space.

Let $G=(\Sigma ,E)$ be a finite connected simple graph with $q:=|\Sigma
|\geq 2$. For a rooted graph $(L,o)$, we write $G\circ (L,o)$ for the rooted
product in the sense of Godsil and McKay~\cite{GM78}. It is obtained by
taking a separate copy of $(L,o)$ for each $a\in \Sigma $ and identifying
its root with $a$. Bapat et al.~\cite{BEGDCG18} used this product to model
qubit connectivity in modular quantum computers.

We keep the base graph $G$ fixed and allow the choice of root in the second
factor to depend on the level. Write $\mathbb{N}:=\{1,2,\ldots \}$ and give $%
\Omega :=\Sigma ^{\mathbb{N}}$ the product topology induced by the discrete
topology on $\Sigma $. Set $V_{n}:=\Sigma ^{n}$ for $n\geq 0$ with $\Sigma
^{0}:=\{\varnothing \}$, where $\varnothing $ is the empty word. Write $%
\Sigma ^{\ast }:=\bigcup_{n\geq 0}V_{n}.$ We denote concatenation by
juxtaposition and the length of a finite word $u$ by $\left\vert
u\right\vert $. For distinct $x,y\in \Sigma ^{\ast }\cup \Omega ,$ let $%
x\wedge y$ denote their longest common prefix. For $x\in \Omega $, let $\pi
_{n}x:=x_{1}\cdots x_{n}$ for $n\geq 1$ and $\pi _{0}x:=\varnothing $. For a
nonempty finite word $u=u_{1}\cdots u_{n}\in V_{n},$ set $%
(u)^{-}:=u_{1}\cdots u_{n-1},$ with $u^{-}=\varnothing $ when $n=1.$

For $n\geq 0,$ consider the projection $V_{n+1}\longrightarrow V_{n}$ given
by $u\longmapsto u^{-}.$ Its fibre over $u$ is $u\Sigma :=\{ub:b\in \Sigma
\},$ which induces a copy of $G$ in the graph at level $n+1$ defined below.
We require the roots $r_{n}\in V_{n}$ to be compatible with these
projections, that is, $r_{n+1}\in r_{n}\Sigma $ for $n\geq 0.$ The map $%
\omega \longmapsto (\pi _{n}\omega )_{n\geq 0}$ is a bijection from $\Omega $
onto the set of compatible root sequences.

\begin{definition}
\label{def:substitution} Fix $\omega \in \Omega $ and set $r_{n}^{\omega
}:=\pi _{n}\omega $ for $n\geq 0$. Let $G_{0}^{\omega }$ be the graph on the
single vertex $\varnothing $. The \emph{substitution graphs} induced by $%
\omega $ are defined recursively by 
\begin{equation*}
G_{n+1}^{\omega }:=G\circ (G_{n}^{\omega },r_{n}^{\omega })\text{, }n\geq 0.
\end{equation*}
\end{definition}

The infinite word $\omega $ in Definition \ref{def:substitution} is called a 
\emph{control word}. We identify the vertex set $\Sigma \times V_{n}$ of $%
G_{n+1}^{\omega }$ with $V_{n+1}$ via $(a,x)\mapsto ax$. The copies indexed
by distinct $a,b\in \Sigma $ are joined exactly when $\{a,b\}\in E$, in
which case their unique connecting edge is $\{ar_{n}^{\omega
},br_{n}^{\omega }\}$.

Give every edge of $G_{n}^{\omega }$ unit length and let $d_{n}^{\omega }$
denote the shortest-path metric on $V_{n}$. Thus $d_{0}^{\omega }=0$ and $%
d_{1}^{\omega }=d_{G}$, where $d_{G}$ is the graph distance on $G$. For $%
n\geq 1$, define the diameter and the diameter-normalized space by 
\begin{equation*}
\Delta _{n}^{\omega }:=\max_{u,v\in V_{n}}d_{n}^{\omega }(u,v),\text{\ }%
\mathsf{X}_{n}^{\omega }:=\left( V_{n},(\Delta _{n}^{\omega
})^{-1}d_{n}^{\omega }\right) .
\end{equation*}

The author, Xue and Zeng~\cite{ZXZ26} introduced these graphs for arbitrary $%
\omega \in \Omega $. Assuming that $\omega _{j}\neq \omega _{1}$ for all $%
j\geq 2$, they obtained a scaling limit under the normalization $%
2^{-n}d_{n}^{\omega }$. Here we study the normalized spaces $\mathsf{X}%
_{n}^{\omega }$ without this restriction on $\omega $, which excludes all
periodic words.

Write $v^{\infty }$ for the infinite repetition of a nonempty finite word $v$%
. For a constant control word $\omega =a^{\infty }$, the graphs $%
G_{n}^{\omega }$ are the hierarchical powers of $(G,a)$ and their diameters
grow linearly in $n$ \cite{BCDF09}.

\begin{figure}[tbph]
\includegraphics[width=0.9\textwidth]{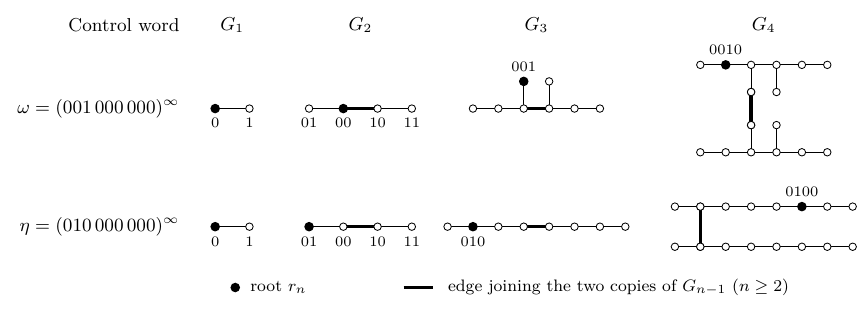}
\caption{The first four levels for $\protect\omega $ (top) and $\protect\eta 
$ (bottom) in (\protect\ref{eq:nine-words}).}
\label{fig1}
\end{figure}

To see how a shift affects the choice of roots, take $G=K_{2}$ on $\{0,1\}$
and consider the word $\omega $ of period nine and its left shift $\eta $,
given by 
\begin{equation}
\omega =(001\,000\,000)^{\infty },\text{\ }\eta =\sigma \omega
=(010\,000\,000)^{\infty },  \label{eq:nine-words}
\end{equation}%
where $\sigma (x_{1}x_{2}\cdots ):=x_{2}x_{3}\cdots $ denotes the left shift
on $\Omega $. As Fig. \ref{fig1} shows, both words give the path $%
01-00-10-11 $ at level two. To form level three, $\omega $ selects the
interior vertex $00$ in each copy of the path, while $\eta $ selects the
endpoint $01.$ Both diameter sequences grow exponentially in $n$ (Example %
\ref{ex:period-nine-shift}).

More generally, for every control word $\omega \in \Omega ,$ the limit 
\begin{equation*}
\lambda _{\omega }:=\lim_{n\rightarrow \infty }(\Delta _{n}^{\omega })^{1/n}
\end{equation*}%
exists, belongs to $[1,2]$ and is independent of the choice of the initial
graph $G$ (Proposition~\ref{lem:growth})$.$ Our first result describes the
subsequential GH limits of $\mathsf{X}_{n}^{\omega }$ in the case of
exponential growth.

\begin{theorem}
\label{thm:phase-limits}Suppose that $\lambda _{\omega }>1$. There exist an
integer $H_{\omega }\geq 1$ and a number $\theta _{\omega }\in (0,1)$ such
that, for every initial graph $G$ on $\Sigma $ and every $s\in \{0,\ldots
,H_{\omega }-1\}$, there is a compact real tree $Y_{s}^{\omega }$ of
diameter one satisfying 
\begin{equation*}
d_{\mathrm{GH}}(\mathsf{X}_{n}^{\omega },Y_{s}^{\omega })=O(\theta _{\omega
}^{n})\text{ as }n\rightarrow \infty \text{ with }n\equiv s\text{ }(\func{mod%
}H_{\omega }).
\end{equation*}
\end{theorem}

For a fixed initial graph $G,$ we call the trees $Y_{s}^{\omega }$ the \emph{%
phase limits}$.$\ Every subsequential GH limit is isometric to some $%
Y_{s}^{\omega }$. To determine which indices yield isometric limits, we use
the positions at which a word differs from its first letter.

For $v\in \Omega ,$ set 
\begin{equation*}
\mathfrak{g}(v):=\gcd \{i\geq 1:v_{i}\neq v_{1}\},
\end{equation*}%
with the convention that $\gcd \emptyset =0.$ If $m:=\mathfrak{g}(v)>1,$
then $v_{i}=v_{1}$ whenever $m\nmid i.$ Thus $v$ is determined by $v_{1}$, $%
m $ and $(v_{mj})_{j\geq 1}.$

Starting with $v^{(0)}:=\omega ,$ write $m_{i}:=\mathfrak{g}(v^{(i)})$ and
set 
\begin{equation*}
v^{(i+1)}:=(v_{m_{i}j}^{(i)})_{j\geq 1}\text{ whenever }m_{i}>1.
\end{equation*}%
If $\lambda _{\omega }>1,$ Lemma~\ref{lem:period-termination} gives a least $%
\ell \geq 0$ such that $m_{\ell }=1$. Let%
\begin{equation}
p_{\omega }:=\prod_{i=0}^{\ell -1}m_{i},  \label{eq:least-phase-index}
\end{equation}%
where the empty product is one.

\begin{theorem}
\label{thm:phase-classification} If $\lambda _{\omega }>1$, then $p_{\omega
}\mid H_{\omega }$. Moreover, for every initial graph $G$ and $s,j\in
\{0,\ldots ,H_{\omega }-1\}$, 
\begin{equation*}
Y_{s}^{\omega }\cong Y_{j}^{\omega }\Longleftrightarrow s\equiv j\text{ }(%
\func{mod}p_{\omega }).
\end{equation*}%
In particular, $(\mathsf{X}_{n}^{\omega })$ has exactly $p_{\omega }$
subsequential GH limits up to isometry.
\end{theorem}

Here $\cong $ denotes isometry. For $\lambda _{\omega }>1$, the phase limits
are mutually isometric precisely when $p_{\omega }=1$, or equivalently when $%
\mathfrak{g}(\omega )=1$. The following criterion applies to every control
word and also characterizes uniform convergence of the distances under the
prefix maps.

\begin{theorem}
\label{thm:main}For every initial graph $G$ on $\Sigma $ and every $\omega
\in \Omega $, the following are equivalent.

\begin{enumerate}
\item $(\mathsf{X}_{n}^{\omega })$ converges in GH.

\item The functions $(x,y)\mapsto (\Delta _{n}^{\omega })^{-1}d_{n}^{\omega
}(\pi _{n}x,\pi _{n}y)$ converge uniformly on $\Omega ^{2}$.

\item $\mathfrak{g}(\omega )=1$.
\end{enumerate}

If these conditions hold, then $\lambda _{\omega }>1$.
\end{theorem}

For the words in (\ref{eq:nine-words}), the positions at which the letter
differs from the first are $3,12,21,\ldots $ for $\omega $ and $%
2,11,20,\ldots $ for $\eta $. Hence $\mathfrak{g}(\omega )=3$ and $\mathfrak{%
g}(\eta )=1$. For $\tau :=(\omega _{3j})_{j\geq 1}=(100)^{\infty },$ since $%
\tau _{2}=\tau _{3}\neq \tau _{1}$, we have $\mathfrak{g}(\tau )=1$ and
hence $p_{\omega }=3$. By Theorems \ref{thm:phase-classification} and \ref%
{thm:main}, $(\mathsf{X}_{n}^{\omega })$ has three pairwise nonisometric
subsequential GH limits, whereas $(\mathsf{X}_{n}^{\eta })$ converges in GH.

When $G$ is a tree, condition~(2) of Theorem~\ref{thm:main} can be expressed
in terms of commute times of simple random walk. For $u,v\in V_{n}$, let $%
C_{n}^{\omega }(u,v)$ denote the expected number of steps to reach $v$ from $%
u$ and return to $u$, with the convention that $C_{n}^{\omega }(u,u):=0$.
Since the rooted product of two trees is a tree, $G_{n}^{\omega }$ is a tree
with $q^{n}-1$ edges. With unit edge resistances, the effective resistance
between $u$ and $v$ equals $d_{n}^{\omega }(u,v).$ The commute-time identity 
\cite[Theorem~2.1]{CRRST96} therefore gives 
\begin{equation*}
\frac{C_{n}^{\omega }(\pi _{n}x,\pi _{n}y)}{2(q^{n}-1)\Delta _{n}^{\omega }}=%
\frac{d_{n}^{\omega }(\pi _{n}x,\pi _{n}y)}{\Delta _{n}^{\omega }}\text{ for 
}x,y\in \Omega ,\text{ }n\geq 1.
\end{equation*}%
Thus the normalized commute times converge uniformly on $\Omega ^{2}$ if and
only if $\mathfrak{g}(\omega )=1$.

The same normalized distances determine the two-point connection
probabilities for bond percolation on these trees. Fix $t>0,$ and retain
each edge of $G_{n}^{\omega }$ independently with probability $\exp
(-t/\Delta _{n}^{\omega })$ for each $n\geq 1$. Two vertices $u$ and $v$
remain connected, denoted by $u\leftrightarrow v$, precisely when every edge
on their unique path is retained. Hence 
\begin{equation*}
\mathbb{P}(\pi _{n}x\leftrightarrow \pi _{n}y)=\exp \left( -t\frac{%
d_{n}^{\omega }(\pi _{n}x,\pi _{n}y)}{\Delta _{n}^{\omega }}\right) \text{
for }x,y\in \Omega ,\text{ }n\geq 1.
\end{equation*}%
In particular, vertices at distance $\Delta _{n}^{\omega }$ remain connected
with probability $e^{-t}$ at every level. Uniform convergence of the
two-point connection probabilities on $\Omega ^{2}$ is therefore equivalent
to that of the normalized commute times.

The three pairwise nonisometric limits for $\omega $ in (\ref{eq:nine-words}%
) are bi-Lipschitz equivalent. More generally, for every $\omega $ with $%
\lambda _{\omega }>1$, all phase limits are bi-Lipschitz equivalent by
Proposition~\ref{fib:phasezeros}.

The substitution rule induces a graph-directed structure on the phase limits
(cf.~\cite{MW88,EG99}). After a suitable rescaling of the phase metrics,
each phase limit is the union of $q$ copies of the preceding phase limit,
each scaled by $\lambda _{\omega }^{-1}$ (see (\ref{eq:phasecopy}) and (\ref%
{eq:tree-copies})). For related results on bi-Lipschitz equivalence, see
Xiong and Xi~\cite{XX09} for dust-like graph-directed sets and Ruan, Wang
and Xi~\cite{RWX14} for self-similar sets with touching structures.

The Hausdorff and box dimensions of each phase limit coincide with the
similarity dimension of this system. To study Hausdorff measure at this
dimension, we realize the phase limits on a common quotient of $\Omega .$
Suppose that $\lambda _{\omega }>1$. By Corollary~\ref{cor:phase-average},
the limit 
\begin{equation*}
\overline{\rho }_{\omega }(x,y):=\lim_{N\rightarrow \infty }\frac{1}{N}%
\sum_{n=1}^{N}\frac{d_{n}^{\omega }(\pi _{n}x,\pi _{n}y)}{\lambda _{\omega
}^{n}}
\end{equation*}%
exists uniformly on $\Omega ^{2}$ and defines a nonzero continuous
pseudometric on $\Omega $. Set 
\begin{equation*}
\widehat{\rho }_{\omega }:=\frac{\overline{\rho }_{\omega }}{\max_{\Omega
^{2}}\overline{\rho }_{\omega }}.
\end{equation*}%
Let $(\mathcal{T}_{\omega },d_{\omega })$ be the metric quotient of $(\Omega
,\widehat{\rho }_{\omega })$ with the quotient map $\kappa _{\omega }\colon
\Omega \rightarrow \mathcal{T}_{\omega }.$ Write $o_{\omega }:=\kappa
_{\omega }(\omega )$.

The space $(\mathcal{T}_{\omega },d_{\omega })$ is a compact real tree of
diameter one. For each $a\in \Sigma $, the map $\kappa _{\omega
}(x)\longmapsto \kappa _{\omega }(ax)$ is a similarity of ratio $\lambda
_{\omega }^{-1}$. All phase limits can be realized on $\mathcal{T}_{\omega }$
with metrics bi-Lipschitz equivalent to $d_{\omega }$. When $\mathfrak{g}%
(\omega )=1$, the limits in conditions~(1) and~(2) of Theorem~\ref{thm:main}
are $(\mathcal{T}_{\omega },d_{\omega })$ and $\widehat{\rho }_{\omega }$,
respectively.

We call $\omega $ \emph{recurrent} if each of its finite prefixes occurs
again at a positive shift. We call the root $o_{\omega }$ \emph{periodic} if 
$\kappa _{\omega }(\sigma ^{k}\omega )=o_{\omega }$ for some $k\geq 1.$

Write $\dim _{\mathrm{H}}$, $\underline{\dim }_{\mathrm{B}}$ and $\overline{%
\dim }_{\mathrm{B}}$ for Hausdorff, lower box and upper box dimension,
respectively. When the two box dimensions agree, we denote their common
value by $\dim _{\mathrm{B}}$. We write $\mathcal{H}^{t}$ for $t$%
-dimensional Hausdorff measure.

\begin{theorem}
\label{thm:dimensions} Suppose that $\lambda _{\omega }>1$ and write $%
s_{\omega }:=\log q/\log \lambda _{\omega }$. Then every subsequential GH
limit $Y$ of $(\mathsf{X}_{n}^{\omega })$ satisfies 
\begin{equation*}
\dim _{\mathrm{H}}Y=\dim _{\mathrm{B}}Y=s_{\omega },\text{ }\mathcal{H}%
^{s_{\omega }}(Y)<\infty .
\end{equation*}%
Moreover, $\mathcal{H}^{s_{\omega }}(Y)>0$ if and only if $\omega $ is
nonrecurrent and $o_{\omega }$ is nonperiodic.
\end{theorem}

Since $|V_{n}|=q^{n}$, the common dimension $s_{\omega }$ is the limit of $%
\log |V_{n}|/\log \Delta _{n}^{\omega }$.

We equip $\mathcal{T}_{\omega }$ with the probability measure $\mu :=(\kappa
_{\omega })_{\ast }\nu $, where $\nu $ is the uniform Bernoulli measure on $%
\Omega $. By Corollary~\ref{cor:phase-spectrum}, all phase limits have the
same spectral dimension with respect to $\mu $, given by 
\begin{equation*}
d_{\mathrm{sp}}=\frac{2s_{\omega }}{1+s_{\omega }}=\frac{2\log q}{\log
(q\lambda _{\omega })}.
\end{equation*}%
Kigami~\cite{Kigami94} obtained the same relation for a class of
postcritically finite self-similar sets equipped with the effective
resistance metric and the corresponding normalized Hausdorff measure. For
the words in (\ref{eq:nine-words}), the shift from $\omega $ to $\eta $
strictly decreases both the Hausdorff and the spectral dimensions (Example~%
\ref{ex:period-nine-shift}).

Bartholdi and Grigorchuk~\cite{BG00} described several families of level
Schreier graphs by substitution rules and studied their GH limits. For the
groups $K(w,v)$ studied by Bartholdi and Nekrashevych~\cite{BN08}, word
reversal transforms Bondarenko's recursion for the level Schreier graphs~%
\cite{Bondarenko04} into our substitution rule (Proposition~\ref%
{sch:reversal}). The comparison of $K(00,01)$ and $K(0100,01)$ shows that
changing only a finite prefix of $\omega $ can double both $p_{\omega }$ and 
$s_{\omega }$ without changing $\mathfrak{g}(\omega )$ (Example~\ref%
{ex:equal-dimension-phases}). For each of these two words, we use Tiozzo's
formula~\cite{Tiozzo16} to identify $\log \lambda _{\omega }$ with the core
entropy at a rational external angle in the quadratic family (Remark~\ref%
{rem:core-entropy}).

\section{Preliminaries}

\label{sec:preliminaries}

\subsection{Metric spaces and real trees}

\label{sec:definitions}

For background on metric geometry and real trees, we refer to \cite{BBI01}
and \cite{Evans08}, respectively. All compact metric spaces below are
nonempty. A metric space is \emph{nontrivial} if it contains at least two
points. For a metric space $(X,d_{X})$, write $B_{X}(x,r):=\{y\in
X:d_{X}(x,y)<r\}$ for $x\in X$ and $r>0$. For each nonempty $A\subset X$,
define $\func{diam}(A,d_{X}):=\sup_{x,y\in A}d_{X}(x,y).$ We write $\func{%
diam}A$ when the metric is clear from the context. Let $(X,d_{X}),(Y,d_{Y})$
be metric spaces. A map $\varphi :(X,d_{X})\hookrightarrow (Y,d_{Y})$ is an 
\emph{isometric embedding} if $d_{Y}(\varphi x,\varphi y)=d_{X}(x,y)$ for
all $x,y\in X$. An \emph{isometry} is a surjective isometric embedding. For $%
L\geq 0$, a map $f:(X,d_{X})\rightarrow (Y,d_{Y})$ is called $L$-\emph{%
Lipschitz} if $d_{Y}(fx,fy)\leq Ld_{X}(x,y)$ for all $x,y\in X$. Two metric
spaces are \emph{bi-Lipschitz equivalent} if there is a Lipschitz bijection
between them with Lipschitz inverse. Two metrics $d_{1},d_{2}$ on the same
set are \emph{bi-Lipschitz equivalent} if $cd_{1}\leq d_{2}\leq Cd_{1}$ for
some $0<c\leq C<\infty $.

For nonempty compact subsets $A,B\subset X$, the \emph{Hausdorff distance}
between $A$ and $B$ is 
\begin{equation*}
d_{\mathrm{H}}^{X}(A,B)=\max \left\{ \sup_{a\in A}\inf_{b\in
B}d_{X}(a,b),\sup_{b\in B}\inf_{a\in A}d_{X}(a,b)\right\} .
\end{equation*}%
We also write $\mathrm{dist}(A,B):=\inf \{d_{X}(a,b):a\in A,$ $b\in B\}.$

The \emph{Gromov--Hausdorff distance} between compact metric spaces $X,Y$ is
defined by%
\begin{equation*}
d_{\mathrm{GH}}(X,Y)=\inf_{Z,\varphi ,\psi }d_{\mathrm{H}}^{Z}(\varphi
(X),\psi (Y)),
\end{equation*}%
where the infimum is taken over all isometric embeddings $\varphi
:X\hookrightarrow Z$ and $\psi :Y\hookrightarrow Z$ into some common metric
space $(Z,d_{Z}).$ We say that $X_{n}$ converges to $X$ in GH if $d_{\mathrm{%
GH}}(X_{n},X)\rightarrow 0$ as $n\longrightarrow \infty .$\ A \emph{%
correspondence} between metric spaces $X$ and $Y$ is a subset $\mathcal{R}%
\subset X\times Y$ whose coordinate projections are surjective. Its \emph{%
distortion} is defined by 
\begin{equation*}
\func{dis}\mathcal{R}:=\sup_{(x,y),(x^{\prime },y^{\prime })\in \mathcal{R}%
}|d_{X}(x,x^{\prime })-d_{Y}(y,y^{\prime })|.
\end{equation*}%
The Gromov--Hausdorff distance is a metric on the isometry classes of
compact metric spaces. For every correspondence $\mathcal{R}$\ between
compact metric spaces $X$ and $Y,$ 
\begin{equation}
d_{\mathrm{GH}}(X,Y)\leq \tfrac{1}{2}\func{dis}\mathcal{R}.
\label{s4:correspondence}
\end{equation}%
Both facts follow from \cite[Theorems~1 and~3]{Memoli13}.

A \emph{pseudometric} satisfies the metric axioms except that distinct
points may have distance zero. Given a pseudometric $\delta $ on $X$, define 
$x\sim y$ if and only if $\delta (x,y)=0$. Set $Y:=X/{\sim }$ and let $\pi
:X\rightarrow Y$ be the quotient map. The \emph{metric quotient} of $%
(X,\delta )$ is $(Y,d_{Y})$, where $d_{Y}(\pi x,\pi y):=\delta (x,y)$ for
all $x,y\in X.$

For a finite word $u=u_{1}\cdots u_{m}$, its \emph{cylinder} is $[u]=\{x\in
\Omega :\pi _{m}x=u\}$. Cylinders form a basis for the topology of $\Omega $%
. A word $x\in \Omega $ is \emph{eventually periodic} if $\sigma
^{m+p}x=\sigma ^{m}x$ for some $m\geq 0$ and $p\geq 1$, and \emph{periodic}
if this holds with $m=0$.

An \emph{arc} is a subset homeomorphic to $[0,1]$. A \emph{real tree} is a
metric space in which any two distinct points are joined by a unique arc,
and this arc is isometric to a real interval. In a real tree $K$, write $%
[x,y]$ for the arc joining $x$ to $y$, and set $[x,x]:=\{x\}$, $%
(x,y):=[x,y]\setminus \{x,y\}.$ A \emph{subtree} is a nonempty closed
connected subset of $K$. Every connected subset $A$ of $K$ is \emph{convex},
i.e., $[x,y]\subset A$ for all $x,y\in A.$ An arc or subtree is \emph{%
nondegenerate} if it contains at least two points. For a nonempty subset $%
F\subset K$, its \emph{convex hull} is $\func{hull}F:=\bigcup_{x,y\in
F}[x,y].$ We write $\overline{\func{hull}}F$ for its closure, the smallest
closed subtree containing $F$. A real tree is \emph{finite} if it is the
convex hull of finitely many points. The \emph{order} of a point is the
number of connected components of its complement. A \emph{leaf} has order
one, and a \emph{branch point} has order at least three. If $F$ is finite,
every leaf of $\func{hull}F$ belongs to $F$, since a point of this hull
outside $F$ lies in the interior of one of its arcs.

A pseudometric $\delta $ on a set $I$ satisfies the \emph{four-point
condition} if 
\begin{equation*}
\delta (i,j)+\delta (k,l)\leq \max \{\delta (i,k)+\delta (j,l),\delta
(i,l)+\delta (j,k)\}\text{ for all }i,j,k,l\in I.
\end{equation*}%
Equivalently, the maximum of the three paired sums is attained at least
twice.

\begin{lemma}[\protect\cite{Evans08}]
\label{lem:treecriterion} A connected metric space satisfying the four-point
condition is a real tree.
\end{lemma}

A map $f:(X,d_{X})\rightarrow (Y,d_{Y})$ is a \emph{similarity} of ratio $%
r>0 $ if $d_{Y}(fx,fy)=rd_{X}(x,y)$ for all $x,y\in X$.

The following estimate will be used in Proposition~\ref{prop:phases}\ and
Lemma \ref{bone:gap}.

\begin{lemma}
\label{lem:period-gap} Let $\delta $ be a nonzero pseudometric on $\mathbb{Z}%
_{\geq 0}$. Suppose that for some $\varrho >1$ and all $0\leq i<j$, 
\begin{equation}
\varrho \delta (i,j)\in \{\delta (i+1,j+1),\delta (0,i+1)+\delta (0,j+1)\}.
\label{eq:shift-alternatives}
\end{equation}%
Then $\delta (0,1)>0$. If $\delta (0,p)=0$ for some $p\geq 1$, then $\varrho
^{p-1}\geq 2$.
\end{lemma}

\begin{proof}
By the triangle inequality, $\delta (i+1,j+1)\leq \varrho \delta (i,j)$. If $%
\delta (0,1)=0$, then $\delta (i,i+1)=0$ for all $i\geq 0$, which
contradicts $\delta \neq 0$.

Suppose that $\delta (0,p)=0$ and let $m$ be the least positive integer with 
$\delta (0,m)=0$. Then $2\leq m\leq p$ and $\delta (i,i+m)=0$ for all $i\geq
0$. Thus $\delta $ is $m$-periodic in each variable. Take $1\leq j<m$ such
that 
\begin{equation*}
c:=\delta (0,j)=\min_{1\leq a<m}\delta (0,a)>0.
\end{equation*}%
Since $\delta (m,m+j)=c<\varrho ^{m}c$, there exists a least $0\leq k<m$
such that 
\begin{equation*}
\delta (k+1,k+j+1)<\varrho \delta (k,k+j).
\end{equation*}%
By (\ref{eq:shift-alternatives}), the right-hand side equals $\delta
(0,k+1)+\delta (0,k+j+1)$. Both summands are positive, since otherwise the
triangle inequality would be an equality. In particular $k+1<m$, and by
periodicity we obtain 
\begin{equation*}
2c\leq \delta (0,k+1)+\delta (0,k+j+1)=\varrho ^{k+1}c\leq \varrho ^{p-1}c.%
\qedhere
\end{equation*}
\end{proof}

\subsection{Distances and diameter growth}

Fix $\omega \in \Omega $. We suppress the dependence on $\omega $ when no
confusion arises. In particular, we omit the superscript $\omega $ from $%
G_{n}^{\omega },d_{n}^{\omega },r_{n}^{\omega },\Delta _{n}^{\omega }$ and $%
\mathsf{X}_{n}^{\omega }$, and write $\lambda :=\lambda _{\omega }$.

Let $u,v\in V_{n}$ be distinct, and write $h:=\left\vert u\wedge
v\right\vert .$ Then $\{u,v\}\in E(G_{n})$ if and only if 
\begin{equation}
\{u_{h+1},v_{h+1}\}\in E,\text{ }u_{h+1+j}=v_{h+1+j}=\omega _{j}\text{ for }%
1\leq j\leq n-h-1.  \label{eq:first-mismatch-edge}
\end{equation}%
In fact, by Definition \ref{def:substitution}, the prefixes of $u$ and $v$
of length $h+1$ are adjacent in $G_{h+1}$ precisely when $%
\{u_{h+1},v_{h+1}\}\in E.$ For $1\leq j\leq n-h-1,$ the prefixes of $u$ and $%
v$ of length $h+1+j$ are adjacent in $G_{h+1+j}$ precisely when their
prefixes of length $h+j$ are adjacent in $G_{h+j}$ and $u_{h+1+j}=v_{h+1+j}=%
\omega _{j}.$

By Definition~\ref{def:substitution}, for each $n\geq 0$ and $a\in \Sigma $,
the map $u\mapsto au$ identifies $G_{n}$ with the subgraph of $G_{n+1}$
induced by $aV_{n}$. Since $G$ is connected, it follows by induction that
every $G_{n}$ is connected.

\begin{lemma}
For $n\geq 0$, $a,b\in \Sigma $, and $u,v\in V_{n}$, one has 
\begin{equation}
d_{n+1}(au,bv)=%
\begin{cases}
d_{n}(u,v), & a=b, \\ 
d_{n}(u,r_{n})+d_{G}(a,b)+d_{n}(r_{n},v), & a\neq b.%
\end{cases}
\label{eq:split}
\end{equation}
\end{lemma}

\begin{proof}
Every edge with exactly one endpoint in $aV_{n}$ has that endpoint at $%
ar_{n} $. Since a shortest path has no repeated vertices, a shortest path
between two vertices of $aV_{n}$ cannot leave $aV_{n}$. By the above graph
isomorphism $u\mapsto au$, it follows that $d_{n+1}(au,av)=d_{n}(u,v).$

The projection $cz\mapsto c$ sends each edge of $G_{n+1}$ to a vertex or an
edge of $G,$ while the map $c\mapsto cr_{n}$ lifts each edge of $G$ to an
edge of $G_{n+1}$. Hence $d_{n+1}(ar_{n},br_{n})=d_{G}(a,b)$. If $a\neq b$,
every shortest path from $au$ to $bv$ passes through $ar_{n}$ and $br_{n}$
in that order. It follows that $%
d_{n+1}(au,bv)=d_{n}(u,r_{n})+d_{G}(a,b)+d_{n}(r_{n},v),$ which proves (\ref%
{eq:split}).
\end{proof}

For integers $n,i,j\geq 0$, let 
\begin{equation*}
v_{n}(i):=\pi _{n}(\sigma ^{i}\omega ),\text{\ }%
D_{n}(i,j):=d_{n}(v_{n}(i),v_{n}(j)),
\end{equation*}%
where $v_{0}(i)=\varnothing $ and $D_{0}(i,j)=0$. Set 
\begin{equation*}
B_{n}:=1+D_{n-1}(0,1)\text{ for }n\geq 1,\text{\ }\Delta _{0}:=0.
\end{equation*}%
Let $\mathcal{P}:=\{(i,j):0\leq i<j\}$. Define a directed graph $\mathcal{G}%
:=\mathcal{G}_{\omega }$ with vertex set $\mathcal{P}$ whose directed edges
are 
\begin{equation}
\begin{aligned} (i,j)&\longrightarrow(i+1,j+1) &&\text{if
}\omega_{i+1}=\omega_{j+1},\\ (i,j)&\longrightarrow(0,i+1),\
(i,j)\longrightarrow(0,j+1) &&\text{if }\omega_{i+1}\ne\omega_{j+1}.
\end{aligned}  \label{eq:transitions}
\end{equation}%
Under the change of indices $(i,j)\mapsto (i+1,j+1)$, the edge rule in (\ref%
{eq:transitions}) is a special case of Tiozzo's construction of directed
graphs~\cite{Tiozzo16} (see Remark~\ref{rem:core-entropy}).

Write $\ell ^{\infty }(\mathcal{P})$ for the space of bounded complex-valued
functions on $\mathcal{P}$, with norm 
\begin{equation*}
\Vert F\Vert _{\infty }:=\sup_{(i,j)\in \mathcal{P}}|F(i,j)|,\text{ }F\in
\ell ^{\infty }(\mathcal{P}).
\end{equation*}%
For a bounded operator $\mathcal{B}$ on $\ell ^{\infty }(\mathcal{P})$,
write $\Vert \mathcal{B}\Vert :=\sup_{\Vert F\Vert _{\infty }\leq 1}\Vert 
\mathcal{B}F\Vert _{\infty }$. The edges in (\ref{eq:transitions}) define
the adjacency operator $\mathcal{A}$ of $\mathcal{G}$ by%
\begin{equation*}
(\mathcal{A}F)(v):=\sum_{v\rightarrow w}F(w),\text{ }v\in \mathcal{P}.
\end{equation*}%
The operator $\mathcal{A}$ is positive, with $\Vert \mathcal{A}\Vert \leq 2$%
. Unless otherwise stated, convergence in $\ell ^{\infty }(\mathcal{P})$ is
understood in the supremum norm.

Write $\mathbf{1}$ for the constant-one function and $\mathbf{1}_{S}$ for
the characteristic function of a set $S$. For $v\in \mathcal{P}$ and $m\geq
0,$ $(\mathcal{A}^{m}\mathbf{1})(v)$ counts the directed walks of length $m$
starting at $v.$ Define $b_{\omega }(i,j):=d_{G}(\omega _{i+1},\omega
_{j+1}) $ for $(i,j)\in \mathcal{P}$, and define $\epsilon _{n}:=\max_{u\in
V_{n}}d_{n}(r_{n},u)$ for $n\geq 0.$ We also write $D_{n}$ for its
restriction to $\mathcal{P}$. Then $D_{n}\in \ell ^{\infty }(\mathcal{P})$
since $0\leq D_{n}\leq \Delta _{n}$. Applying (\ref{eq:split}) to $%
v_{n+1}(i),v_{n+1}(j),$ one has $D_{n+1}=\mathcal{A}D_{n}+b_{\omega }$. It
follows from $D_{0}=0$ that 
\begin{equation}
D_{n}=\sum_{m=0}^{n-1}\mathcal{A}^{m}b_{\omega }\text{ for }n\geq 0.
\label{eq:Drec}
\end{equation}

To estimate $D_{n}$ and $\Delta _{n}$, we compare the substitution graphs
with those obtained from a complete initial graph. Let $K_{\Sigma }$ be the
complete graph on $\Sigma $, and let $(G_{n}^{\ast })_{n\geq 0}$ be the
substitution graph sequence with initial graph $G_{1}^{\ast }=K_{\Sigma }$
and the same control word $\omega $. Write $d_{n}^{\ast }$ for its
shortest-path distance with $d_{0}^{\ast }=0$. In particular, $%
d_{K_\Sigma}(a,b)=d_1^*(a,b)=\mathbf{1}_{\{a\ne b\}}$ for $a,b\in\Sigma$.
The vertex sets $V_{n}$, roots $r_{n}$ and vertices $v_{n}(i)$ are
unchanged. We write $D_{n}^{\ast },\Delta _{n}^{\ast },\epsilon _{n}^{\ast
},B_{n}^{\ast }$ for the counterparts of $D_{n},\Delta _{n},\epsilon
_{n},B_{n}$, respectively, associated with the graph sequence $(G_{n}^{\ast
})_{n\geq 0}$.

The directed graph $\mathcal{G}$ and its adjacency operator $\mathcal{A}$\
depend only on $\omega $. For the complete initial graph, the function
corresponding to $b_{\omega }$ is 
\begin{equation*}
b_{\omega }^{\ast }(i,j)=d_{1}^{\ast }(\omega _{i+1},\omega _{j+1})=\mathbf{1%
}_{\{\omega _{i+1}\neq \omega _{j+1}\}}.
\end{equation*}%
By the definition of $\mathcal{A}$, we have $\mathcal{A}\mathbf{1}=\mathbf{1}%
+b_{\omega }^{\ast }$. Using (\ref{eq:Drec}) we have 
\begin{equation}
\mathcal{A}^{n}\mathbf{1}=\mathbf{1}+\sum_{m=0}^{n-1}\mathcal{A}%
^{m}b_{\omega }^{\ast }=\mathbf{1}+D_{n}^{\ast }\text{\ for }n\geq 0.
\label{eq:Aone}
\end{equation}

For positive sequences, $a_{n}\asymp b_{n}$ means $cb_{n}\leq a_{n}\leq
Cb_{n}$ for constants $c,C>0$ independent of $n$. We write $a_{n}=O(b_{n})$
if $|a_{n}|\leq C|b_{n}|$ for all sufficiently large $n$, and $%
a_{n}=o(b_{n}) $ if $a_{n}/b_{n}\rightarrow 0$. Let $C_{0}:=\max_{a\in
\Sigma }d_{G}(\omega _{1},a),$\ $C_{1}:=\func{diam}(\Sigma ,d_{G}).$

\begin{lemma}
\label{lem:diam}For $n\geq 1$, we have%
\begin{equation}
\epsilon _{n}=\sum_{j=1}^{n}(B_{j}-1)+nC_{0},\text{\ }\Delta _{n}=2\epsilon
_{n-1}+C_{1},  \label{eq:diam}
\end{equation}%
Moreover, $B_{n}$ is nondecreasing, and $d_{n}^{\ast }\leq d_{n}\leq
C_{1}d_{n}^{\ast }$ on $V_{n}\times V_{n},$\ and $\Delta _{n}\asymp
\sum_{j=1}^{n}B_{j}$ with comparison constants depending only on $G$.
\end{lemma}

\begin{proof}
Since $r_{n}=\omega _{1}v_{n-1}(1)$, by (\ref{eq:split}) we have 
\begin{eqnarray*}
\max_{x\notin \omega _{1}\Sigma ^{n-1}}d_{n}(r_{n},x)
&=&D_{n-1}(0,1)+C_{0}+\epsilon _{n-1}, \\
\max_{x\in \omega _{1}\Sigma ^{n-1}}d_{n}(r_{n},x) &\leq
&D_{n-1}(0,1)+\epsilon _{n-1}.
\end{eqnarray*}%
It follows that $\epsilon _{n}=\epsilon _{n-1}+B_{n}-1+C_{0}.$ Summing the
recursion gives the first identity in (\ref{eq:diam}). By (\ref{eq:split}),
one has 
\begin{equation*}
\Delta _{n}=\max \{\Delta _{n-1},2\epsilon _{n-1}+C_{1}\}=2\epsilon
_{n-1}+C_{1},
\end{equation*}%
since $\Delta _{n-1}\leq 2\epsilon _{n-1}$.

By the positivity of $\mathcal{A}$ and (\ref{eq:Drec}), we have 
\begin{equation*}
B_{n+1}-B_{n}=\left( \mathcal{A}^{n-1}b_{\omega }\right) (0,1)\geq 0.
\end{equation*}%
On $\Sigma \times \Sigma $ we have $d_{K_{\Sigma }}\leq d_{G}\leq
C_{1}d_{K_{\Sigma }}.$ Using (\ref{eq:split}) inductively one has $%
d_{n}^{\ast }\leq d_{n}\leq C_{1}d_{n}^{\ast }$ on $V_{n}\times V_{n}.$ In
particular, $D_{n}^{\ast }\leq D_{n}\leq C_{1}D_{n}^{\ast }.$

Since $1\leq C_{0}\leq C_{1}$ and $B_{j}\geq 1$, the first identity in (\ref%
{eq:diam}) gives $\sum_{j=1}^{n}B_{j}\leq \epsilon _{n}\leq
C_{0}\sum_{j=1}^{n}B_{j}.$ Note that $B_{n}\leq 1+\epsilon _{n-1}$. It
follows that 
\begin{equation*}
\sum_{j=1}^{n}B_{j}\leq 2\epsilon _{n-1}+1\leq \Delta _{n}=2\epsilon
_{n-1}+C_{1}\leq 2C_{1}\sum_{j=1}^{n}B_{j}.\qedhere
\end{equation*}
\end{proof}

\begin{proposition}
\label{lem:growth}The following limits exist and are equal: 
\begin{equation*}
\lambda =\lim_{n\rightarrow \infty }\Vert \mathcal{A}^{n}\Vert
^{1/n}=\lim_{n\rightarrow \infty }B_{n}^{1/n}=\lim_{n\rightarrow \infty
}\Delta _{n}^{1/n}\in \lbrack 1,2].
\end{equation*}%
In particular, $\lambda $ depends only on $\omega $.
\end{proposition}

\begin{proof}
Since $\mathcal{A}$ is positive, it follows that $\Vert \mathcal{A}^{n}\Vert
=\Vert \mathcal{A}^{n}\mathbf{1}\Vert _{\infty }$ and $1\leq \Vert \mathcal{A%
}^{n}\Vert \leq 2^{n}.$ Moreover, we have $\Vert \mathcal{A}^{n+m}\Vert \leq
\Vert \mathcal{A}^{n}\Vert \Vert \mathcal{A}^{m}\Vert .$ Thus by Fekete's
lemma, we obtain%
\begin{equation}
\lim_{n\rightarrow \infty }\Vert \mathcal{A}^{n}\Vert ^{1/n}=\inf_{m\geq
1}\Vert \mathcal{A}^{m}\Vert ^{1/m}\in \lbrack 1,2].  \label{eq:A-inf}
\end{equation}

For $K_{\Sigma }$, Lemma\ \ref{lem:diam} gives $\Delta _{n}^{\ast
}=2\sum_{j=1}^{n-1}B_{j}^{\ast }+1$. Thus (\ref{eq:Aone}) and monotonicity
of $B_{n}^{\ast }$ imply 
\begin{equation*}
B_{n+1}^{\ast }\leq \Vert \mathcal{A}^{n}\Vert \leq 1+\Delta _{n}^{\ast
}\leq 2nB_{n}^{\ast }\leq 2nB_{n+1}^{\ast }\text{ for }n\geq 1.
\end{equation*}%
Hence $(B_{n}^{\ast })^{1/n}$ converges to the limit in (\ref{eq:A-inf}).
Finally, Lemma\ \ref{lem:diam} and the definition of $B_{n}$ give $%
B_{n}^{\ast }\leq B_{n}\leq C_{1}B_{n}^{\ast }$, $B_{n}\leq \Delta _{n}\leq
2C_{1}nB_{n}.$ Therefore 
\begin{equation*}
\lim_{n\rightarrow \infty }\Vert \mathcal{A}^{n}\Vert
^{1/n}=\lim_{n\rightarrow \infty }B_{n}^{1/n}=\lim_{n\rightarrow \infty
}\Delta _{n}^{1/n}=\lambda .
\end{equation*}%
Since $\mathcal{A}$ depends only on $\omega $, so does $\lambda $.
\end{proof}

\begin{proposition}
\label{de:lambda2}We have%
\begin{equation*}
\lambda =2\Longleftrightarrow \omega _{k}\neq \omega _{1}\text{ for every }%
k\geq 2.
\end{equation*}
\end{proposition}

\begin{proof}
Suppose that $\omega _{k}\neq \omega _{1}$ for every $k\geq 2$. Every vertex 
$(0,j)$ with $j\geq 1$ has two out-neighbors, both of the form $(0,l)$ with $%
l\geq 1$. Hence exactly $2^{n}$ directed walks of length $n$ start at $(0,1)$%
, and 
\begin{equation*}
2^{n}=(\mathcal{A}^{n}\mathbf{1})(0,1)\leq \left\Vert \mathcal{A}%
^{n}\right\Vert \leq 2^{n}
\end{equation*}%
Proposition \ref{lem:growth} then gives $\lambda =2$.

Conversely, suppose that $\omega _{k}=\omega _{1}$ for some $k\geq 2$. From
any vertex $(i,j)$ of out-degree $2,$ follow the edge to $(0,i+1).$ If $%
(0,i+1)$ also has out-degree $2,$ follow the edge to $(0,1).$ From $(0,1)$,
follow the edges $(0,t)\rightarrow (0,t+1)$ until a vertex of out-degree $1$
is reached. Since $(0,k-1)$ has out-degree $1$, every vertex admits a
directed walk of length $m\leq k$ ending at a vertex of out-degree $1$.

Set $L:=k+1$. Fix $(i,j)$ and take a directed walk of length $m\leq k$
starting at $(i,j)$ and ending at a vertex of out-degree $1$. This walk has
at most $2^{L-m-1}$ extensions to length $L$, while each of the other length-%
$m$ walks has at most $2^{L-m}$ extensions. Consequently, 
\begin{equation*}
(\mathcal{A}^{L}\mathbf{1})(i,j)\leq
(2^{m}-1)2^{L-m}+2^{L-m-1}=2^{L}-2^{L-m-1}\leq 2^{L}-1.
\end{equation*}%
Taking the supremum over $(i,j)$ and using the infimum formula (\ref%
{eq:A-inf}) from the proof of Proposition \ref{lem:growth}, we obtain 
\begin{equation*}
\lambda \leq \Vert \mathcal{A}^{L}\Vert ^{1/L}\leq (2^{L}-1)^{1/L}<2.\qedhere
\end{equation*}
\end{proof}

\subsection{The case \texorpdfstring{$\lambda=1$}{λ = 1}}

\begin{lemma}
\label{s2:separated}For any $n>m\geq 1$, there exists a family of vertices $%
\{x_{u}\}_{u\in \Sigma ^{m}}$ with $x_{u}\in u\Sigma ^{n-m}$ such that 
\begin{equation}
\frac{d_{n}(x_{u},x_{w})}{\Delta _{n}}\geq 1-2m(C_{0}+1)\frac{B_{n}}{\Delta
_{n}}\text{ for all distinct }u,w\in \Sigma ^{m}.  \label{s2:separation}
\end{equation}
\end{lemma}

\begin{proof}
Set $N:=n-m$ and $V_{n,u}:=u\Sigma ^{N}$ for $u\in \Sigma ^{m}.$ Repeated
application of (\ref{eq:split}) shows that the subgraph induced by $V_{n,u}$
is an isometric copy of $G_{N}$.

Let $\{x,y\}$ be an edge of $G_{n}$ with $x\in V_{n,u}$ and $y\notin
V_{n,u}. $ Since $x$ and $y$ have different prefixes of length $m$, their
first differing position is $h+1$ for some $0\leq h<m$. By (\ref%
{eq:first-mismatch-edge}), we have $x_{m+1}\cdots x_{n}=\omega _{m-h}\cdots
\omega _{n-h-1}=v_{N}(m-h-1).$ Hence $x=uv_{N}(m-h-1),$ and every edge
leaving $V_{n,u}$ has its endpoint in $V_{n,u}$ among the vertices 
\begin{equation}
\{uv_{N}(i):0\leq i<m\}.  \label{s2:attachments}
\end{equation}

By (\ref{eq:split}) and the triangle inequality, one has 
\begin{equation*}
d_{k}(x,y)\leq d_{k+1}(ax,by)\text{ for }a,b\in \Sigma \text{ and }x,y\in
V_{k}.
\end{equation*}%
Consequently, for $0\leq h<m,$ we have 
\begin{equation*}
D_{N}(h,h+1)\leq D_{N+h}(0,1)=B_{N+h+1}-1\leq B_{n}-1.
\end{equation*}%
Since $r_{N}=v_{N}(0),$ the triangle inequality gives 
\begin{equation}
d_{N}(r_{N},v_{N}(i))\leq \sum_{h=0}^{i-1}D_{N}(h,h+1)\leq i(B_{n}-1)\text{
for }0\leq i<m.  \label{eq:shiftbound}
\end{equation}%
Choose $z_{N}\in V_{N}$ such that $d_{N}(r_{N},z_{N})=\epsilon _{N}$, and
let $x_{u}:=uz_{N}$. For every $0\leq i<m,$ by (\ref{eq:shiftbound}) we have%
\begin{equation*}
d_{n}(x_{u},uv_{N}(i))=d_{N}(z_{N},v_{N}(i))\geq \epsilon
_{N}-d_{N}(r_{N},v_{N}(i))\geq \epsilon _{N}-(m-1)(B_{n}-1).
\end{equation*}

Now let $u,w\in \Sigma ^{m}$ be distinct. Since $V_{n,u}\cap
V_{n,w}=\varnothing ,$ it follows from (\ref{s2:attachments}) that any path $%
P$ from $x_{u}$ to $x_{w}$ has length 
\begin{equation*}
\mathrm{length}(P)\geq d_{n}(x_{u},a)+d_{n}(b,x_{w})\geq 2\epsilon
_{N}-2(m-1)(B_{n}-1),
\end{equation*}%
where $a\in \{uv_{N}(i):0\leq i<m\}$, $b\in \{wv_{N}(i):0\leq i<m\}.$
Consequently, 
\begin{equation*}
d_{n}(x_{u},x_{w})\geq 2\epsilon _{N}-2(m-1)(B_{n}-1)\geq \Delta
_{N}-2mB_{n}.
\end{equation*}%
By (\ref{eq:diam}) and the monotonicity of $B_{k},$ one has 
\begin{equation*}
\Delta _{n}-\Delta _{N}=2\sum_{k=N}^{n-1}(B_{k}-1+C_{0})\leq 2mC_{0}B_{n}.
\end{equation*}%
Combining the last two inequalities and dividing by $\Delta _{n}$ proves the
desired inequality (\ref{s2:separation}).
\end{proof}

\begin{proposition}
\label{uc:critical} If $\lambda =1$, then $(\mathsf{X}_{n})$ does not
converge in GH.
\end{proposition}

\begin{proof}
By (\ref{eq:diam}) and $C_{0}\geq 1,$ we have $\Delta _{n+1}-\Delta
_{n}=2(B_{n}-1+C_{0})\geq 2B_{n}.$ We claim that 
\begin{equation*}
\liminf_{n\rightarrow \infty }\frac{B_{n}}{\Delta _{n}}=0.
\end{equation*}%
Otherwise, there exist $\delta >0$ and $n_{0}$ such that $B_{n}\geq \delta
\Delta _{n}$ for all $n\geq n_{0}$. Then $\Delta _{n}\geq \Delta
_{n_{0}}(1+2\delta )^{n-n_{0}}$ for $n\geq n_{0},$ which contradicts $\Delta
_{n}^{1/n}\rightarrow \lambda =1$. Therefore, we may take a subsequence $%
n_{j}\rightarrow \infty $ such that $B_{n_{j}}/\Delta _{n_{j}}\rightarrow 0.$

Suppose that $\mathsf{X}_{n}$ converges in GH to a compact metric space $X$.
By compactness, $X$ can be covered by $L$ open balls of radius $1/8.$ Take $%
m\geq 1$ such that $q^{m}>L.$ By Lemma \ref{s2:separated} and $%
B_{n_{j}}/\Delta _{n_{j}}\rightarrow 0$, for all sufficiently large $j,$
there exist $q^{m}$ points in $\mathsf{X}_{n_{j}}$ at pairwise distances
greater than $1/2$.

By GH convergence, for all sufficiently large $j,$ $\mathsf{X}_{n_{j}}$ and $%
X$ admit isometric embeddings into a common metric space with Hausdorff
distance less than $1/8$ between their images. The $L$ open balls of radius $%
1/4$ centered at the images of the original covering centers therefore cover
the image of $\mathsf{X}_{n_{j}}$. Since any two points in such a ball are
at distance less than $1/2$, each ball contains at most one of the $q^{m}$
points, which contradicts $q^{m}>L$. Therefore $\mathsf{X}_{n}$ does not
converge in GH.
\end{proof}

For $j\geq 1$, set $s_{j}:=(0,j)$. A vertex $(i,j)\in \mathcal{P}$ is called
a \emph{mismatch} vertex if $\omega _{i+1}\neq \omega _{j+1}$, equivalently,
if it has out-degree $2$ in $\mathcal{G}.$

\begin{lemma}
\label{gpos:twocycles} If both out-neighbors of a mismatch vertex $v$ can
reach $v$, then $\lambda >1$.
\end{lemma}

\begin{proof}
By assumption, there exist two closed directed walks $W_{1},W_{2}$ based at $%
v$ whose first edges are distinct. Their concatenations $W_{1}W_{2}$ and $%
W_{2}W_{1}$ are therefore distinct closed directed walks of the same length $%
L.$ For each $k\geq 1,$ concatenating $k$ walks chosen from these two gives $%
2^{k}$ distinct directed walks of length $kL$ starting at $v.$ Hence%
\begin{equation*}
\Vert \mathcal{A}^{kL}\Vert \geq (\mathcal{A}^{kL}\mathbf{1})(v)\geq 2^{k}.
\end{equation*}%
By Proposition\ \ref{lem:growth}, we have 
\begin{equation*}
\lambda =\lim_{k\rightarrow \infty }\Vert \mathcal{A}^{kL}\Vert
^{1/(kL)}\geq 2^{1/L}>1.\qedhere
\end{equation*}
\end{proof}

\begin{lemma}
\label{gpos:firstlayer}Suppose that $\omega $ is nonconstant, and let $%
p:=\min \{n\geq 2:\omega _{n}\neq \omega _{1}\}.$ If $\lambda =1$, then 
\begin{equation*}
\omega _{n}=\omega _{1}\text{ whenever }p\nmid n.
\end{equation*}
\end{lemma}

\begin{proof}
Suppose that the conclusion fails. Let $N$ be the smallest index such that $%
p\nmid N$ and $\omega _{N}\neq \omega _{1}$. Write 
\begin{equation*}
N=mp+r,\text{\ where }m\geq 1,\text{\ }1\leq r<p.
\end{equation*}%
By the minimality of $N$, we have 
\begin{equation}
\omega _{n}=\omega _{1}\text{ for }1\leq n<N,\ p\nmid n.
\label{eq:firstlayer-minimality}
\end{equation}

Starting at $s_{p}=(0,p)$, construct a directed walk by choosing, at each
vertex $(i,j)$, the outgoing edge 
\begin{equation*}
(i,j)\rightarrow 
\begin{cases}
(i+1,j+1), & \omega _{i+1}=\omega _{j+1}, \\ 
(0,j+1), & \omega _{i+1}\neq \omega _{j+1}.%
\end{cases}%
\end{equation*}%
Along this walk, the larger comparison position $j+1$ increases by one at
each step. We claim that $p\mid (j-i)$ until $j+1=N$. We prove this by
induction along the walk. Initially, $j-i=p$, and this difference is
preserved at vertices of out-degree $1$. By (\ref{eq:firstlayer-minimality}%
), at a mismatch vertex with $j+1<N$, at least one of $i+1$ and $j+1$ is
divisible by $p$. Since $p\mid (j-i)$, both are divisible by $p$. The chosen
edge to $(0,j+1)$ preserves this divisibility.

When the walk reaches a vertex $(h-1,N-1)$, the divisibility claim gives 
\begin{equation*}
N-h=Qp,\text{\ }h=(m-Q)p+r\text{ for some }1\leq Q\leq m.
\end{equation*}%
Since $h<N$ and $p\nmid h$, (\ref{eq:firstlayer-minimality}) implies $\omega
_{h}=\omega _{1}\neq \omega _{N}$. Thus $(h-1,N-1)$ is a mismatch vertex,
and the edge to $s_{h}$ shows that $s_{h}$ is reachable from $s_{p}$.

After the last mismatch vertex before $(h-1,N-1)$, the constructed walk
follows only edges from vertices of out-degree $1.$ Its final segment is
therefore 
\begin{equation*}
s_{Qp}=(0,Qp)\rightarrow \cdots \rightarrow (h-1,N-1),
\end{equation*}%
where $s_{Qp}=s_{p}$ if no earlier mismatch vertex occurs. Consequently, $%
\omega _{Qp+t}=\omega _{t}$\ for $1\leq t<h,$ which implies 
\begin{equation}
\omega _{(Q+j)p}=\omega _{jp}\text{\ for }1\leq j\leq m-Q.
\label{eq:firstlayer-periodic}
\end{equation}

Let $j_{\ast }$ be the largest integer at most $m$ satisfying $j_{\ast
}\equiv 1$ $(\func{mod}$ $Q)$. Then $m-Q+1\leq j_{\ast }\leq m,$ and
repeated application of (\ref{eq:firstlayer-periodic}) gives $\omega
_{j_{\ast }p}=\omega _{p}\neq \omega _{1}.$ Thus the set 
\begin{equation*}
\{jp:m-Q+1\leq j\leq m,\text{ }\omega _{jp}\neq \omega _{1}\}
\end{equation*}%
is nonempty. Let $t_{\ast }$ be its smallest element.

We next show that $s_{h}$ can reach $s_{p-r}$. Start with $j=h$ and 
\begin{equation*}
t=j+p-r=(m-Q+1)p\leq t_{\ast }.
\end{equation*}%
Then $t$ is the unique multiple of $p$ among $j+1,\ldots ,j+p-1$. As long as 
$t<t_{\ast }$, we have%
\begin{equation*}
j+p=t+r<t_{\ast }+r\leq N.
\end{equation*}%
By (\ref{eq:firstlayer-minimality}), the definition of $p$ and the
minimality of $t_{\ast }$, we obtain%
\begin{equation*}
\omega _{\ell }=\omega _{j+\ell }=\omega _{1}\text{ for }1\leq \ell <p\text{
and\ }\omega _{p}\neq \omega _{1}=\omega _{j+p}.
\end{equation*}%
Hence there is a directed walk 
\begin{equation*}
s_{j}=(0,j)\rightarrow (1,j+1)\rightarrow \cdots \rightarrow
(p-1,j+p-1)\rightarrow s_{j+p}.
\end{equation*}%
Replacing $j$ by $j+p$ increases $t$ by $p.$ Since $t$ and $t_{\ast }$ are
multiples of $p$, this procedure reaches $t=t_{\ast }$ after finitely many
steps, possibly none. At $t=t_{\ast },$ we have $j=t_{\ast }-p+r$ and%
\begin{equation*}
\omega _{\ell }=\omega _{j+\ell }=\omega _{1}\text{ for }1\leq \ell <p-r%
\text{ and }\omega _{p-r}=\omega _{1}\neq \omega _{t_{\ast }}.
\end{equation*}%
Thus there is a directed walk 
\begin{equation*}
s_{j}=(0,j)\rightarrow \cdots \rightarrow (p-r-1,t_{\ast }-1)\rightarrow
s_{p-r}.
\end{equation*}%
Consequently, $s_{h},$ and hence $s_{p},$ can reach $s_{p-r}$.

Finally, set $v:=(r-1,p-1).$ Then $v$ is a mismatch vertex with
out-neighbors $s_{r}$ and $s_{p}$. The initial block $\omega _{1}\cdots
\omega _{p-1}$ gives a directed walk from $s_{p-r}$ to $v$ of length $r-1$.
Similarly, $s_{r}$ can reach $s_{p-r}$ by following $p-r-1$ unique outgoing
edges and then the edge to $s_{p-r}.$

Both out-neighbors $s_{r},s_{p}$ of $v$ can reach $s_{p-r},$ and $s_{p-r}$
can reach $v.$ Lemma\ \ref{gpos:twocycles} therefore gives $\lambda >1$, a
contradiction.
\end{proof}

\begin{corollary}
\label{gpos:positive} If $\mathfrak{g}(\omega )=1$, then $\lambda >1$.
\end{corollary}

\begin{proof}
Since $\mathfrak{g}(\omega )=1,$ the word $\omega $ is nonconstant. Suppose
that $\lambda =1,$ and let $p:=\min \{n\geq 2:\omega _{n}\neq \omega _{1}\}.$
By Lemma\ \ref{gpos:firstlayer}, we have $p\mid n$ whenever $\omega _{n}\neq
\omega _{1}$. Hence $p\mid \mathfrak{g}(\omega )=1,$ which contradicts $%
p\geq 2$. Since $\lambda \geq 1$ by Proposition\ \ref{lem:growth}, the
conclusion follows.
\end{proof}

\section{Phase limits}

\label{sec:phase-limits}

In this section, we prove Theorem~\ref{thm:phase-limits}.

\subsection{Asymptotics of graph distances}

\label{sec:asymptotics}

We establish the asymptotic behaviour of the graph distances when $\lambda
>1 $ and construct the limiting pseudometrics.

For $I,J\subset \mathcal{P}$, define 
\begin{equation*}
\mathcal{A}_{IJ}:\ell ^{\infty }(J)\longrightarrow \ell ^{\infty }(I),\text{ 
}\mathcal{A}_{IJ}f:=(\mathcal{A}\widetilde{f})|_{I},
\end{equation*}%
where $\widetilde{f}$ denotes the extension of $f$ by zero to $\mathcal{P}$.
Let $\mathcal{I}_{J}$ denote the identity operator on $\ell ^{\infty }(J)$,
and write $b_{J}:=b|_{J}$ for $b\in \ell ^{\infty }(\mathcal{P}).$

For each $M\in \mathbb{N}$, set 
\begin{equation*}
S_{M}:=\{(0,j):1\leq j\leq M\},\text{\ }O_{M}:=\mathcal{P}\setminus S_{M},%
\text{ }\mathcal{Q}_{M}:=\mathcal{A}_{O_{M}O_{M}},\text{\ }\delta
_{M}:=2^{1/(M+1)}.
\end{equation*}

\begin{lemma}
\label{s2:restricted-growth}For $M\in \mathbb{N}$ and $n\geq 0$, we have $%
\Vert \mathcal{Q}_{M}^{n}\Vert \leq 2^{\lceil n/(M+1)\rceil }\leq 2\delta
_{M}^{n}.$
\end{lemma}

\begin{proof}
The case $n=0$ is immediate. Let $n\geq 1$. If a vertex $(i,j)\in O_{M}$ has
two out-neighbors in $O_{M},$ then $i\geq M$ and both out-neighbors have
first coordinate $0$. Consider a directed walk%
\begin{equation*}
(i_{0},j_{0})\rightarrow (i_{1},j_{1})\rightarrow \cdots \rightarrow
(i_{n},j_{n})
\end{equation*}%
contained in $O_{M}.$ Suppose that two vertices $(i_{t},j_{t})$ and $%
(i_{s},j_{s})$ with $0\leq t<s<n$ both have two out-neighbors in $O_{M}.$
Then $i_{t+1}=0$ while $i_{s}\geq M.$ Since the first coordinate increases
by at most $1$ along each edge, it follows that $M\leq i_{s}\leq s-t-1.$
Hence $s-t\geq M+1.$ Thus, if $0\leq t_{1}<t_{2}<\cdots <t_{k}<n$ are the
indices of vertices having two out-neighbors in $O_{M},$ then $%
(k-1)(M+1)\leq t_{k}\leq n-1,$\ and hence $k\leq \lceil n/(M+1)\rceil .$

For each $v\in O_{M}$, consider the rooted tree of directed walks of length
at most $n$ starting at $v$ and contained in $O_{M}$, with edges
corresponding to one-step extensions. On this tree, each node has at most
two children, and every path from the root to a node at depth $n$ contains
at most $\lceil n/(M+1)\rceil $ nodes with two children. Hence the tree has
at most $2^{\lceil n/(M+1)\rceil }$ nodes at depth $n$. Note that $\mathcal{Q%
}_{M}^{n}\mathbf{1}(v)$ counts the directed walks of length $n$ starting at $%
v$ and contained in $O_{M}$. Using positivity of $\mathcal{Q}_{M}$, we have 
\begin{equation*}
\Vert \mathcal{Q}_{M}^{n}\Vert =\Vert \mathcal{Q}_{M}^{n}\mathbf{1}\Vert
_{\infty }\leq 2^{\lceil n/(M+1)\rceil }\leq 2\delta _{M}^{n}.\qedhere
\end{equation*}
\end{proof}

Recall that a Banach-valued function is \emph{meromorphic} if it is
holomorphic except at isolated poles.

Fix $M\in \mathbb{N}$, and write $S:=S_{M}$ and $O:=O_{M}$. By Lemma\ \ref%
{s2:restricted-growth}, the series 
\begin{equation*}
\mathcal{R}_{O}(z):=\sum_{n\geq 0}z^{n}\mathcal{Q}_{M}^{n}=(\mathcal{I}_{O}-z%
\mathcal{Q}_{M})^{-1},\text{\ }|z|<\delta _{M}^{-1},
\end{equation*}%
converges locally uniformly in operator norm. Define 
\begin{equation*}
\mathcal{F}_{M}(z):=z\mathcal{A}_{SS}+z^{2}\mathcal{A}_{SO}\mathcal{R}_{O}(z)%
\mathcal{A}_{OS}.
\end{equation*}%
Both $\mathcal{R}_{O}$ and $\mathcal{F}_{M}$\ are holomorphic in the disk $%
|z|<\delta _{M}^{-1}$, and 
\begin{equation}
\mathcal{F}_{M}(z)=\sum_{\ell \geq 1}\mathcal{K}_{M,\ell }z^{\ell },\text{\ }%
\mathcal{K}_{M,\ell }:=%
\begin{cases}
\mathcal{A}_{SS}, & \ell =1, \\[2mm]
\mathcal{A}_{SO}\mathcal{Q}_{M}^{\ell -2}\mathcal{A}_{OS}, & \ell \geq 2.%
\end{cases}
\label{eq:first-return-series}
\end{equation}%
For $u,v\in S$, the entry $(\mathcal{K}_{M,\ell })_{uv}$ counts the directed
walks of length $\ell $ in $\mathcal{G}$ from $u$ to $v$ whose internal
vertices lie in $O.$

For a finite square matrix $P$, write $\func{spr}P$ for its spectral radius.
If $P=(P_{ij})_{i,j\in I}$ is nonnegative, its directed graph has vertex set 
$I$ and an edge $i\to j$ precisely when $P_{ij}>0$. The strongly connected
components are the equivalence classes for mutual reachability. The matrix $%
P $ is irreducible if its directed graph is strongly connected.

\begin{proposition}
\label{prop:finite-renewal}Suppose that $\delta _{M}<\lambda $ for some $%
M\in \mathbb{N}$ and write $r:=\lambda ^{-1}$. For every $b\in \ell ^{\infty
}(\mathcal{P})$, the series 
\begin{equation*}
\mathcal{U}_{b}(z):=\sum_{n\geq 1}\left( \sum_{j=0}^{n-1}\mathcal{A}%
^{j}b\right) z^{n}
\end{equation*}%
converges locally uniformly on $\left\vert z\right\vert <r,$ and extends
meromorphically to $|z|<\delta _{M}^{-1}$ with possible poles only at the
zeros of $\det (\mathcal{I}_{S}-\mathcal{F}_{M}(z)).$ The function 
\begin{equation*}
\mathcal{D}(z):=\sum_{n\geq 0}D_{n}z^{n}=\mathcal{U}_{b_{\omega }}(z)
\end{equation*}%
has a pole at $r.$\ Moreover, $\func{spr}\mathcal{F}_{M}(t)<1$ for $0\leq t<r
$ and $\func{spr}\mathcal{F}_{M}(r)=1.$
\end{proposition}

\begin{proof}
By Proposition\ \ref{lem:growth}, we have 
\begin{equation*}
\sum_{n\geq 1}t^{n}\sum_{j=0}^{n-1}\Vert \mathcal{A}^{j}b\Vert _{\infty
}\leq \Vert b\Vert _{\infty }\frac{t}{1-t}\sum_{j\geq 0}t^{j}\Vert \mathcal{A%
}^{j}\Vert <\infty \text{ for }0\leq t<r.
\end{equation*}%
Thus the series $\mathcal{U}_{b}(z)$ converges uniformly on each disk $%
\left\vert z\right\vert \leq t<r$. Summing first over $n$, we obtain 
\begin{equation}
\mathcal{U}_{b}(z)=\frac{z}{1-z}\sum_{j\geq 0}z^{j}\mathcal{A}^{j}b=\frac{z}{%
1-z}(\mathcal{I}_{\mathcal{P}}-z\mathcal{A})^{-1}b.
\label{eq:generating-resolvent}
\end{equation}

For $\left\vert z\right\vert <r$ and $h\in \ell ^{\infty }(S),$ let $(x,y):=(%
\mathcal{I}_{\mathcal{P}}-z\mathcal{A})^{-1}(h,0).$ By block elimination, we
have $y=z\mathcal{R}_{O}(z)\mathcal{A}_{OS}x$ and $(\mathcal{I}_{S}-\mathcal{%
F}_{M}(z))x=h.$ Thus $\mathcal{I}_{S}-\mathcal{F}_{M}(z)$ is surjective, and
hence invertible since $S$ is finite. It follows that%
\begin{equation}
(\mathcal{I}_{S}-\mathcal{F}_{M}(z))^{-1}=[(\mathcal{I}_{\mathcal{P}}-z%
\mathcal{A})^{-1}]_{SS},\text{ }|z|<r,  \label{eq:compressed-resolvent}
\end{equation}%
where $[\cdot ]_{SS}$ denotes the $SS$-block.

For $J\in \{S,O\}$, write $\mathcal{U}_{b,J}(z):=\mathcal{U}_{b}(z)|_{J}$.
By (\ref{eq:generating-resolvent}), one has $(\mathcal{I}_{\mathcal{P}}-z%
\mathcal{A})\mathcal{U}_{b}(z)=\frac{z}{1-z}b.$ Solving for the $O$%
-component and substituting into the $S$-component equation gives 
\begin{equation}
\begin{aligned} \mathcal U_{b,S}(z) &= \frac{z}{1-z} (\mathcal I_S-\mathcal
F_M(z))^{-1} ( b_S+z\mathcal A_{SO}\mathcal R_O(z)b_O),\\ \mathcal
U_{b,O}(z) &= z\mathcal R_O(z)\mathcal A_{OS}\mathcal U_{b,S}(z) +
\frac{z}{1-z}\mathcal R_O(z)b_O. \end{aligned}  \label{eq:renewal-blocks}
\end{equation}%
Since $\mathcal{F}_{M}(0)=0$, the holomorphic function $z\mapsto \det (%
\mathcal{I}_{S}-\mathcal{F}_{M}(z))$ equals one at zero. By the adjugate
formula, $(\mathcal{I}_{S}-\mathcal{F}_{M}(z))^{-1}$ is meromorphic on $%
|z|<\delta _{M}^{-1}$, with possible poles only at the zeros of $\det (%
\mathcal{I}_{S}-\mathcal{F}_{M}(z))$. Since $\mathcal{R}_{O}$ is holomorphic
on $|z|<\delta _{M}^{-1}$ and $\delta _{M}^{-1}<1$, (\ref{eq:renewal-blocks}%
) gives the asserted meromorphic continuation of $\mathcal{U}_{b}$.

From (\ref{eq:Drec}), we obtain $\mathcal{D}=\mathcal{U}_{b_{\omega }}$ on $%
|z|<r$. By (\ref{eq:Aone}), (\ref{eq:A-inf}) and Lemma~\ref{lem:diam}, 
\begin{equation*}
\lambda ^{n}-1\leq \Vert \mathcal{A}^{n}\Vert -1=\Vert D_{n}^{\ast }\Vert
_{\infty }\leq \Vert D_{n}\Vert _{\infty }\leq \Delta _{n}.
\end{equation*}%
Thus the radius of convergence of $\mathcal{D}$\ is $r$ by Proposition \ref%
{lem:growth}. Its meromorphic continuation has a pole $z_{0}$ on $|z|=r$.
Since $D_{n}\geq 0$, $\Vert \mathcal{D}(tr)\Vert _{\infty }\geq \Vert 
\mathcal{D}(tz_{0})\Vert _{\infty }\longrightarrow \infty $\ as $t\uparrow
1. $ Hence $r$ is a pole and $\mathcal{F}_{M}(r)$ has eigenvalue $1.$

The spectral radius of $\mathcal{F}_{M}(t)$ is continuous in $t$ and
vanishes at $t=0$. If $\func{spr}\mathcal{F}_{M}(t)=1$ for some $t\in (0,r)$%
, then the Perron--Frobenius theorem~\cite{Perron07,Frobenius12} gives $1$
as an eigenvalue, which contradicts (\ref{eq:compressed-resolvent}). It
follows that $\func{spr}\mathcal{F}_{M}(t)<1$ for $0\leq t<r$ and $\func{spr}%
\mathcal{F}_{M}(r)=1$.
\end{proof}

For the rest of this section assume that $\lambda >1$. Set 
\begin{equation*}
M:=\min \{m\in \mathbb{N}:\delta _{m}<\lambda \},\text{\ }S:=S_{M},\text{\ }%
O:=O_{M},\text{\ }r:=\lambda ^{-1}.
\end{equation*}%
We use the same notation for a generating function and its meromorphic
continuation.

For each strongly connected component $J$ of the directed graph of $\mathcal{%
F}_{M}(r)$, write $\mathcal{F}_{M,J}(r):=(\mathcal{F}_{M}(r))_{JJ}.$ By
Proposition~\ref{prop:finite-renewal} and block triangularization, 
\begin{equation*}
\mathfrak{C}_{M}:=\{J:\func{spr}\mathcal{F}_{M,J}(r)=1\}\neq \emptyset .
\end{equation*}%
For $J\in \mathfrak{C}_{M}$, let $\mathcal{L}_{J}$ denote the set of lengths
of nonempty closed directed walks in $\mathcal{G}$ based at a vertex of $J$
and contained in $O\cup J.$ The graph of $\mathcal{F}_{M,J}(r)$ contains a
directed cycle. Replacing each edge of this cycle by a walk counted in (\ref%
{eq:first-return-series}) shows that $\mathcal{L}_{J}\neq \emptyset $. Define%
\begin{equation*}
h_{J}:=\gcd \mathcal{L}_{J},\text{\ }H=H_{\omega }:=\func{lcm}\{h_{J}:J\in 
\mathfrak{C}_{M}\},\text{\ }\mathbb{U}_{H}:=\{\zeta \in \mathbb{C}:\zeta
^{H}=1\}.
\end{equation*}%
Phase indices are understood modulo $H.$

\begin{proposition}
\label{prop:phases}Every pole of $\mathcal{D}$ on $|z|=r$ is simple and
belongs to $r\mathbb{U}_{H}$. There exist nonnegative vectors $\mathbf{V}%
_{s}\in \ell ^{\infty }(\mathcal{P})$ $(0\leq s<H)$ with $\mathbf{V}%
_{s}(0,1)>0$, and a number $r<\theta <1$ such that 
\begin{equation}
\left\Vert \lambda ^{-n}D_{n}-\mathbf{V}_{n\func{mod}H}\right\Vert _{\infty
}=O(\theta ^{n}).  \label{eq:phaseB}
\end{equation}
\end{proposition}

\begin{proof}
Let $k\geq 1$ be the order of the pole of $\mathcal{D}$ at $r.$ By the
Laurent expansion at $r,$ the limit 
\begin{equation*}
U:=\lim_{t\uparrow 1}(1-t)^{k}\mathcal{D}(tr)
\end{equation*}%
exists in $\ell ^{\infty }(\mathcal{P})$ and is nonzero. Extending $U$ by
symmetry and setting $U(i,i)=0$ gives a pseudometric on $\mathbb{Z}_{\geq 0}$%
, since for $0<t<1$ the series $(1-t)^{k}\mathcal{D}(tr)$ is a convergent
sum of nonnegative multiples of the pseudometrics $D_{n}$. From (\ref%
{eq:generating-resolvent}),%
\begin{equation*}
(\mathcal{I}_{\mathcal{P}}-tr\mathcal{A})\mathcal{D}(tr)=\frac{tr}{1-tr}%
b_{\omega }.
\end{equation*}%
Multiplying by $(1-t)^{k}$ and letting $t\uparrow 1,$ we obtain $\mathcal{A}%
U=\lambda U$ since $r<1$. Thus $U$ satisfies (\ref{eq:shift-alternatives})
with $\varrho =\lambda $ by (\ref{eq:transitions}). If $U(0,j)=0$ for some $%
1\leq j\leq M$, then Lemma~\ref{lem:period-gap} implies that $j\geq 2$ and 
\begin{equation*}
\lambda \geq 2^{1/(j-1)}>2^{1/j}=\delta _{j-1},
\end{equation*}%
which contradicts the minimality of $M$. Thus $U_{S}>0$.

Applying block elimination to $U=r\mathcal{A}U,$ we obtain 
\begin{equation}
U_{O}=r\mathcal{R}_{O}(r)\mathcal{A}_{OS}U_{S},\text{ }\mathcal{F}%
_{M}(r)U_{S}=U_{S}.  \label{eq:positive-return-vector}
\end{equation}%
Equip $\mathbb{C}^{S}$ with the norm $\Vert x\Vert _{U}:=\max_{v\in
S}|x_{v}|/U(v)$. Since (\ref{eq:first-return-series}) has nonnegative
coefficients and no constant term, for $|z|\leq r$ we have, entrywise, 
\begin{equation*}
|\mathcal{F}_{M}(z)x|\leq (|z|/r)\mathcal{F}_{M}(r)|x|\leq (|z|/r)\Vert
x\Vert _{U}U_{S}.
\end{equation*}%
The Neumann series therefore gives 
\begin{equation*}
\left\Vert (\mathcal{I}_{S}-\mathcal{F}_{M}(z))^{-1}\right\Vert _{U}\leq
(1-|z|/r)^{-1}\text{ for }|z|<r.
\end{equation*}%
By (\ref{eq:renewal-blocks}), the boundedness of $\mathcal{R}_{O}$ on $%
|z|\leq r$ and equivalence of norms on $\mathbb{C}^{S}$, we have 
\begin{equation*}
\Vert \mathcal{D}(tz)\Vert _{\infty }=O((1-t)^{-1})\text{ as }t\uparrow 1,
\end{equation*}%
uniformly for $|z|=r.$ If $z_{0}$ were a pole of order $d\geq 2$ on $|z|=r$,
the Laurent expansion at $z_{0}$ would give a nonzero limit for $(1-t)^{d}%
\mathcal{D}(tz_{0})$ as $t\uparrow 1$. This contradicts 
\begin{equation*}
(1-t)^{d}\Vert \mathcal{D}(tz_{0})\Vert _{\infty }=O((1-t)^{d-1})\rightarrow
0.
\end{equation*}%
Hence every pole on $|z|=r$ is simple. In particular, $k=1$.

Let $r\zeta $ be such a pole. By Proposition~\ref{prop:finite-renewal},
there exists $x\in \mathbb{C}^{S}$ with $\mathcal{F}_{M}(r\zeta )x=x$ and $%
\Vert x\Vert _{U}=1$. For $u\in S$ with $|x_{u}|=U(u)$, by (\ref%
{eq:positive-return-vector}) we have 
\begin{equation*}
U(u)=\left\vert \sum_{\ell \geq 1}\sum_{v\in S}r^{\ell }\zeta ^{\ell }(%
\mathcal{K}_{M,\ell })_{uv}x_{v}\right\vert \leq \sum_{\ell \geq
1}\sum_{v\in S}r^{\ell }(\mathcal{K}_{M,\ell })_{uv}U(v)=U(u).
\end{equation*}%
Equality implies that whenever $(\mathcal{K}_{M,\ell })_{uv}>0$, 
\begin{equation}
|x_{v}|=U(v)\text{ and }\frac{x_{u}}{U(u)}=\zeta ^{\ell }\frac{x_{v}}{U(v)}.
\label{eq:phase-relation}
\end{equation}%
Hence the nonempty set $\{u:|x_{u}|=U(u)\}$ contains all its out-neighbors
in the graph of $\mathcal{F}_{M}(r)$. Since this graph is finite, the set
contains a strongly connected component $J$ with no outgoing edge to $%
S\setminus J$. By (\ref{eq:positive-return-vector}), one has $\mathcal{F}%
_{M,J}(r)U_{J}=U_{J}$, and hence $J\in \mathfrak{C}_{M}$. For $L\in \mathcal{%
L}_{J}$, split a closed walk of length $L$ at its successive visits to $J$.
Since each segment is counted by (\ref{eq:first-return-series}), multiplying
the corresponding relations in (\ref{eq:phase-relation}) gives $\zeta ^{L}=1$%
. Thus $\zeta ^{h_{J}}=1$ and $\zeta \in \mathbb{U}_{H}$.

For $\zeta \in \mathbb{U}_{H}$, set $L_{\zeta }:=\lim_{t\uparrow 1}(1-t)%
\mathcal{D}(tr\zeta ).$ Then $L_{1}=U$, and $L_{\zeta }=0$ whenever $%
\mathcal{D}$ is holomorphic at $r\zeta $. Since the poles are isolated,
there exists $r<R<\delta _{M}^{-1}$ such that 
\begin{equation*}
\mathcal{D}_{0}(z):=\mathcal{D}(z)-\sum_{\zeta \in \mathbb{U}_{H}}\frac{%
L_{\zeta }}{1-z/(r\zeta )}
\end{equation*}%
extends holomorphically to a neighborhood of the closed disk $|z|\leq R$.
Define 
\begin{equation*}
\mathbf{V}_{s}:=\sum_{\zeta \in \mathbb{U}_{H}}\zeta ^{-s}L_{\zeta },\text{ }%
\theta :=r/R.
\end{equation*}%
By Cauchy's estimate we have 
\begin{equation*}
\Vert \lambda ^{-n}D_{n}-\mathbf{V}_{n\func{mod}H}\Vert _{\infty }\leq
\theta ^{n}\max_{|z|=R}\Vert \mathcal{D}_{0}(z)\Vert _{\infty }.
\end{equation*}%
Since $r<R<1$, we have $r<\theta <1$. By (\ref{eq:Drec}), $0\leq D_{n}\leq
D_{n+1}$, and hence $0\leq \mathbf{V}_{s}\leq \lambda \mathbf{V}_{s+1}$.
Since $H^{-1}\sum_{s=0}^{H-1}\mathbf{V}_{s}=U$ and $U(0,1)>0$, we have $%
\mathbf{V}_{s}(0,1)>0$ for every $s$.
\end{proof}

Since $B_{n}=1+D_{n-1}(0,1)$, Proposition\ \ref{prop:phases} implies%
\begin{equation*}
\lim_{\substack{ n\rightarrow \infty  \\ n\equiv s\text{ }(\func{mod}H)}}%
\lambda ^{-n}B_{n}=\lambda ^{-1}\mathbf{V}_{s-1}(0,1)>0.
\end{equation*}%
Together with Lemma\ \ref{lem:diam}, this yields $B_{n}\asymp \Delta
_{n}\asymp \lambda ^{n}$ for $n\geq 1.$

For $n\geq 0$ and $x,y\in \Omega $, define 
\begin{equation*}
F_{n}(x,y):=\lambda ^{-n}d_{n}(\pi _{n}x,\pi _{n}y).
\end{equation*}%
We use the supremum norm on $\Omega ^{2}$ and retain $\theta $ from
Proposition~\ref{prop:phases}.

\begin{proposition}
\label{prop:uniform-phase-limits} There are nonzero continuous pseudometrics 
$\rho _{s}=\rho _{\omega ,s}$ on $\Omega $ $(0\leq s<H)$ such that 
\begin{equation}
\Vert F_{n}-\rho _{n\func{mod}H}\Vert _{\infty }=O(\theta ^{n}).
\label{eq:uniform-phase-limits}
\end{equation}
\end{proposition}

\begin{proof}
Let $L$ be any positive period of $(\mathbf{V}_{s})$, and set 
\begin{equation*}
E_{n}:=F_{n+L}-F_{n},\text{ }e_{n}:=\sup_{x\in \Omega ,\,i\geq
0}|E_{n}(x,\sigma ^{i}\omega )|.
\end{equation*}%
For $i\geq 1$, $F_{n}(\omega ,\sigma ^{i}\omega )=\lambda ^{-n}D_{n}(0,i)$.
Thus (\ref{eq:phaseB}) implies $\sup_{i\geq 0}|E_{n}(\omega ,\sigma
^{i}\omega )|=O(\theta ^{n})$.\ For $a,b\in \Sigma $ and $x,y\in \Omega $,
by (\ref{eq:split}) we have 
\begin{equation}
E_{n+1}(ax,by)=%
\begin{cases}
rE_{n}(x,y), & a=b, \\ 
r(E_{n}(x,\omega )+E_{n}(\omega ,y))+(r^{L}-1)r^{n+1}d_{G}(a,b), & a\neq b.%
\end{cases}
\label{eq:phase-error-recursion}
\end{equation}%
If $by=\sigma ^{i}\omega $, then $y=\sigma ^{i+1}\omega $. In the case $%
a\neq b$, we have $|E_{n}(x,\omega )|\leq e_{n}$ and $|E_{n}(\omega
,y)|=O(\theta ^{n})$ uniformly in $i$. Thus by (\ref%
{eq:phase-error-recursion}) and $r<\theta $ we obtain%
\begin{equation*}
e_{n+1}\leq re_{n}+C\theta ^{n}\text{ and }e_{n}\leq r^{n}e_{0}+C\frac{%
\theta ^{n}-r^{n}}{\theta -r}=O(\theta ^{n}).
\end{equation*}%
It follows from symmetry and (\ref{eq:phase-error-recursion}) that 
\begin{equation*}
\Vert E_{n+1}\Vert _{\infty }\leq \max \{r\Vert E_{n}\Vert _{\infty
},\,2re_{n}+C_{1}r^{n+1}\}\leq r\Vert E_{n}\Vert _{\infty }+O(\theta ^{n}).
\end{equation*}%
The same geometric sum gives $\Vert E_{n}\Vert _{\infty }=O(\theta ^{n})$.

Taking $L=H$, we obtain, for all $n\geq 0$ and $k\geq 1$, 
\begin{equation*}
\Vert F_{n+kH}-F_{n}\Vert _{\infty }\leq \sum_{j=0}^{k-1}\Vert E_{n+jH}\Vert
_{\infty }\leq C\sum_{j=0}^{k-1}\theta ^{n+jH}\leq \frac{C\theta ^{n}}{%
1-\theta ^{H}}.
\end{equation*}%
Thus, for each $0\leq s<H$, the sequence $(F_{s+kH})_{k\geq 0}$ converges
uniformly to a continuous pseudometric $\rho _{s}$. Letting $k\rightarrow
\infty ,$ we have (\ref{eq:uniform-phase-limits}). Finally, $\rho
_{s}(\omega ,\sigma \omega )=\mathbf{V}_{s}(0,1)>0$ by (\ref{eq:phaseB}).
\end{proof}

\begin{corollary}
\label{coro:address} For $0\leq s<H$, $a\neq b\in \Sigma $ and $x,y\in
\Omega $, 
\begin{equation}
\begin{aligned} \rho_s(ax,ay)&=\lambda^{-1}\rho_{s-1}(x,y),\\
\rho_s(ax,by)&=\lambda^{-1} (\rho_{s-1}(x,\omega)+\rho_{s-1}(\omega,y)).
\end{aligned}  \label{eq:phasecopy}
\end{equation}%
Moreover, $\rho _{s}(\sigma ^{i}\omega ,\sigma ^{j}\omega )=\mathbf{V}%
_{s}(i,j)$ for $0\leq i<j$, and $(\rho _{s})$ and $(\mathbf{V}_{s})$ have
the same positive periods.
\end{corollary}

\begin{proof}
The three identities follow from (\ref{eq:split}), (\ref{eq:phaseB}) and (%
\ref{eq:uniform-phase-limits}). In particular, every period of $(\rho _{s})$
is a period of $(\mathbf{V}_{s})$. Conversely, for any positive period $L$
of $(\mathbf{V}_{s})$, the proof of Proposition~\ref%
{prop:uniform-phase-limits} gives $\Vert F_{n+L}-F_{n}\Vert _{\infty
}\rightarrow 0$. Thus $\rho _{s+L}=\rho _{s}$ for every $s$.
\end{proof}

\begin{corollary}
\label{cor:phase-average} The Ces\`{a}ro limit defining $\overline{\rho }$
exists uniformly on $\Omega ^{2}$ and satisfies 
\begin{equation}
\overline{\rho }=\frac{1}{H}\sum_{s=0}^{H-1}\rho _{s}.
\label{eq:cesaro-metric}
\end{equation}%
The identity (\ref{eq:cesaro-metric}) remains valid with $H$ replaced by any
positive period of $(\rho _{s})$. Moreover, $\overline{\rho }(\omega ,\sigma
\omega )>0$.
\end{corollary}

\begin{proof}
Let $L$ be any positive period of $(\rho _{s})$. By (\ref%
{eq:uniform-phase-limits}), $\Vert F_{n}-\rho _{n}\Vert _{\infty
}\rightarrow 0$. Since $(\rho _{n})$ is $L$-periodic, the Ces\`{a}ro means
of $(F_{n})$ converge uniformly to $\frac{1}{L}\sum_{s=0}^{L-1}\rho _{s}.$
Taking $L=H$ gives (\ref{eq:cesaro-metric}). By Corollary~\ref{coro:address}
and Proposition~\ref{prop:phases}, we have%
\begin{equation*}
\overline{\rho }(\omega ,\sigma \omega )=\frac{1}{H}\sum_{s=0}^{H-1}\mathbf{V%
}_{s}(0,1)>0.\qedhere
\end{equation*}
\end{proof}

\subsection{The limiting real trees}

Write $\mathcal{T},\kappa ,d,o$ for $\mathcal{T}_{\omega },\kappa _{\omega
},d_{\omega },o_{\omega },$ respectively. Since $\widehat{\rho }$ is a
positive multiple of $\overline{\rho },$ the two pseudometrics induce the
same equivalence relation on $\Omega $. We also write $\overline{\rho }$ for
the induced metric on $\mathcal{T}$.

\begin{lemma}
\label{bone:compatible}Let the initial graph be $K_{\Sigma }$. Every
quadruple in $\Omega $ admits an ordering $x_{1},x_{2},x_{3},x_{4}$ such
that, for every $n\geq 0$, the points $p_{i}=\pi _{n}x_{i}$ satisfy 
\begin{equation*}
d_{n}^{\ast }(p_{1},p_{2})+d_{n}^{\ast }(p_{3},p_{4})\leq d_{n}^{\ast
}(p_{1},p_{3})+d_{n}^{\ast }(p_{2},p_{4})=d_{n}^{\ast
}(p_{1},p_{4})+d_{n}^{\ast }(p_{2},p_{3}).
\end{equation*}
\end{lemma}

\begin{proof}
Let $T_{0}$ consist of a single vertex labelled by $\varnothing $. To
construct $T_{n+1}$, take a disjoint copy of $T_{n}$ for each $a\in \Sigma $
and replace each label $u$ in that copy by $au$. Join the vertices $ar_{n}$ $%
(a\in \Sigma )$ to a single new vertex by edges of length $1/2$. This gives
a finite real tree $T_{n+1}$ with labelled points $V_{n+1}$. Its path metric
on the labelled vertices satisfies (\ref{eq:split}) with $d_{G}(a,b)=1$ for $%
a\neq b$, and hence agrees with $d_{n+1}^{\ast }$ by induction.

There is an edge contraction $c_{n}:T_{n+1}\rightarrow T_{n}$ with $%
c_{n}(u)=u^{-}$ for $u\in V_{n+1}$. Indeed, let $c_{0}$ contract $T_{1}$ to $%
T_{0}$. For $n\geq 1$, apply $c_{n-1}$ within each copy of $T_{n}$ and map
the new connecting edges isometrically onto the corresponding edge of $T_{n}$%
. These definitions agree at each $ar_{n}$ since $(ar_{n})^{-}=ar_{n-1}$.

Let $x_{1},\ldots ,x_{4}\in \Omega $ and write $p_{i}=\pi _{n}x_{i}$ at
level $n$. For each partition $P=\{\{i,j\},\{k,\ell \}\}$ of $\{1,2,3,4\}$
into two pairs, write $P=ij\mid k\ell $ and set $s_{n}(P):=d_{n}^{\ast
}(p_{i},p_{j})+d_{n}^{\ast }(p_{k},p_{\ell }).$ Let $L_{n}(P)$ be the total
length of the edges of $T_{n}$ whose removal separates $p_{i},p_{j}$ from $%
p_{k},p_{\ell }$. For two distinct partitions $P,Q$, summing over the edges
of $T_{n}$ gives 
\begin{equation}
s_{n}(P)-s_{n}(Q)=2(L_{n}(Q)-L_{n}(P)).  \label{eq:pair-diff}
\end{equation}%
Indeed, an edge of length $t$ contributes $-2t$ if it induces $P$, $2t$ if
it induces $Q$, and zero otherwise.

If an edge $e$ induces $P$, any other edge $e_{1}$ lies on one side of $e,$
so removing $e_{1}$ cannot separate the two labels on the other side. Hence $%
L_{n}(P)L_{n}(Q)=0$ for $P\neq Q$. By the construction of $c_{n},$ every
edge of $T_{n}$ is the image of an uncontracted edge of the same length in $%
T_{n+1}.$ Since $c_{n}(\pi _{n+1}x_{i})=\pi _{n}x_{i},$ the corresponding
edge in $T_{n+1}$ induces the same partition of the four prefixes. Hence we
have $L_{n}(P)\leq L_{n+1}(P)$. For $m,n\geq 0$ and $P\neq Q$, taking $%
k=\max \{m,n\}$ implies 
\begin{equation*}
0\leq L_{n}(P)L_{m}(Q)\leq L_{k}(P)L_{k}(Q)=0.
\end{equation*}%
Thus, after relabelling, one has $L_{n}(13\mid 24)=L_{n}(14\mid 23)=0$ for
all $n\geq 0.$ By (\ref{eq:pair-diff}), we have 
\begin{equation*}
s_{n}(13\mid 24)=s_{n}(14\mid 23)=s_{n}(12\mid 34)+2L_{n}(12\mid 34)\geq
s_{n}(12\mid 34)\text{ for all }n\geq 0,
\end{equation*}%
which completes the proof.
\end{proof}

Since $\lambda $ and $H$ depend only on $\omega $, Proposition~\ref%
{prop:uniform-phase-limits} applies to both $G$ and $K_{\Sigma }$ with the
same normalization and residue classes. Write $\rho _{s}^{\ast }$ for the
limits associated with $K_{\Sigma }.$

\begin{lemma}
\label{lem:mean} The metric quotient $(\mathcal{T},\overline{\rho })$ is a
nontrivial compact real tree. For $0\leq s<H$, $\rho _{s}$ induces a
continuous pseudometric on $\mathcal{T}$, denoted by the same symbol,
satisfying 
\begin{equation*}
\rho _{s}(x,z)=\rho _{s}(x,y)+\rho _{s}(y,z)\text{ for }x,z\in \mathcal{T},%
\text{ }y\in \lbrack x,z].
\end{equation*}
\end{lemma}

\begin{proof}
Let $\overline{\rho }^{\ast }:=H^{-1}\sum_{s=0}^{H-1}\rho _{s}^{\ast }$ and
let $\kappa ^{\ast }:\Omega \rightarrow \mathcal{T}^{\ast }$ be its metric
quotient map. Fix $x_{1},x_{2},x_{3},x_{4}\in \Omega ,$ ordered as in Lemma\ %
\ref{bone:compatible}. Dividing the distance sums in Lemma \ref%
{bone:compatible} by $\lambda ^{n}$ and applying Proposition~\ref%
{prop:uniform-phase-limits} along $n\equiv s$ $(\func{mod}H),$ we obtain 
\begin{equation*}
\rho _{s}^{\ast }(x_{1},x_{2})+\rho _{s}^{\ast }(x_{3},x_{4})\leq \rho
_{s}^{\ast }(x_{1},x_{3})+\rho _{s}^{\ast }(x_{2},x_{4})=\rho _{s}^{\ast
}(x_{1},x_{4})+\rho _{s}^{\ast }(x_{2},x_{3})
\end{equation*}%
for every $0\leq s<H.$ Averaging over $s$ shows that $(\mathcal{T}^{\ast },%
\overline{\rho }^{\ast })$ satisfies the four-point condition. Since $%
\overline{\rho }^{\ast }$ is continuous and $\Omega $ is compact, $\mathcal{T%
}^{\ast }$ is compact. Moreover, $\mathcal{T}^{\ast }$ is nontrivial since
each $\rho _{s}^{\ast }$ is nonnegative and nonzero.

Averaging (\ref{eq:phasecopy}) over $s$, for $u\in \Sigma ^{\ast }$, $x,y\in
\Omega $ and $a,b\in \Sigma $, we have 
\begin{equation*}
\overline{\rho }^{\ast }(ux,uy)=\lambda ^{-|u|}\overline{\rho }^{\ast }(x,y)%
\text{\ and }\overline{\rho }^{\ast }(ua\omega ,ub\omega )=0.
\end{equation*}%
Consequently, $\kappa ^{\ast }([u])$ has diameter $\lambda ^{-|u|}\func{diam}%
(\mathcal{T}^{\ast },\overline{\rho }^{\ast })$. Moreover, the sets $\kappa
^{\ast }([ua])$ $(a\in \Sigma )$ cover $\kappa ^{\ast }([u])$ and have a
common point, since $\kappa ^{\ast }(ua\omega )=\kappa ^{\ast }(ub\omega )$.
Suppose $\mathcal{T}^{\ast }$ is the disjoint union of two nonempty compact
sets $A,B$. If $\kappa ^{\ast }([u])$ meets both $A$ and $B$, then so does
some $\kappa ^{\ast }([ua])$. Starting with the empty word and iterating, we
obtain $u^{(m)}\in \Sigma ^{m}$ such that $\kappa ^{\ast }([u^{(m)}])$ meets
both $A$ and $B$. Hence 
\begin{equation*}
0<\func{dist}(A,B)\leq \func{diam}(\kappa ^{\ast }([u^{(m)}]))=\lambda ^{-m}%
\func{diam}(\mathcal{T}^{\ast })\rightarrow 0,
\end{equation*}%
a contradiction. Thus $\mathcal{T}^{\ast }$ is connected, and Lemma~\ref%
{lem:treecriterion} implies that $(\mathcal{T}^{\ast },\overline{\rho }%
^{\ast })$ is a real tree.

For a pseudometric $\delta $, set $\mathfrak{e}_{\delta }(x,y,z):=\delta
(x,y)+\delta (y,z)-\delta (x,z)$. We claim that for every $n\geq 0$, 
\begin{equation}
d_{n}^{\ast }\leq d_{n}\leq C_{1}d_{n}^{\ast },\text{ }0\leq \mathfrak{e}%
_{d_{n}}\leq 2C_{1}\mathfrak{e}_{d_{n}^{\ast }},  \label{eq:excess}
\end{equation}%
where the bounds for $d_{n}$ follow from Lemma \ref{lem:diam} for $n\geq 1$
and from $d_{0}=d_{0}^{\ast }=0$ for $n=0.$ For the upper bound on $%
\mathfrak{e}_{d_{n}}$, the case $n=0$ is immediate. Let $a,b,c\in \Sigma $
and $u,v,w\in V_{n}$. By (\ref{eq:split}), one has%
\begin{equation*}
\thinmuskip=2mu \medmuskip=3mu \thickmuskip=4mu \mathfrak{e}%
_{d_{n+1}}(au,bv,cw)=%
\begin{cases}
\mathfrak{e}_{d_{n}}(u,v,w), & a=b=c, \\ 
\mathfrak{e}_{d_{n}}(u,v,r_{n}), & a=b\neq c, \\ 
\mathfrak{e}_{d_{n}}(r_{n},v,w), & b=c\neq a, \\ 
\mathfrak{e}_{d_{n}}(u,r_{n},w)+2d_{n}(v,r_{n})+2d_{G}(a,b), & a=c\neq b, \\ 
2d_{n}(v,r_{n})+\mathfrak{e}_{d_{G}}(a,b,c), & a,b,c\ \text{pairwise distinct%
}.%
\end{cases}%
\end{equation*}%
The same formula holds with $d_{n}^{\ast }$ and $d_{K_{\Sigma }}$ in place
of $d_{n}$ and $d_{G},$ respectively. Since $d_{G}\leq C_{1}d_{K_{\Sigma }}$
and $\mathfrak{e}_{d_{G}}\leq 2C_{1}\mathfrak{e}_{d_{K_{\Sigma }}},$ the
induction hypothesis and $d_{n}\leq C_{1}d_{n}^{\ast }$ give the upper bound
in (\ref{eq:excess}) at level $n+1$ in every case. The lower bound $%
\mathfrak{e}_{d_{n}}\geq 0$ follows from the triangle inequality.

Applying (\ref{eq:excess}) to prefixes, dividing by $\lambda ^{n}$, and
taking limits along each residue class, we obtain $\rho _{s}^{\ast }\leq
\rho _{s}\leq C_{1}\rho _{s}^{\ast }$\ and $0\leq \mathfrak{e}_{\rho
_{s}}\leq 2C_{1}\mathfrak{e}_{\rho _{s}^{\ast }}.$ Averaging over $s$ gives 
\begin{equation*}
\overline{\rho }^{\ast }\leq \overline{\rho }\leq C_{1}\overline{\rho }%
^{\ast },\text{\ }0\leq \mathfrak{e}_{\overline{\rho }}\leq 2C_{1}\mathfrak{e%
}_{\overline{\rho }^{\ast }}.
\end{equation*}%
Thus $\overline{\rho }$ and $\overline{\rho }^{\ast }$ define the same
quotient of $\Omega $ with bi-Lipschitz equivalent metrics. Since $\rho
_{s}\leq H\overline{\rho }$, each $\rho _{s}$ induces a continuous
pseudometric on this quotient.

Let $y\in \lbrack x,z]_{\overline{\rho }^{\ast }}.$ Then $\mathfrak{e}_{%
\overline{\rho }^{\ast }}(x,y,z)=0$, so $0=\mathfrak{e}_{\overline{\rho }%
}(x,y,z)=\frac{1}{H}\sum_{s=0}^{H-1}\mathfrak{e}_{\rho _{s}}(x,y,z).$ Since
each summand is nonnegative, all of them vanish.

Fix $x\neq z$ and let $I=[x,z]_{\overline{\rho }^{\ast }}.$ Since $(\mathcal{%
T}^{\ast },\overline{\rho }^{\ast })$ is a real tree and $\overline{\rho },%
\overline{\rho }^{\ast }$ induce the same topology, $I$ is also the unique
arc joining $x$ and $z$ in $(\mathcal{T},\overline{\rho }).$ For $u,v\in I$
with $u\in \lbrack x,v]_{\overline{\rho }^{\ast }},$ the equality $\mathfrak{%
e}_{\overline{\rho }}(x,u,v)=0$ gives $\overline{\rho }(x,v)-\overline{\rho }%
(x,u)=\overline{\rho }(u,v)$. Thus $u\mapsto \overline{\rho }(x,u)$ is an
isometry from $(I,\overline{\rho })$ onto its image. Since $I$ is connected
and the map takes $x,z$ to $0,\overline{\rho }(x,z),$ respectively, its
image is $[0,\overline{\rho }(x,z)]$. Hence $(\mathcal{T},\overline{\rho })$
is a real tree. It is compact and nontrivial by the bi-Lipschitz comparison
with $(\mathcal{T}^{\ast },\overline{\rho }^{\ast }).$ Moreover, the
vanishing of $\mathfrak{e}_{\rho _{s}}(x,y,z)$ for $y\in \lbrack x,z]$ gives 
$\rho _{s}(x,z)=\rho _{s}(x,y)+\rho _{s}(y,z)$ for $0\leq s<H.$
\end{proof}

\begin{proposition}
\label{fib:phasezeros} For $0\leq s<H$, 
\begin{equation*}
\lambda ^{-(H-1)}\overline{\rho }\leq \rho _{s}\leq \lambda ^{H-1}\overline{%
\rho }\text{ on }\Omega ^{2}.
\end{equation*}%
Thus $\rho _{0},\ldots ,\rho _{H-1}$ and $\overline{\rho }$ induce the same
equivalence relation. Their quotient metrics are bi-Lipschitz equivalent,
and each makes $\mathcal{T}$ a compact real tree with the same arcs as $(%
\mathcal{T},\overline{\rho })$.
\end{proposition}

\begin{proof}
By Definition\ \ref{def:substitution}, deleting the last letter maps
adjacent vertices to adjacent or equal vertices. Hence we have 
\begin{equation*}
d_{n}(\pi _{n}x,\pi _{n}y)\leq d_{n+k}(\pi _{n+k}x,\pi _{n+k}y)\text{ for }%
n\geq 1,\text{ }k\geq 0,\text{ }x,y\in \Omega .
\end{equation*}%
Let $0\leq s,t<H$ and choose $0\leq k<H$ with $s+k\equiv t$ $(\func{mod}H).$
Dividing by $\lambda ^{n}$ and applying Proposition~\ref%
{prop:uniform-phase-limits} along $n\equiv s$ $(\func{mod}H)$, we obtain 
\begin{equation*}
\rho _{s}\leq \lambda ^{k}\rho _{t}\leq \lambda ^{H-1}\rho _{t}.
\end{equation*}%
Averaging over $t$ gives $\rho _{s}\leq \lambda ^{H-1}\overline{\rho }$, and
averaging over $s$ gives $\overline{\rho }\leq \lambda ^{H-1}\rho _{t}.$
Thus each $\rho _{s}$ induces a metric on $\mathcal{T}$ bi-Lipschitz
equivalent to $\overline{\rho }$. Hence these metrics have the same topology
and the same arcs. By Lemma \ref{lem:mean}, $\rho _{s}$ is additive along
these arcs. As in the final paragraph of the proof of Lemma \ref{lem:mean},
the map $y\mapsto \rho _{s}(x,y)$ is an isometry from the arc $[x,z]$ onto $%
[0,\rho _{s}(x,z)]$. Hence $(\mathcal{T},\rho _{s})$ is a real tree.
\end{proof}

\begin{proof}[Proof of Theorem~\protect\ref{thm:phase-limits}]
By construction, $H=H_{\omega }$ depends only on $\omega $. For each initial
graph $G$ on $\Sigma ,$ let $\theta _{G}\in (r,1)$ be as in Propositions \ref%
{prop:phases} and \ref{prop:uniform-phase-limits}. Since there are only
finitely many such graphs, we have $\theta _{\omega }:=\max_{G}\theta _{G}<1$%
.

Fix $G$ and $0\leq s<H$. By Lemma~\ref{lem:mean} and Proposition~\ref%
{fib:phasezeros}, $(\mathcal{T},\rho _{s})$ is a nontrivial compact real
tree. Since $\kappa $ is surjective, $\Vert \rho _{s}\Vert _{\infty }=\func{%
diam}(\mathcal{T},\rho _{s})>0$. Define $Y_{s}^{\omega }:=\left( \mathcal{T}%
,\rho _{s}/\Vert \rho _{s}\Vert _{\infty }\right) .$ For $n\geq 1$ with $%
n\equiv s$ $(\func{mod}H)$, the surjectivity of $\pi _{n}$ and (\ref%
{eq:uniform-phase-limits}) imply 
\begin{equation}
\left\vert \lambda ^{-n}\Delta _{n}-\Vert \rho _{s}\Vert _{\infty
}\right\vert =\left\vert \Vert F_{n}\Vert _{\infty }-\Vert \rho _{s}\Vert
_{\infty }\right\vert \leq \Vert F_{n}-\rho _{s}\Vert _{\infty }=O(\theta
_{\omega }^{n}).  \label{eq:diam-limit}
\end{equation}%
The set $\mathcal{R}_{n}:=\{(\pi _{n}x,\kappa x):x\in \Omega \}$ is a
correspondence between $\mathsf{X}_{n}$ and $Y_{s}^{\omega }$. By the
triangle inequality and (\ref{eq:diam-limit}), we have%
\begin{equation}
\func{dis}\mathcal{R}_{n}=\left\Vert \frac{F_{n}}{\Vert F_{n}\Vert _{\infty }%
}-\frac{\rho _{s}}{\Vert \rho _{s}\Vert _{\infty }}\right\Vert _{\infty
}\leq \frac{\left\vert \Vert F_{n}\Vert _{\infty }-\Vert \rho _{s}\Vert
_{\infty }\right\vert +\Vert F_{n}-\rho _{s}\Vert _{\infty }}{\Vert \rho
_{s}\Vert _{\infty }}=O(\theta _{\omega }^{n}).
\label{eq:normalized-phase-distances}
\end{equation}%
It follows from (\ref{s4:correspondence}) that $d_{\mathrm{GH}}(\mathsf{X}%
_{n},Y_{s}^{\omega })\leq \tfrac{1}{2}\func{dis}\mathcal{R}_{n}=O(\theta
_{\omega }^{n}).$ The implied constant can be chosen uniformly over the
finitely many pairs $(G,s)$.
\end{proof}

\section{Isometry classes and GH convergence}

We prove Theorems~\ref{thm:phase-classification} and~\ref{thm:main}. Suppose
that $\lambda >1.$ By (\ref{eq:diam-limit}), the leading coefficients in the
diameter asymptotics are 
\begin{equation*}
t_{s}:=\func{diam}(\mathcal{T},\rho _{s})=\lim_{\substack{ n\rightarrow
\infty  \\ n\equiv s\text{ }(\func{mod}H)}}\frac{\Delta _{n}}{\lambda ^{n}}>0%
\text{ for }s\in \mathbb{Z}.
\end{equation*}%
As shown in the proof of Theorem~\ref{thm:phase-limits}, each phase limit $%
Y_{s}^{\omega }$ is isometric to $(\mathcal{T},\rho _{s}/t_{s})$. We show
that $(t_{s})_{s\in \mathbb{Z}}$ has least positive period $p_{\omega }$ and
that, for all $s,j\in \mathbb{Z}$, 
\begin{equation*}
Y_{s}^{\omega }\cong Y_{j}^{\omega }\Longleftrightarrow t_{i+j-s}=t_{i}\text{%
\ for every }i\in \mathbb{Z}.
\end{equation*}

Recall that $d=\overline{\rho }/\func{diam}(\mathcal{T},\overline{\rho })$.
Averaging (\ref{eq:phasecopy}) over $s$ implies that for $x,y\in \Omega $
and $a,b\in \Sigma ,$%
\begin{equation}
\lambda \overline{\rho }(ax,by)=%
\begin{cases}
\overline{\rho }(x,y), & a=b, \\ 
\overline{\rho }(x,\omega )+\overline{\rho }(\omega ,y), & a\neq b.%
\end{cases}
\label{eq:dis-form}
\end{equation}%
Thus $\iota _{a}(\kappa x):=\kappa (ax)$ defines a similarity of ratio $%
\lambda ^{-1}$ for $\overline{\rho }$ and its normalization $d.$ For $a\neq
b,$ one has $\kappa (ax)=\kappa (by)$ if and only if $\kappa x=\kappa y=o.$
Hence all $\iota _{a}(o)$ coincide. Denote their common value by $\xi .$
Since $\Omega =\cup _{a\in \Sigma }a\Omega ,$ 
\begin{equation}
\mathcal{T}=\bigcup_{a\in \Sigma }\iota _{a}(\mathcal{T}),\text{ }\iota _{a}(%
\mathcal{T})\cap \iota _{b}(\mathcal{T})=\{\xi \}\text{ for distinct }a,b.
\label{eq:tree-copies}
\end{equation}%
The distance formula (\ref{eq:dis-form}) and the triangle inequality give $%
\overline{\rho }(x,y)\leq \lambda \overline{\rho }(ax,by),$ and hence the
shift $\sigma $ induces a $\lambda $-Lipschitz map $f:\mathcal{T}\rightarrow 
\mathcal{T}$, given by $f(\kappa x)=\kappa (\sigma x).$ It follows that 
\begin{equation}
f|_{\iota _{a}(\mathcal{T})}=\iota _{a}^{-1}\text{, }f(\xi )=o.
\label{eq:tree-shift}
\end{equation}%
In particular, $f^{-1}(\{z\})=\{\iota _{a}(z):a\in \Sigma \}$ has at most $%
\left\vert \Sigma \right\vert $ elements. By (\ref{eq:tree-copies}), the
sets $\iota _{a}(\mathcal{T})\setminus \{\xi \}$ form a finite partition of $%
\mathcal{T}\setminus \{\xi \}$\ into relatively closed, hence relatively
open, sets. Consequently, the closure of each connected component of $%
\mathcal{T}\setminus \{\xi \}$ is contained in some $\iota _{a}(\mathcal{T}%
), $ on which $f=\iota _{a}^{-1}$ is a similarity of ratio $\lambda .$

\begin{lemma}
\label{lem:tree-dynamics}Suppose that $\lambda >1.$ The closed convex hull $%
T:=\overline{\func{hull}}\{f^{i}(o):i\geq 0\}$ is nontrivial, contains $\xi $
and satisfies $f(T)=T.$
\end{lemma}

\begin{proof}
By Corollary \ref{cor:phase-average}, the points $o=\kappa \omega $ and $%
f(o)=\kappa (\sigma \omega )$ are distinct. Thus $T$ is a nontrivial compact
subtree.

For $z\neq \xi ,$ the set $[\xi ,z]\setminus \{\xi \}$ is contained in a
single component of $\mathcal{T}\setminus \{\xi \}.$ Hence $f([\xi
,z])=[o,f(z)].$ This also holds for $z=\xi .$ If $x,y\in \{f^{i}(o):i\geq
0\},$ then 
\begin{equation*}
f([x,y])\subset \lbrack f(x),o]\cup \lbrack o,f(y)]\subset T.
\end{equation*}%
By continuity, we have $f(T)\subset T.$ If $\xi \notin T,$ then $T$ is
contained in a single component of $\mathcal{T}\setminus \{\xi \}.$ It
follows that 
\begin{equation*}
\lambda \func{diam}_{d}T=\func{diam}_{d}f(T)\leq \func{diam}_{d}T,
\end{equation*}%
which contradicts $\lambda >1$ and $\func{diam}_{d}T>0.$ Thus $\xi \in T.$

The set $f(T)$ is compact and connected, hence a closed convex subset of $T$
containing $o=f(\xi )$ and all $f^{i}(o).$ Thus $T\subset f(T),$ and the
reverse inclusion gives $f(T)=T.$
\end{proof}

We next estimate the growth rate of words obtained by inserting a fixed
block before each letter of an arbitrary word. No growth assumption is
needed here. Fix an integer $p\geq 2$ and a word $u=u_{1}\cdots u_{p-1}\in
\Sigma ^{p-1}$. Set 
\begin{equation*}
\mathcal{C}_{u}:=\{u\tau _{1}u\tau _{2}\cdots :\tau \in \Omega \},\text{ }%
\mathcal{P}_{p}:=\{(i,j)\in \mathcal{P}:j<p\}.
\end{equation*}%
Equip $\mathbb{R}^{\mathcal{P}_{p}}$ with the supremum norm. For $z\in 
\mathbb{R}^{\mathcal{P}_{p}}$, set $z(j,i):=z(i,j)$ for $0\leq i<j<p$ and $%
z(i,i):=0$ for $0\leq i<p,$ and then extend $z$ $p$-periodically in each
variable. Define the nonnegative matrix $P_{u}$ on $\mathbb{R}^{\mathcal{P}%
_{p}}$ by 
\begin{equation*}
(P_{u}z)(i,j):=%
\begin{cases}
z(i+1,j+1), & j<p-1,\text{ }u_{i+1}=u_{j+1}, \\ 
z(0,i+1)+z(0,j+1), & j<p-1,\text{ }u_{i+1}\neq u_{j+1}, \\ 
z(0,i+1), & j=p-1%
\end{cases}%
,\text{ }(i,j)\in \mathcal{P}_{p}.
\end{equation*}

When comparing different control words, we keep the initial graph $G$ fixed.
For $\eta \in \Omega ,$ write $\mathcal{A}^{\eta }$ for the adjacency
operator of $\mathcal{G}_{\eta }$ and $D_{n}^{\eta }$ for the two-point
distances associated with $\eta .$ Set%
\begin{equation*}
\mathcal{P}^{=}=\{(i,j)\in \mathcal{P}:i\equiv j\text{ }(\func{mod}p)\},%
\text{ }\mathcal{P}^{\neq }=\mathcal{P}\setminus \mathcal{P}^{=}.
\end{equation*}

If $\eta \in \mathcal{C}_{u},$ then every edge $(i,j)\rightarrow (i^{\prime
},j^{\prime })$ in $\mathcal{G}_{\eta }$ satisfies%
\begin{equation}
i\equiv j\text{ }(\func{mod}p)\Longrightarrow i^{\prime }\equiv j^{\prime
}\equiv i+1\text{ }(\func{mod}p).  \label{eq:common-residue-step}
\end{equation}%
Indeed, let $l\in \{0,\ldots ,p-1\}$ be the common residue of $i$ and $j.$
If $l<p-1,$ then $\eta _{i+1}=\eta _{j+1}=u_{l+1},$ so the unique
out-neighbor of $(i,j)\ $is $(i+1,j+1).$ If $l=p-1,$ then $p$ divides both $%
i+1$ and $j+1,$ and hence both coordinates of every out-neighbor.

\begin{lemma}
\label{lem:templatelower} For every $a\in \Sigma ,$ we have 
\begin{equation*}
1\leq \func{spr}P_{u}=\lambda _{(ua)^{\infty }}=\min_{\eta \in \mathcal{C}%
_{u}}\lambda _{\eta }.
\end{equation*}
\end{lemma}

\begin{proof}
Let $\eta \in \mathcal{C}_{u}.$ For $z\in \mathbb{R}^{\mathcal{P}_{p}}$ we
claim that%
\begin{equation}
\mathcal{A}^{\eta }z=P_{u}z\text{ on }\mathcal{P},  \label{eq:AequlP}
\end{equation}%
where both $z$ and $P_{u}z$ are extended as above.

By (\ref{eq:common-residue-step}), every out-neighbor of a vertex in $%
\mathcal{P}^{=}$ belongs to $\mathcal{P}^{=}.$ Since the extensions of $z$
and $P_{u}z$ vanish on $\mathcal{P}^{=},$ one has $(\mathcal{A}^{\eta
}z)(i,j)=0=(P_{u}z)(i,j)$ for $(i,j)\in \mathcal{P}^{=}.$

For $(i,j)\in \mathcal{P}^{\neq },$ let $0\leq t<s<p$ be the residues of $%
i,j $ in increasing order. If $s<p-1,$ then $\{\eta _{i+1},\eta
_{j+1}\}=\{u_{t+1},u_{s+1}\}.$ By (\ref{eq:transitions}) and the symmetric
periodic extension of $z$, one has 
\begin{equation*}
(\mathcal{A}^{\eta }z)(i,j)=%
\begin{cases}
z(t+1,s+1), & u_{t+1}=u_{s+1}, \\ 
z(0,t+1)+z(0,s+1), & u_{t+1}\neq u_{s+1}.%
\end{cases}%
\end{equation*}%
If $s=p-1,$ then exactly one out-neighbor belongs to $\mathcal{P}^{\neq }$,
with residues $0,t+1.$ Since $z$ vanishes on $\mathcal{P}^{=},$ we have 
\begin{equation*}
(\mathcal{A}^{\eta }z)(i,j)=z(0,t+1).
\end{equation*}%
By the definition of $P_{u}$ and the symmetric periodic extension of $%
P_{u}z, $ we obtain 
\begin{equation*}
(\mathcal{A}^{\eta }z)(i,j)=(P_{u}z)(t,s)=(P_{u}z)(i,j)\text{ for }(i,j)\in 
\mathcal{P}^{\neq }.
\end{equation*}
This proves (\ref{eq:AequlP}).

The constant-one vector on $\mathcal{P}_{p}$ extends to $\mathbf{1}_{%
\mathcal{P}^{\neq }}.$ Since $P_{u}\mathbf{1}\geq \mathbf{1}$, positivity
and (\ref{eq:AequlP}) imply 
\begin{equation*}
1\leq \Vert P_{u}^{k}\Vert =\Vert P_{u}^{k}\mathbf{1}\Vert _{\infty }=\Vert (%
\mathcal{A}^{\eta })^{k}\mathbf{1}_{\mathcal{P}^{\neq }}\Vert _{\infty }\leq
\Vert (\mathcal{A}^{\eta })^{k}\Vert \text{ for }k\geq 1.
\end{equation*}%
The spectral radius formula and Proposition \ref{lem:growth} then give $%
1\leq \func{spr}P_{u}\leq \lambda _{\eta }.$

Fix $a\in \Sigma $ and let $w:=(ua)^{\infty }.$ Since $\sigma ^{p}w=w,$ $%
D_{n}^{w}$ is the symmetric periodic extension of $D_{n}^{w}|_{\mathcal{P}%
_{p}}$ defined above. By the distance recursion $D_{n+1}^{w}=\mathcal{A}%
^{w}D_{n}^{w}+b_{w}$ and (\ref{eq:AequlP}), we obtain%
\begin{equation}
D_{n}^{w}|_{\mathcal{P}_{p}}=\sum_{k=0}^{n-1}P_{u}^{k}(b_{w}|_{\mathcal{P}%
_{p}})\text{ for }n\geq 0.  \label{eq:sun_P}
\end{equation}%
For $t>\func{spr}P_{u},$ we have $t>1$ and $\Vert P_{u}^{k}\Vert =O(t^{k}).$
It follows from (\ref{eq:sun_P}) that $%
B_{n+1}^{w}=1+D_{n}^{w}(0,1)=O(t^{n}). $ Thus Proposition \ref{lem:growth}
implies $\lambda _{w}\leq t.$ Letting $t\downarrow \func{spr}P_{u}$, we
obtain 
\begin{equation*}
\lambda _{w}=\func{spr}P_{u}=\min_{\eta \in \mathcal{C}_{u}}\lambda _{\eta }.%
\qedhere
\end{equation*}
\end{proof}

\begin{lemma}
\label{bone:gap} If $\varrho :=\func{spr}P_{u}>1$, then $\varrho \geq
2^{1/(p-1)}>2^{1/p}.$
\end{lemma}

\begin{proof}
Let $a\in \Sigma $ and $w:=(ua)^{\infty }.$ By Lemma~\ref{lem:templatelower}%
, $\lambda _{w}=\varrho >1$. The pseudometric 
\begin{equation*}
\delta (i,j):=\overline{\rho }_{w}(\sigma ^{i}w,\sigma ^{j}w),\text{ }%
i,j\geq 0,
\end{equation*}%
is nonzero by Corollary~\ref{cor:phase-average} and satisfies (\ref%
{eq:shift-alternatives}) by (\ref{eq:dis-form}) applied to $w$. Since $%
\sigma ^{p}w=w$, we have $\delta (0,p)=0$. It follows from Lemma~\ref%
{lem:period-gap} that $\varrho ^{p-1}\geq 2$.
\end{proof}

\begin{proposition}
\label{mu:paddinggrowth} Let $p\geq 2$, $u\in \Sigma ^{p-1}$ and $\tau \in
\Omega $. If $\omega =u\tau _{1}u\tau _{2}\cdots $, then%
\begin{equation}
D_{n}^{\omega }(pi+r,pj+r)=D_{\lfloor (n+r)/p\rfloor }^{\tau }(i,j)
\label{s3:compression}
\end{equation}%
for $n\geq 0$, $(i,j)\in \mathcal{P}$ and $0\leq r<p$. Moreover, we have $%
\lambda _{\omega }=\max \{\func{spr}P_{u},\lambda _{\tau }^{1/p}\}.$
\end{proposition}

\begin{proof}
For $n\geq 0$ and $0\leq r<p,$ set 
\begin{equation*}
F_{n,r}(i,j):=D_{n}^{\omega }(pi+r,pj+r)\text{ for }(i,j)\in \mathcal{P}.
\end{equation*}%
The letters at positions $pi+r+1$ and $pj+r+1$ are both $u_{r+1}$ if $r<p-1$%
, and are $\tau _{i+1}$ and $\tau _{j+1}$ if $r=p-1$. By (\ref{eq:Drec}) and
(\ref{eq:transitions}), we have $F_{0,r}=0$ and 
\begin{equation*}
F_{n+1,r}=%
\begin{cases}
F_{n,r+1}, & 0\leq r<p-1, \\ 
\mathcal{A}^{\tau }F_{n,0}+b_{\tau }, & r=p-1.%
\end{cases}%
\end{equation*}%
The functions $D_{\left\lfloor (n+r)/p\right\rfloor }^{\tau }$ satisfy the
same recursion and initial conditions, which proves (\ref{s3:compression}).
In particular, $B_{j+1}^{\tau }=1+D_{pj}^{\omega }(0,p)\leq 1+\Delta
_{pj}^{\omega }$ for $j\geq 1.$ Proposition~\ref{lem:growth} and Lemma~\ref%
{lem:templatelower} then give $\lambda _{\omega }\geq \max \{\lambda _{\tau
}^{1/p},\func{spr}P_{u}\}$.

For the reverse inequality, write $I:=\mathcal{P}^{\neq }$ and $J:=\mathcal{P%
}^{=}$ for the modulus $p$. The symmetric periodic extension of $\mathbf{1}$
on $\mathcal{P}_{p}$ is $\mathbf{1}_{I}$. By (\ref{eq:AequlP}), $(\mathcal{A}%
_{II}^{\omega })^{k}\mathbf{1}$ is the restriction to $I$ of the symmetric
periodic extension of $P_{u}^{k}\mathbf{1}.$ It follows that 
\begin{equation*}
\Vert (\mathcal{A}_{II}^{\omega })^{k}\Vert =\Vert (\mathcal{A}_{II}^{\omega
})^{k}\mathbf{1}\Vert _{\infty }=\Vert P_{u}^{k}\mathbf{1}\Vert _{\infty
}=\Vert P_{u}^{k}\Vert \text{ for }k\geq 0.
\end{equation*}

Fix $t>\max \{\func{spr}P_{u},\lambda _{\tau }^{1/p}\}$. Then $t>1$ and $%
\Vert P_{u}^{k}\Vert =O(t^{k})$ by the spectral radius formula. Using (\ref%
{s3:compression}) and Proposition~\ref{lem:growth}, we have 
\begin{equation*}
\Vert D_{n,J}^{\omega }\Vert _{\infty }\leq \max_{0\leq r<p}\Delta _{\lfloor
(n+r)/p\rfloor }^{\tau }=O(t^{n}).
\end{equation*}%
Restricting the distance recursion (\ref{eq:Drec}) to $I,$ we obtain $%
D_{n+1,I}^{\omega }=\mathcal{A}_{II}^{\omega }D_{n,I}^{\omega }+\mathcal{A}%
_{IJ}^{\omega }D_{n,J}^{\omega }+b_{\omega ,I},$ where the sum of the last
two terms has norm $O(t^{n})$. Iteration from $D_{0}^{\omega }=0$ therefore
gives 
\begin{equation*}
\left\Vert D_{n,I}^{\omega }\right\Vert _{\infty }\leq
C_{t}\sum_{k=0}^{n-1}t^{k}t^{n-1-k}=C_{t}nt^{n-1}\text{ for }n\geq 1.
\end{equation*}%
Since $(0,1)\in I,$ we have $\lambda _{\omega }\leq t$ by Proposition \ref%
{lem:growth}$.$ Letting $t\downarrow \max \{\func{spr}P_{u},\lambda _{\tau
}^{1/p}\}$ proves the formula.
\end{proof}

For $\lambda >1$ and $n\geq 1$, divide $D_{n+1}=\mathcal{A}D_{n}+b_{\omega }$
by $\lambda ^{n}$ and let $n\rightarrow \infty $ along $n\equiv s$ $(\func{%
mod}H)$. By (\ref{eq:phaseB}) and the boundedness of $\mathcal{A}$, one has%
\begin{equation}
\mathcal{A}\mathbf{V}_{s}=\lambda \mathbf{V}_{s+1}\text{ for }s\in \mathbb{Z}%
.  \label{eq:phase-vector-recursion}
\end{equation}%
The following lemma establishes the base case $\ell =0$ for the induction on 
$\ell $ in (\ref{eq:least-phase-index}).

\begin{lemma}
\label{lem:mainphase} Suppose that $\mathfrak{g}(\omega )=1$. Then $\mathbf{V%
}_{0}=\cdots =\mathbf{V}_{H-1}.$
\end{lemma}

We prove Lemma~\ref{lem:mainphase} in Section~\ref{subsec:g(omega)=1}.

\subsection{Proofs of Theorems~\protect\ref{thm:phase-classification} and~%
\protect\ref{thm:main}}

\begin{lemma}
\label{lem:period-termination} Suppose that $\lambda _{\omega }>1$. Then
there exists an integer $\ell \geq 0$ such that $m_{\ell }=1$ and $m_{i}>1$
for $0\leq i<\ell .$ Moreover, $\lambda _{v^{(i+1)}}=\lambda
_{v^{(i)}}^{m_{i}}$ for $0\leq i<\ell .$
\end{lemma}

\begin{proof}
Suppose that $m_{i}>1$ and set $u:=(v_{1}^{(i)})^{m_{i}-1}$. Since $%
v_{j}^{(i)}=v_{1}^{(i)}$ whenever $m_{i}\nmid j$, we have $%
v^{(i)}=uv_{1}^{(i+1)}uv_{2}^{(i+1)}\cdots .$ As $u$ is constant, each row
of $P_{u}$ has sum one, and hence $\func{spr}P_{u}=1$. By Propositions~\ref%
{lem:growth} and~\ref{mu:paddinggrowth}, 
\begin{equation*}
\lambda _{v^{(i)}}=\max \{1,\lambda _{v^{(i+1)}}^{1/m_{i}}\}=\lambda
_{v^{(i+1)}}^{1/m_{i}}.
\end{equation*}%
Thus, for every $k\geq 0$ for which $v^{(k)}$ is defined, one has 
\begin{equation*}
2\geq \lambda _{v^{(k)}}=\lambda _{\omega }^{\prod_{i=0}^{k-1}m_{i}}\geq
\lambda _{\omega }^{2^{k}}.
\end{equation*}%
Since $\lambda _{\omega }>1$, there is a largest such integer $\ell $. By
the definition of $v^{(i+1)}$, we have $m_{i}>1$ for $0\leq i<\ell $ and $%
m_{\ell }\leq 1$. Since $\lambda _{v^{(\ell )}}>1$, the word $v^{(\ell )}$
is nonconstant. Hence $m_{\ell }=1$.
\end{proof}

For $\tau \in \Omega $ with $\lambda _{\tau }>1$, let $H_{\tau }$ and $%
\mathbf{V}_{i}^{\tau }$ be as in Proposition~\ref{prop:phases} for $\tau $,
with $i$ taken modulo $H_{\tau }$. Write $a_{i}^{\tau }:=\mathbf{V}%
_{i}^{\tau }(0,1)>0$\ for $i\in \mathbb{Z}$ and $a_{s}:=a_{s}^{\omega }$.

\begin{proposition}
\label{prop:least-period} Suppose that $\lambda>1$. Then $p_\omega$ is the
least positive period of each of the sequences $(t_s)_{s\in\mathbb{Z}}$, $%
(\rho_s)_{s\in\mathbb{Z}}$ and $(\mathbf{V}_s)_{s\in\mathbb{Z}}$.
\end{proposition}

\begin{proof}
By Corollary~\ref{coro:address}, every period of $(\mathbf{V}_{s})$ is a
period of $(\rho _{s})$ and hence of $(t_{s})$.

By (\ref{eq:diam}), we have $\Delta _{n+2}-\Delta _{n+1}=2D_{n}(0,1)+2C_{0}$
for $n\geq 0.$ It follows from (\ref{eq:phaseB}) and (\ref{eq:diam-limit})
that 
\begin{equation*}
2a_{s}=\lambda ^{2}t_{s+2}-\lambda t_{s+1}.
\end{equation*}%
Thus every period of $(t_{s})$ is a period of $(a_{s})$.

It therefore suffices to prove that $p_{\omega }$ is a period of $(\mathbf{V}%
_{s})$ and divides every positive period of $(a_{s})$. We argue by induction
on $\ell $ in (\ref{eq:least-phase-index}). If $\ell =0$, then $\mathfrak{g}%
(\omega )=1$ and $p_{\omega }=1$, so both assertions follow from Lemma~\ref%
{lem:mainphase}.

Suppose that $\ell \geq 1$ and write $m:=\mathfrak{g}(\omega )$ and $\tau
:=v^{(1)}=(\omega _{mj})_{j\geq 1}.$ By Lemma~\ref{lem:period-termination}, $%
m>1$ and $\lambda _{\tau }=\lambda ^{m}>1$. The recursion starting from $%
\tau $ terminates after $\ell -1$ steps, and (\ref{eq:least-phase-index})
gives $p_{\omega }=mp_{\tau }$.

Let $h:=\min \{j\geq 2:\omega _{j}\neq \omega _{1}\},$ $\Theta _{s}:=\mathbf{%
V}_{s}(0,h).$ Then $m\mid h$. By (\ref{eq:transitions}), the unique directed
walk of length $h-2$ from $(0,1)$ ends at $(h-2,h-1)$. Both $(h-2,h-1)$ and $%
(0,h-1)$ are mismatch vertices. Applying (\ref{eq:phase-vector-recursion})
along the walk and at these vertices gives 
\begin{equation*}
\lambda ^{h-1}a_{s+h-1}=\mathbf{V}_{s}(0,h-1)+\Theta _{s},\text{ }\lambda 
\mathbf{V}_{s+1}(0,h-1)=a_{s}+\Theta _{s}.
\end{equation*}%
For $h=2$ the walk has length zero and the two vertices coincide. Replacing $%
s$ by $s+1$ in the first equality and using the second, we obtain 
\begin{equation}
\lambda ^{h}a_{s+h}-a_{s}=\Theta _{s}+\lambda \Theta _{s+1}.
\label{eq:phase-first-difference}
\end{equation}%
Summing (\ref{eq:phase-first-difference}) over a period, we have 
\begin{equation}
(1+\lambda )\sum_{s=0}^{H-1}\Theta _{s}=(\lambda
^{h}-1)\sum_{s=0}^{H-1}a_{s}>0.  \label{eq:phase-positive}
\end{equation}

Fix $i\in \mathbb{Z}$, $0\leq r<m$ and $j\geq 1$. By (\ref{s3:compression})
and $\lambda _{\tau }=\lambda ^{m}$, 
\begin{equation*}
\lambda ^{-(mN+r)}D_{mN+r}^{\omega }(0,mj)=\lambda ^{-r}\lambda _{\tau
}^{-N}D_{N}^{\tau }(0,j).
\end{equation*}%
Letting $N\rightarrow \infty $ along $N\equiv i$ $(\func{mod}HH_{\tau })$
and applying (\ref{eq:phaseB}) to both words, we obtain 
\begin{equation}
\mathbf{V}_{mi+r}(0,mj)=\lambda ^{-r}\mathbf{V}_{i}^{\tau }(0,j).
\label{eq:phase-theta}
\end{equation}

Let $L$ be a positive period of $(a_{s})$. By (\ref%
{eq:phase-first-difference}), 
\begin{equation*}
\Theta _{s+L+1}-\Theta _{s+1}=-\lambda ^{-1}(\Theta _{s+L}-\Theta _{s}).
\end{equation*}%
Iterating $H$ times and using $\lambda >1$ and $H$-periodicity, we obtain $%
\Theta _{s+L}=\Theta _{s}$. By (\ref{eq:phase-theta}) with $j=h/m$, we have 
\begin{equation*}
\Theta _{mi+r}=\lambda ^{-r}\Theta _{mi}\text{ for }i\in \mathbb{Z}\text{
and }0\leq r<m.
\end{equation*}%
Thus by (\ref{eq:phase-positive}), the maximum of $(\Theta _{s})$ is
positive and is attained only at multiples of $m$. If it is attained at $s$,
it is also attained at $s+L$, so $m\mid L$.

If $h=m$, then $\Theta _{mi}=a_{i}^{\tau }$ by (\ref{eq:phase-theta}). Hence 
$L/m$ is a period of $(a_{i}^{\tau })$ and $p_{\tau }\mid L/m$ by induction.
If $h>m$, then $\tau _{1}=\omega _{m}=\omega _{1}$, whence 
\begin{equation*}
\mathfrak{g}(\tau )=\gcd \{j/m:j\geq 1,\ \omega _{j}\neq \omega _{1}\}=1.
\end{equation*}%
In this case $p_{\tau }=1$. Thus $p_{\omega }=mp_{\tau }$ divides $L$.

Set $\mathbf{Z}_{s}:=\mathbf{V}_{s+p_{\omega }}-\mathbf{V}_{s}$. By (\ref%
{eq:phase-theta}) and the induction hypothesis, we have 
\begin{equation*}
\mathbf{Z}_{mi+r}(0,mj)=\lambda ^{-r}(\mathbf{V}_{i+p_{\tau }}^{\tau }(0,j)-%
\mathbf{V}_{i}^{\tau }(0,j))=0
\end{equation*}%
for every $i\in \mathbb{Z}$, $0\leq r<m$ and $j\geq 1$. At a mismatch vertex 
$(u,v)$, at least one of $u+1$ and $v+1$ is divisible by $m$, since $\omega
_{j}=\omega _{1}$ whenever $m\nmid j$. By (\ref{eq:transitions}), at least
one out-neighbor of $(u,v)$ therefore has the form $(0,mj)$. At a vertex
where the letters agree, the out-degree is one. Thus each coordinate of $%
\mathcal{A}\mathbf{Z}_{s}$ contains at most one nonzero summand, and (\ref%
{eq:phase-vector-recursion}) gives 
\begin{equation*}
\lambda \Vert \mathbf{Z}_{s+1}\Vert _{\infty }=\Vert \mathcal{A}\mathbf{Z}%
_{s}\Vert _{\infty }\leq \Vert \mathbf{Z}_{s}\Vert _{\infty }.
\end{equation*}%
Taking the maximum over $0\leq s<H$ and using $\lambda >1$, we have $\mathbf{%
Z}_{s}=0$ for every $s$. This completes the induction.
\end{proof}

We next show that an isometry between two phase limits forces the difference
of their indices to be a period of $(t_{s})$. We use the following
cancellation property of compact real trees.

Let $(Y,d_{Y})$ be a compact real tree with a distinguished point $o_{Y}$.
Write $W_{Y}:=W_{q}(Y,d_{Y},o_{Y})$ for the quotient of $\Sigma \times Y$
obtained by identifying the points $(a,o_{Y})$ $(a\in \Sigma ),$ where $%
q=\left\vert \Sigma \right\vert \geq 2.$ Denote the class of $(a,x)$ by $%
\jmath _{a}(x)$ and the common class of the points $(a,o_{Y})$ by $%
o_{W_{Y}}. $ With the metric 
\begin{equation}
d_{W_{Y}}(\jmath _{a}x,\jmath _{b}y):=%
\begin{cases}
d_{Y}(x,y), & a=b, \\ 
d_{Y}(x,o_{Y})+d_{Y}(o_{Y},y), & a\neq b,%
\end{cases}
\label{eq:Wq-metric}
\end{equation}%
$W_{Y}$ is a compact real tree.

\begin{figure}[tbph]
\includegraphics[width=0.6\textwidth]{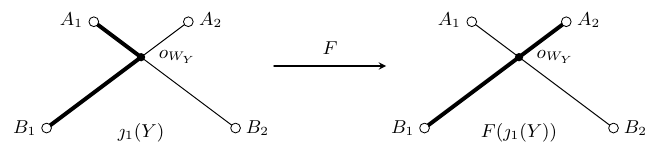}
\caption{An isometry need not permute the copies of $Y$.}
\label{fig2}
\end{figure}

In Fig.~\ref{fig2}, take $\Sigma =\{1,2\}$ and $Y=[-1,2]$ with root $0$. For 
$i=1,2$, set $A_{i}:=\jmath _{i}(-1)$ and $B_{i}:=\jmath _{i}(2).$ Then $%
\jmath _{i}(Y)=[A_{i},B_{i}]$. Let $F$ interchange $[o_{W_{Y}},A_{1}]$ and $%
[o_{W_{Y}},A_{2}]$ by matching points at equal distances from $o_{W_{Y}}$
and fix $[B_{1},B_{2}]$ pointwise. By (\ref{eq:Wq-metric}), $F$ is an
isometry of $W_{Y}$. However, 
\begin{equation*}
F([A_{1},B_{1}])=[A_{2},B_{1}]\notin \{[A_{1},B_{1}],[A_{2},B_{2}]\}.
\end{equation*}

\begin{lemma}
\label{uc:cancellation} Let $(Y,d_{Y})$ and $(Z,d_{Z})$ be nontrivial
compact real trees with $o_{Y}\in Y$ and $o_{Z}\in Z$. If $%
W_{q}(Y,d_{Y},o_{Y})$ and $W_{q}(Z,d_{Z},o_{Z})$ are isometric, then there
exists an isometry $\psi :Y\rightarrow Z$ satisfying $\psi (o_{Y})=o_{Z}$.
\end{lemma}

\begin{proof}
Write $W_{Z}:=W_{q}(Z,d_{Z},o_{Z}),$ and let $F:W_{Y}\rightarrow W_{Z}$ be
an isometry. For $R_{Y}:=\max_{y\in Y}d_{Y}(o_{Y},y)$, we have 
\begin{equation*}
\max_{z\in W_{Y}}d_{W_{Y}}(x,z)=d_{W_{Y}}(x,o_{W_{Y}})+R_{Y}\text{ for }x\in
W_{Y}.
\end{equation*}%
The triangle inequality gives the upper bound. For $x=\jmath _{a}(y),$
equality is attained at $\jmath _{b}(y_{\ast }),$ where $b\neq a$ and $%
d_{Y}(o_{Y},y_{\ast })=R_{Y}$. Thus $o_{W_{Y}}$ is the unique minimizer of
the left-hand side. The same characterization in $W_{Z}$ gives $%
F(o_{W_{Y}})=o_{W_{Z}}.$

Let $C$ be a component of $Y\setminus \{o_{Y}\}.$ Since $C$ is closed in $%
Y\setminus \{o_{Y}\}$ and $(o_{Y},x]\subset C$ for every $x\in C,$ its
closure in $Y$ is the compact subtree $\overline{C}=C\cup \{o_{Y}\}.$
Consider all pairs $(\overline{C},o_{Y})$ and $(\overline{D},o_{Z}),$ where $%
C$ and $D$ range over the components of $Y\setminus \{o_{Y}\}$ and $%
Z\setminus \{o_{Z}\},$ respectively. Two such pairs $(K,o)$ and $(K^{\prime
},o^{\prime })$ belong to the same class if and only if there is an isometry 
$\varphi :K\longrightarrow K^{\prime }$ such that $\varphi (o)=o^{\prime }.$
For each class $\tau ,$ let $m_{Y}(\tau )$ denote the number of components $%
C $ of $Y\setminus \{o_{Y}\}$ for which $(\overline{C},o_{Y})\in \tau ,$ and
define $m_{Z}(\tau )$ analogously. Both $m_{Y}(\tau )$ and $m_{Z}(\tau )$
are finite for every $\tau .$ In fact, if $m_{Y}(\tau )>0,$ choose a
component $C_{0}$ with $(\overline{C_{0}},o_{Y})\in \tau $ and a point $%
x_{0}\in C_{0}.$ Write $r:=d_{Y}(o_{Y},x_{0})>0.$ For each component $C$ of
class $\tau ,$ an isometry from $\overline{C_{0}}$ onto $\overline{C}$
fixing $o_{Y}$ maps $x_{0}$ to a point $x_{C}\in C$ at distance $r$ from $%
o_{Y}.$ For distinct components $C,C^{\prime }$ of class $\tau $ in $%
Y\setminus \{o_{Y}\},$ we have $o_{Y}\in \lbrack x_{C},x_{C^{\prime }}],$
and hence $d_{Y}(x_{C},x_{C^{\prime }})=2r.$ Since $Y$ is compact and $r>0$,
the set of points $x_{C}$ is finite. Thus $m_{Y}(\tau )<\infty .$ The same
argument gives $m_{Z}(\tau )<\infty .$

The components of $W_{Y}\setminus \{o_{W_{Y}}\}$ are precisely the sets $%
\jmath _{a}(C),$ where $a\in \Sigma $ and $C$ ranges over the components of $%
Y\setminus \{o_{Y}\}.$ The restriction of $\jmath _{a}$ to $\overline{C}$ is
an isometry onto $\overline{\jmath _{a}(C)}$ and maps $o_{Y}$ to $o_{W_{Y}}.$
The same description holds for $W_{Z}.$ Since $F(o_{W_{Y}})=o_{W_{Z}},$ the
isometry $F$ maps the components of $W_{Y}\setminus \{o_{W_{Y}}\}$
bijectively onto those of $W_{Z}\setminus \{o_{W_{Z}}\}.$ If $F$ maps a copy
of $C$ onto a copy of $D,$ its restriction to their closures induces an
isometry $\overline{C}\longrightarrow \overline{D}$ mapping $o_{Y}$ to $%
o_{Z}.$ Hence $(\overline{C},o_{Y})$ and $(\overline{D},o_{Z})$ belong to
the same class. Counting the $q$ copies of each component shows that $%
qm_{Y}(\tau )=qm_{Z}(\tau )$ for every $\tau .$ Since $m_{Y}(\tau )$ and $%
m_{Z}(\tau )$ are finite, we have $m_{Y}(\tau )=m_{Z}(\tau ).$

For each class $\tau $, take a bijection between the components of class $%
\tau $ in $Y\setminus \{o_{Y}\}$ and $Z\setminus \{o_{Z}\}$. For each
matched pair $C,D$, choose an isometry $\overline{C}\rightarrow \overline{D}$
mapping $o_{Y}$ to $o_{Z}$. Distinct component closures in $Y$ meet only at $%
o_{Y}$, so the chosen isometries define a map $\psi :Y\rightarrow Z$ with $%
\psi (o_{Y})=o_{Z}$. Its restriction to each $C$ is a bijection onto its
matched component $D$, hence $\psi $ is bijective. By construction, $\psi $
preserves distances within each $\overline{C}$. If $x$ and $y$ lie in
distinct components of $Y\setminus \{o_{Y}\}$, then $\psi (x)$ and $\psi (y)$
lie in distinct components of $Z\setminus \{o_{Z}\}$, and 
\begin{equation*}
d_{Z}(\psi (x),\psi (y))=d_{Z}(\psi (x),o_{Z})+d_{Z}(o_{Z},\psi
(y))=d_{Y}(x,o_{Y})+d_{Y}(o_{Y},y)=d_{Y}(x,y).
\end{equation*}%
Thus $\psi $ is an isometry with $\psi (o_{Y})=o_{Z}$.
\end{proof}

\begin{lemma}
\label{uc:phasediameters} Suppose that $\lambda >1$ and let $s,j\in \mathbb{Z%
}$. If $Y_{s}^{\omega }\cong Y_{j}^{\omega }$, then $t_{i+j-s}=t_{i}$ for $%
i\in \mathbb{Z}.$
\end{lemma}

\begin{proof}
For $k\in \mathbb{Z}$ and $c>0$, the map $\jmath _{a}(x)\mapsto \iota
_{a}(x) $ induces an isometry 
\begin{equation}
W_{q}\left( \mathcal{T},\frac{\rho _{k-1}}{\lambda c},o\right) \cong \left( 
\mathcal{T},\frac{\rho _{k}}{c}\right) .  \label{uc:wedgephase}
\end{equation}%
Indeed, $\iota _{a}(o)=\xi $ for every $a\in \Sigma $, so the map is well
defined. It is bijective by (\ref{eq:tree-copies}) and preserves distances
by (\ref{eq:phasecopy}) and (\ref{eq:Wq-metric}).

We claim that for every $n\geq 0$, 
\begin{equation*}
\left( \mathcal{T},\frac{\rho _{s-n}}{\lambda ^{n}t_{s}}\right) \cong \left( 
\mathcal{T},\frac{\rho _{j-n}}{\lambda ^{n}t_{j}}\right) .
\end{equation*}%
For $n=0$ this is the hypothesis $Y_{s}^{\omega }\cong Y_{j}^{\omega }$. If
the claim holds for $n$, apply (\ref{uc:wedgephase}) with $%
(k,c)=(s-n,\lambda ^{n}t_{s})$ and $(k,c)=(j-n,\lambda ^{n}t_{j})$. Lemma~%
\ref{uc:cancellation} then gives the claim for $n+1$.

Comparing the diameters of these spaces, we have $%
t_{s-n}/t_{s}=t_{j-n}/t_{j} $ for $n\geq 0.$ Summing over $0\leq n<H$ and
using $H$-periodicity, we obtain 
\begin{equation*}
\left( \frac{1}{t_{s}}-\frac{1}{t_{j}}\right) \sum_{i=0}^{H-1}t_{i}=0.
\end{equation*}%
Since $t_{i}>0$ for every $i$, we have $t_{s}=t_{j}$ and hence $%
t_{s-n}=t_{j-n}$ for all $n\geq 0$. As $s-n$ runs through all residue
classes modulo $H$, it follows that $t_{i+j-s}=t_{i}$ for every $i\in 
\mathbb{Z}$.
\end{proof}

\begin{proof}[Proof of Theorem~\protect\ref{thm:phase-classification}]
By Proposition~\ref{prop:least-period}, the subgroup 
\begin{equation*}
\{u\in \mathbb{Z}:t_{i+u}=t_{i}\text{ for every }i\in \mathbb{Z}\}
\end{equation*}%
has least positive element $p_{\omega }$ and hence equals $p_{\omega }%
\mathbb{Z}$. In particular, $p_{\omega }\mid H$.

Let $s,j\in \mathbb{Z}$. If $Y_{s}^{\omega }\cong Y_{j}^{\omega }$, then $%
t_{i+j-s}=t_{i}$ for every $i\in \mathbb{Z}$ by Lemma~\ref{uc:phasediameters}%
. Thus $p_{\omega }\mid (j-s)$. Conversely, if $p_{\omega }\mid (j-s)$, then 
$\rho _{s}=\rho _{j}$ and $t_{s}=t_{j}$ by Proposition~\ref%
{prop:least-period}. Thus 
\begin{equation*}
Y_{s}^{\omega }\cong \left( \mathcal{T},\frac{\rho _{s}}{t_{s}}\right)
=\left( \mathcal{T},\frac{\rho _{j}}{t_{j}}\right) \cong Y_{j}^{\omega }.
\end{equation*}

Every convergent subsequence of $(\mathsf{X}_{n})$ has a further subsequence
whose indices are contained in a single residue class modulo $H$. By Theorem~%
\ref{thm:phase-limits}, the spaces $Y_{0}^{\omega },\ldots ,Y_{p_{\omega
}-1}^{\omega }$ therefore represent all subsequential GH limits up to
isometry without repetition.
\end{proof}

Suppose that $\lambda >1$. For integers $L\geq 1$ and $0\leq r<L$, 
\begin{equation}
(\mathsf{X}_{r+kL})_{k\geq 1}\text{ converges in GH}\Longleftrightarrow
p_{\omega }\mid L.  \label{eq:conve-kL}
\end{equation}%
Indeed, for every integer $b\geq 0$, Theorem~\ref{thm:phase-limits} implies $%
\mathsf{X}_{r+(kH+b)L}\longrightarrow Y_{r+bL}^{\omega }$ in GH as $%
k\rightarrow \infty .$ Convergence along $n\equiv r$ $(\func{mod}L)$ forces
the limits for $b=0$ and $b=1$ to be isometric. Thus $p_{\omega }\mid L$ by
Theorem~\ref{thm:phase-classification}. Conversely, if $p_{\omega }\mid L$,
Theorem~\ref{thm:phase-classification} implies $Y_{r+bL}^{\omega }\cong
Y_{r}^{\omega }$ for $0\leq b<H$. These $H$ subsequences cover all but
finitely many terms of $(\mathsf{X}_{r+kL})_{k\geq 1}$, which therefore
converges in GH to $Y_{r}^{\omega }$. In particular, $p_{\omega }$ is the
least positive modulus for which convergence holds in every residue class.

\begin{proof}[Proof of Theorem~\protect\ref{thm:main}]
Let $\omega \in \Omega $ be arbitrary. By Proposition~\ref{uc:critical} and
Corollary~\ref{gpos:positive}, each of \textup{(1)} and \textup{(3)} implies 
$\lambda >1$. For $\lambda >1$, the case $L=1$ of (\ref{eq:conve-kL}) and (%
\ref{eq:least-phase-index}) give 
\begin{equation*}
(1)\Longleftrightarrow p_{\omega }=1\Longleftrightarrow \mathfrak{g}(\omega
)=1.
\end{equation*}

Under \textup{(3)}, by Proposition~\ref{prop:least-period} and (\ref%
{eq:cesaro-metric}) we have $\rho _{s}=\overline{\rho }$ and $\rho
_{s}/t_{s}=\overline{\rho }/\Vert \overline{\rho }\Vert _{\infty }=\widehat{%
\rho }$\ for $s\in \mathbb{Z}.$ It follows from (\ref%
{eq:normalized-phase-distances}) that 
\begin{equation}
\left\Vert \frac{d_{n}(\pi _{n}\cdot ,\pi _{n}\cdot )}{\Delta _{n}}-\widehat{%
\rho }\right\Vert _{\infty }\longrightarrow 0.
\label{eq:normalized-gh-limit}
\end{equation}%
This proves \textup{(2)}.

Finally, assume \textup{(2)} and denote the uniform limit by $\delta $. As a
uniform limit of continuous pseudometrics, $\delta $ is a continuous
pseudometric on $\Omega $. Let $\kappa _{\delta }:\Omega \rightarrow X$ be
the metric quotient map. Then $X$ is compact. Since $\pi _{n}$ and $\kappa
_{\delta }$ are surjective, $\mathcal{R}_{n}^{\delta }:=\{(\pi _{n}x,\kappa
_{\delta }x):x\in \Omega \}$ is a correspondence between $\mathsf{X}_{n}$
and $X$. By (\ref{s4:correspondence}), we have 
\begin{equation*}
2d_{\mathrm{GH}}(\mathsf{X}_{n},X)\leq \func{dis}\mathcal{R}_{n}^{\delta
}=\left\Vert \frac{d_{n}(\pi _{n}\cdot ,\pi _{n}\cdot )}{\Delta _{n}}-\delta
\right\Vert _{\infty }\longrightarrow 0.
\end{equation*}%
Thus \textup{(1)} holds. Under the equivalent conditions, (\ref%
{eq:normalized-gh-limit}) implies $\delta =\widehat{\rho }$, and hence $X$
is isometric to $(\mathcal{T},d)$.
\end{proof}

\begin{remark}
Under the equivalent conditions of Theorem~\ref{thm:main}, the
correspondence $\mathcal{R}_{n}=\{(\pi _{n}x,\kappa x):x\in \Omega \}$
contains $(r_{n},o)=(\pi _{n}\omega ,\kappa \omega )$ and has distortion
tending to zero by (\ref{eq:normalized-gh-limit}). By the standard
correspondence construction, we may choose a metric space $Z_{n}$ and
isometric embeddings $\varphi _{n}:\mathsf{X}_{n}\rightarrow Z_{n}$ and $%
\psi _{n}:(\mathcal{T},d)\rightarrow Z_{n}$ such that 
\begin{equation*}
\sup_{x\in \Omega }d_{Z_{n}}(\varphi _{n}(\pi _{n}x),\psi _{n}(\kappa
x))\longrightarrow 0.
\end{equation*}%
Since $\pi _{n}$ and $\kappa $ are surjective, we have $d_{\mathrm{H}%
}^{Z_{n}}(\varphi _{n}(\mathsf{X}_{n}),\psi _{n}(\mathcal{T}%
))\longrightarrow 0.$ Taking $x=\omega $ gives $d_{Z_{n}}(\varphi
_{n}(r_{n}),\psi _{n}(o))\rightarrow 0$ in the same embeddings.
\end{remark}

\subsection{The case \texorpdfstring{$\mathfrak{g}(\omega)=1$}{g(ω) = 1}}

\label{subsec:g(omega)=1}

By Corollary \ref{gpos:positive}, $\mathfrak{g}(\omega )=1$ implies $\lambda
>1.$ Lemma \ref{lem:mainphase} is immediate if $H=1.$\ For the rest of this
subsection, assume $\lambda >1$ and $H\geq 2$. Write $o_{i}:=f^{i}(o)=\kappa
(\sigma ^{i}\omega )$ for $i\geq 0$ and recall from Lemma \ref%
{lem:tree-dynamics} that $T=\overline{\func{hull}}\{o_{i}:i\geq 0\}.$ Set $%
\overline{\mathbf{V}}:=\frac{1}{H}\sum_{s=0}^{H-1}\mathbf{V}_{s}.$

Fix $\zeta \in \mathbb{U}_{H}\setminus \{1\}$ and set 
\begin{equation*}
\mathbf{W}:=\frac{1}{H}\sum_{s=0}^{H-1}\zeta ^{-s}\mathbf{V}_{s},\text{ }%
\Phi (x,y):=\frac{1}{H}\sum_{s=0}^{H-1}\zeta ^{-s}\rho _{s}(x,y)\text{ for }%
x,y\in \mathcal{T}.
\end{equation*}%
By finite Fourier inversion, to prove that $\mathbf{V}_{0}=\cdots =\mathbf{V}%
_{H-1}$ when $\mathfrak{g}(\omega )=1,$ it suffices to show that $\mathbf{W}%
\neq 0$ implies $\mathfrak{g}(\omega )>1$.

By Corollary~\ref{coro:address} and (\ref{eq:cesaro-metric}), we have 
\begin{equation*}
\overline{\mathbf{V}}(i,j)=\overline{\rho }(o_{i},o_{j})\text{, }\mathbf{W}%
(i,j)=\Phi (o_{i},o_{j})\text{\ for }(i,j)\in \mathcal{P}.
\end{equation*}%
The function $\Phi $ is symmetric and satisfies $|\Phi (x,y)|\leq \overline{%
\rho }(x,y)$ for $x,y\in \mathcal{T}.$ It is additive along arcs by Lemma~%
\ref{lem:mean}. We also have $\left\vert \mathbf{W}\right\vert \leq 
\overline{\mathbf{V}}$ on $\mathcal{P}.$

Taking the mean and the Fourier coefficient at $\zeta $ in (\ref%
{eq:phase-vector-recursion}) and using (\ref{eq:phasecopy}) and (\ref%
{eq:tree-shift}) on each $\iota _{a}(\mathcal{T})$, we obtain 
\begin{equation}
\mathcal{A}\overline{\mathbf{V}}=\lambda \overline{\mathbf{V}},\text{ }%
\mathcal{A}\mathbf{W}=\lambda \zeta \mathbf{W},\text{ and }\Phi
(fx,fy)=\lambda \zeta \Phi (x,y)\text{ for }x,y\in \iota _{a}(\mathcal{T}),%
\text{\ }a\in \Sigma .  \label{eq:eigenvw}
\end{equation}%
For an arc $J=[x,y]\subset \mathcal{T}$, write $\ell (J):=\overline{\rho }%
(x,y)$ and $\Phi (J):=\Phi (x,y)$.

In Lemmas~\ref{lem:arcnorm}--\ref{lem:paddingfromtree} we assume that $%
\mathbf{W}\neq 0$.

\begin{lemma}
\label{lem:arcnorm} Let $M\in \mathbb{N}$ satisfy $\delta _{M}<\lambda $.
Then there is a constant $\gamma >0$ such that $|\Phi (J)|\leq \gamma \ell
(J)$ for every arc $J\subset T.$ Equality holds for some nondegenerate arc $%
[o,o_{j}]$ with $1\leq j\leq M$.
\end{lemma}

\begin{proof}
Write $S:=S_{M}$, $O:=O_{M}$ and $r:=\lambda ^{-1}$. Since $r\delta _{M}<1$,
the operator $\mathcal{R}_{O}(r)=\sum_{n\geq 0}r^{n}\mathcal{Q}_{M}^{n}$ is
positive. The $O$-block of the eigenvector equation for $\mathbf{W}$\ in (%
\ref{eq:eigenvw}) gives $(\mathcal{I}_{O}-r\mathcal{Q}_{M})|\mathbf{W}%
_{O}|\leq r\mathcal{A}_{OS}|\mathbf{W}_{S}|.$ Applying $\mathcal{R}_{O}(r)$
and using the $O$-block of the eigenvector equation for $\overline{\mathbf{V}%
}$\ in (\ref{eq:eigenvw}), we obtain 
\begin{equation}
|\mathbf{W}_{O}|\leq r\mathcal{R}_{O}(r)\mathcal{A}_{OS}|\mathbf{W}_{S}|,%
\text{ }\overline{\mathbf{V}}_{O}=r\mathcal{R}_{O}(r)\mathcal{A}_{OS}%
\overline{\mathbf{V}}_{S}.  \label{eq:arcnorm-block}
\end{equation}%
Thus $\mathbf{W}_{S}\neq 0$, since otherwise $\mathbf{W}=0$. Define 
\begin{equation*}
\gamma :=\max_{\substack{ v\in S  \\ \overline{\mathbf{V}}(v)>0}}\frac{|%
\mathbf{W}(v)|}{\overline{\mathbf{V}}(v)}.
\end{equation*}%
As $S$ is finite and $|\mathbf{W}|\leq \overline{\mathbf{V}}$, the maximum
exists and satisfies $0<\gamma \leq 1$. Moreover, $\overline{\mathbf{V}}%
(v)=0 $ implies $\mathbf{W}(v)=0,$ so $|\mathbf{W}_{S}|\leq \gamma \overline{%
\mathbf{V}}_{S}.$ By (\ref{eq:arcnorm-block}) and positivity, we have%
\begin{equation*}
|\mathbf{W}_{O}|\leq \gamma r\mathcal{R}_{O}(r)\mathcal{A}_{OS}\overline{%
\mathbf{V}}_{S}=\gamma \overline{\mathbf{V}}_{O}.
\end{equation*}%
Hence 
\begin{equation}
|\mathbf{W}|\leq \gamma \overline{\mathbf{V}}\text{ on }\mathcal{P}.
\label{eq:estimate-WleGammaV}
\end{equation}%
At a vertex $(0,j)\in S$ attaining the maximum, we have $|\Phi
(o,o_{j})|=\gamma \overline{\rho }(o,o_{j})>0$. Thus $[o,o_{j}]$ is
nondegenerate. It is contained in $T$ since $T$ is convex and contains the
orbit of $o.$

Fix a nondegenerate arc $J\subset T$ and $N\geq 1$, and set 
\begin{equation*}
E_{N}:=T\cap \bigcup_{j=0}^{N-1}f^{-j}(\{\xi \}).
\end{equation*}%
The set $E_{N}$ is finite since each point has at most $q$ preimages under $%
f $. Subdivide $J$ at the points of $J\cap E_{N},$ and let $I=[u,v]$ be a
subarc of this subdivision. For each $0\leq j<N$, the set $f^{j}((u,v))$ is
connected and avoids $\xi $. By (\ref{eq:tree-copies}), there exists $%
a_{j}\in \Sigma $ such that $f^{j}((u,v))\subset $ $\iota _{a_{j}}(\mathcal{T%
}).$ Since $\iota _{a_{j}}(\mathcal{T})$ is closed, one has $f^{j}(I)\subset
\iota _{a_{j}}(\mathcal{T}).$ Since $f$ is a similarity of ratio $\lambda $
with respect to $\overline{\rho }$ on each $\iota _{a}(\mathcal{T}),$
iteration and (\ref{eq:eigenvw}) imply 
\begin{equation*}
\overline{\rho }(f^{N}u,f^{N}v)=\lambda ^{N}\ell (I),\text{\ }\Phi
(f^{N}u,f^{N}v)=(\lambda \zeta )^{N}\Phi (I).
\end{equation*}%
Since $f(T)=T$ by Lemma~\ref{lem:tree-dynamics}, it follows that 
\begin{equation*}
\ell (I)=\lambda ^{-N}\overline{\rho }(f^{N}u,f^{N}v)\leq \lambda ^{-N}\func{%
diam}(T,\overline{\rho }).
\end{equation*}

As $f(\xi )=o$, we have $f^{N}(E_{N})\subset \{o_{j}:0\leq j<N\}.$ If $%
u,v\in E_{N}$, then (\ref{eq:estimate-WleGammaV}) and symmetry imply%
\begin{equation*}
\left\vert \Phi (I)\right\vert =\lambda ^{-N}|\Phi (f^{N}u,f^{N}v)|\leq
\gamma \lambda ^{-N}\overline{\rho }(f^{N}u,f^{N}v)=\gamma \ell (I).
\end{equation*}%
At most two subarcs have an endpoint outside $E_{N}$. Each of these
satisfies $|\Phi (I)|\leq \ell (I)\leq \lambda ^{-N}\func{diam}(T,\overline{%
\rho }).$\ By additivity along $J$ and the triangle inequality, we have 
\begin{equation*}
|\Phi (J)|\leq \gamma \ell (J)+2\lambda ^{-N}\func{diam}(T,\overline{\rho }).
\end{equation*}%
Letting $N\rightarrow \infty $ proves the assertion.
\end{proof}

\begin{lemma}
\label{lem:cyclic} There are $P\geq 2$ nontrivial compact subtrees $%
K_{0},\ldots ,K_{P-1}\subset T$ such that $\xi \in K_{0}$, $f(K_{i})=K_{i+1}$
with indices read modulo $P,$ and $|K_{i}\cap K_{j}|\leq 1$ for distinct $%
i,j.$
\end{lemma}

\begin{proof}
Fix $M$ and $\gamma $ as in Lemma~\ref{lem:arcnorm}, and write $S=S_{M}$.
For $v=(i,j)\in \mathcal{P}$, let $I_{v}:=[o_{i},o_{j}]$. Then $\overline{%
\mathbf{V}}(v)=\ell (I_{v})$ and $\mathbf{W}(v)=\Phi (I_{v})$. For $%
\overline{\mathbf{V}}(v)>0$, set $z_{v}:=\mathbf{W}(v)/\overline{\mathbf{V}}%
(v)$. By Lemma~\ref{lem:arcnorm}, $|z_{v}|\leq \gamma $, with equality at
some vertex of $S$. The eigenvector identities (\ref{eq:eigenvw}) give 
\begin{equation*}
\zeta z_{v}=\sum_{\substack{ v\rightarrow w  \\ \overline{\mathbf{V}}(w)>0}}%
\frac{\overline{\mathbf{V}}(w)}{\lambda \overline{\mathbf{V}}(v)}z_{w},
\end{equation*}%
where the coefficients are positive and sum to one. Hence by equality in the
triangle inequality we have 
\begin{equation}
|z_{v}|=\gamma ,\text{ }v\rightarrow w,\text{ }\overline{\mathbf{V}}%
(w)>0\Longrightarrow z_{w}=\zeta z_{v}.  \label{eq:maxcocycle}
\end{equation}

Recall $r=\lambda ^{-1}$. By (\ref{eq:arcnorm-block}) and the restriction of 
$\mathcal{A}\overline{\mathbf{V}}=\lambda \overline{\mathbf{V}}$ to $S,$ we
obtain 
\begin{equation*}
\overline{\mathbf{V}}_{S}=\mathcal{F}_{M}(r)\overline{\mathbf{V}}%
_{S}=\sum_{k\geq 1}r^{k}\mathcal{K}_{M,k}\overline{\mathbf{V}}_{S}.
\end{equation*}%
By the walk interpretation of $\mathcal{K}_{M,k}$ in (\ref%
{eq:first-return-series}), every $v\in S$ with $\overline{\mathbf{V}}(v)>0$
therefore admits a directed walk of positive length to some $w\in S$ with $%
\overline{\mathbf{V}}(w)>0$. Every vertex on this walk has positive $%
\overline{\mathbf{V}}$. Indeed, positivity and $\mathcal{A}\overline{\mathbf{%
V}}=\lambda \overline{\mathbf{V}}$ imply 
\begin{equation*}
\overline{\mathbf{V}}(v)=0,\text{ }v\rightarrow w\Longrightarrow \overline{%
\mathbf{V}}(w)=0,
\end{equation*}%
and hence a zero along the walk would force its terminal value to be zero.
Starting at a vertex of $S$ with $|z_{v}|=\gamma $, repeat such returns. By (%
\ref{eq:maxcocycle}), every vertex along these walks satisfies $%
|z_{v}|=\gamma .$ Since $S$ is finite, two returns to $S$ visit the same
vertex $v_{\ast }=(0,j_{\ast })$. Concatenating the directed walks between
these two visits gives a closed directed walk of length $L\geq 1$ based at $%
v_{\ast }.$ Iterating (\ref{eq:maxcocycle}) along this walk, we have $%
z_{v_{\ast }}=\zeta ^{L}z_{v_{\ast }}$. It follows that $\zeta ^{L}=1$.

For every edge $v\rightarrow w$ in $\mathcal{G}$, we have $I_{w}\subset
f(I_{v})$. Indeed, for $v=(i,j)$ the subtree $f(I_{v})$ contains $o_{i+1}$
and $o_{j+1}$. If $\omega _{i+1}=\omega _{j+1}$, these are the endpoints of $%
I_{w}$. If $\omega _{i+1}\neq \omega _{j+1}$, then $o_{i}=\iota _{\omega
_{i+1}}(o_{i+1})$ and $o_{j}=\iota _{\omega _{j+1}}(o_{j+1}),$ so $\xi \in
I_{v}$ by (\ref{eq:tree-copies}). Hence $f(I_{v})$ also contains $f(\xi )=o$%
, and therefore contains both $[o,o_{i+1}]$ and $[o,o_{j+1}]$. Following the
closed walk from $v_{\ast }$ gives $I\subset f^{L}(I)$ for $I:=I_{v_{\ast
}}=[o,o_{j_{\ast }}]$.

We have $\Phi (I)=z_{v_{\ast }}\ell (I)$ and $|z_{v_{\ast }}|=\gamma >0$.
For any finite subdivision of $I$ into subarcs $J_{b}$, by additivity one
has 
\begin{equation*}
\gamma \ell (I)=\left\vert \sum_{b}\Phi (J_{b})\right\vert \leq
\sum_{b}|\Phi (J_{b})|\leq \gamma \sum_{b}\ell (J_{b})=\gamma \ell (I).
\end{equation*}%
Since the subdivision is arbitrary, it follows that 
\begin{equation}
\Phi (J)=z_{v_{\ast }}\ell (J)\text{ for every subarc }J\subset I.
\label{eq:constantarc}
\end{equation}

Suppose that $\Phi =b\overline{\rho }$ on $D\times D$ for a compact subtree $%
D\subset T$ and $b\in \mathbb{C}$. For $a\in \Sigma $, let $D_{a}:=D\cap
\iota _{a}(\mathcal{T})$. On each nonempty $D_{a}$, the map $f$ is a
similarity of ratio $\lambda $. Thus (\ref{eq:eigenvw}) implies%
\begin{equation*}
\Phi (fx,fy)=\lambda \zeta b\overline{\rho }(x,y)=\zeta b\overline{\rho }%
(fx,fy)\text{ for }x,y\in D_{a}.
\end{equation*}%
Consequently, $\Phi =\zeta b\overline{\rho }$ on $f(D_{a})\times f(D_{a})$.
The nonempty sets $f(D_{a})$ form a finite cover of $f(D)$ by compact
subtrees. Thus every arc $J\subset f(D)$ admits a finite subdivision into
subarcs, each contained in some $f(D_{a}).$ By additivity one has $\Phi
=\zeta b\overline{\rho }$ on $f(D)\times f(D)$.

Let 
\begin{equation*}
B:=\overline{\bigcup_{n\geq 0}f^{nL}(I)},\text{\ }B_{t}:=f^{t}(B)\text{ for }%
0\leq t<L.
\end{equation*}%
Since $I\subset f^{L}(I)$, the sets $f^{nL}(I)$ form an increasing sequence,
and $f^{L}$ maps their union onto itself. Thus $B$ is a nontrivial compact
subtree of $T$ and $f^{L}(B)=B$ by continuity and compactness. By (\ref%
{eq:constantarc}) and $\zeta ^{L}=1$, repeated application of the preceding
conclusion gives $\Phi =z_{v_{\ast }}\overline{\rho }$ on each $%
f^{nL}(I)\times f^{nL}(I)$. Hence continuity of $\Phi $ and $\overline{\rho }
$ extends the identity to $B\times B$. Consequently, with $t$ read modulo $L$%
, one has $f(B_{t})=B_{t+1}$\ and $\Phi =z_{v_{\ast }}\zeta ^{t}\overline{%
\rho }$ on $B_{t}\times B_{t}.$ Each $B_{t}$ is nontrivial since $%
f^{L-t}(B_{t})=B\supset I.$

Consider the graph on $\mathbb{Z}/L\mathbb{Z}$ in which distinct vertices $%
t,u$ are joined when $B_{t}\cap B_{u}$ contains a nondegenerate arc. If $t,u$
are joined, then we have $z_{v_{\ast }}\zeta ^{t}\overline{\rho }=\Phi
=z_{v_{\ast }}\zeta ^{u}\overline{\rho }$ on $(B_{t}\cap B_{u})^{2},$ and
hence $\zeta ^{t}=\zeta ^{u}.$ Since $f$ is continuous and each point has at
most $q$ preimages, the image of every nondegenerate arc contains a
nondegenerate arc. Since $f(B_{t}\cap B_{u})\subset B_{t+1}\cap B_{u+1},$
the permutation $t\mapsto t+1$ preserves edges. Its inverse is its $(L-1)$%
-st power, so this permutation is a graph automorphism. It acts transitively
on the vertices and therefore permutes the connected components in a single
cycle. There are at least two connected components, since $\zeta ^{t}$ is
constant on each component and $\zeta \neq 1$.

Enumerate the connected components as $\mathcal{D}_{0},\ldots ,\mathcal{D}%
_{P-1}$ in cyclic order under $t\mapsto t+1$ on $\mathbb{Z}/L\mathbb{Z}$.
Define $K_{i}:=\bigcup_{t\in \mathcal{D}_{i}}B_{t}$. Then each $K_{i}$ is a
nontrivial compact subtree and $f(K_{i})=K_{(i+1)\func{mod}P}$. For $i\neq j$%
, each $B_{t}\cap B_{u}$ contains at most one point whenever $t\in \mathcal{D%
}_{i}$ and $u\in \mathcal{D}_{j}$. Therefore 
\begin{equation*}
K_{i}\cap K_{j}=\bigcup_{t\in \mathcal{D}_{i},u\in \mathcal{D}%
_{j}}(B_{t}\cap B_{u})
\end{equation*}%
is finite. By convexity, $|K_{i}\cap K_{j}|\leq 1$. If every $K_{i}$ avoided 
$\xi $, each would be contained in a single copy $\iota _{a}(\mathcal{T})$
by (\ref{eq:tree-copies}). Since $f$ is a similarity on each copy, we would
have 
\begin{equation*}
\func{diam}(K_{0},\overline{\rho })=\lambda ^{P}\func{diam}(K_{0},\overline{%
\rho }),
\end{equation*}%
which contradicts $\lambda >1$ and $0<\func{diam}(K_{0},\overline{\rho }%
)<\infty $. A cyclic relabelling therefore gives $\xi \in K_{0}$.
\end{proof}

\begin{lemma}
\label{lem:intersection} Among the subtrees $K_0,\ldots,K_{P-1}$ of Lemma~%
\ref{lem:cyclic}, $K_0$ is the only one containing $\xi$.
\end{lemma}

\begin{proof}
Suppose that $\xi \in K_{j}$ for some $1\leq j<P$. By Lemma~\ref{lem:cyclic}%
, we have 
\begin{equation*}
f^{P}(\xi )\in f^{P}(K_{0})\cap f^{P}(K_{j})=K_{0}\cap K_{j}=\{\xi \}.
\end{equation*}%
Since $o_{i}=f^{i+1}(\xi )$, it follows that $o_{i+P}=o_{i}$ for all $i\geq
0 $. The closed convex hull of the orbit is therefore the finite tree $T=%
\func{hull}\{o_{0},\ldots ,o_{P-1}\}.$ The tree $T$ is nontrivial by Lemma~%
\ref{lem:tree-dynamics}, and its leaves belong to $\{o_{0},\ldots ,o_{P-1}\}$%
. Let $o_{k}$ be a leaf for some $0\leq k<P$. Since $\xi \in K_{0}\cap K_{j}$%
, $o_{k}=f^{k+1}(\xi )\in K_{k+1}\cap K_{j+k+1}.$ The two indices are
distinct modulo $P,$ so by Lemma \ref{lem:cyclic} we have $K_{k+1}\cap
K_{j+k+1}=\{o_{k}\}$. Let $x\in K_{k+1}\setminus \{o_{k}\}$ and $y\in
K_{j+k+1}\setminus \{o_{k}\}$. By convexity, $[o_{k},x]\cap \lbrack
o_{k},y]=\{o_{k}\}$.\ Thus $o_{k}\in \lbrack x,y]\setminus \{x,y\},$ which
contradicts the fact that $o_{k}$ is a leaf of $T$.
\end{proof}

For $0\leq i<P,$ set $L_{i}:=K_{(i+1)\func{mod}P}.$ Then by Lemmas \ref%
{lem:cyclic} and \ref{lem:intersection} we have 
\begin{equation}
f(L_{i})=L_{(i+1)\func{mod}P}\text{ for }0\leq i<P,\text{ }\xi \in
L_{P-1}\setminus \bigcup_{i=0}^{P-2}L_{i}.  \label{eq:cyclic-relation}
\end{equation}

\begin{lemma}
\label{lem:paddingfromtree} Let $u:=\omega _{1}\cdots \omega _{P-1}$ and $%
\psi :=(\omega _{jP})_{j\geq 1}$. Then $\omega =u\psi _{1}u\psi _{2}\cdots $
and $\lambda ^{P}\leq 2.$
\end{lemma}

\begin{proof}
Since $\xi \in L_{P-1}$ and $f(\xi )=o$, we have $o\in L_{0}$. By (\ref%
{eq:cyclic-relation}) and the definition of $\iota _{a}$, we obtain 
\begin{equation*}
o_{jP+i}=\iota _{\omega _{jP+i+1}}(o_{jP+i+1})\in L_{i}\text{ for }j\geq 0%
\text{ and }0\leq i<P.
\end{equation*}%
For $0\leq i<P-1$, the subtree $L_{i}$ is connected and does not contain $%
\xi $, so it is contained in a unique copy by (\ref{eq:tree-copies}). Since $%
o_{i},o_{jP+i}\in L_{i}$, we obtain $\omega _{jP+i+1}=\omega _{i+1}$ for $%
j\geq 0$ and $0\leq i<P-1.$ Together with $\omega _{(j+1)P}=\psi _{j+1}$,
this gives the stated decomposition of $\omega $.

\begin{figure}[tbph]
\includegraphics[width=0.8\textwidth]{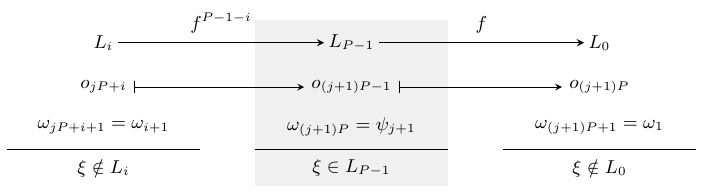}
\caption{The orbit of $o$ for $j\geq 0$ and $0\leq i<P-1.$}
\label{fig3}
\end{figure}

For $0\leq i<P-1,$ the restriction $f|_{L_{i}}$ is a similarity of ratio $%
\lambda $ by (\ref{eq:dis-form}) and (\ref{eq:tree-shift}). Thus $%
f^{P-1}|_{L_{0}}$ is a similarity onto $L_{P-1}$ of ratio $\lambda ^{P-1}$
(see Fig. \ref{fig3} with $i=0$). For $x\in L_{P-1}$, any copy containing $x$
also contains $\xi $. Since $f(L_{P-1})=L_{0}$, it follows that 
\begin{equation*}
\lambda \overline{\rho }(x,\xi )=\overline{\rho }(fx,o)\leq \func{diam}%
(L_{0},\overline{\rho }).
\end{equation*}%
The triangle inequality therefore implies 
\begin{equation*}
\lambda ^{P}\func{diam}(L_{0},\overline{\rho })=\lambda \func{diam}(L_{P-1},%
\overline{\rho })\leq 2\func{diam}(L_{0},\overline{\rho }).
\end{equation*}%
Since $0<\func{diam}(L_{0},\overline{\rho })<\infty ,$ we conclude that $%
\lambda ^{P}\leq 2.$
\end{proof}

\begin{proof}[Proof of Lemma~\protect\ref{lem:mainphase}]
Suppose that $\mathfrak{g}(\omega )=1$ and that $\mathbf{W}\neq 0$ for some $%
\zeta \in \mathbb{U}_{H}\setminus \{1\}$. By Lemma~\ref{lem:paddingfromtree}%
, there exists an integer $P\geq 2$ such that $\omega \in \mathcal{C}_{u}$
and $\lambda ^{P}\leq 2$, where $u:=\omega _{1}\cdots \omega _{P-1}.$ Let $%
b\in \Sigma \setminus \{\omega _{1}\}$ and $\eta :=(ub)^{\infty }$. Then $%
\eta _{k}=\omega _{k}$ for every $k\geq 1$ with $P\nmid k,$ and $\eta
_{jP}=b\neq \eta _{1}=\omega _{1}$ for every $j\geq 1$. Hence 
\begin{equation*}
\{k\geq 1:\eta _{k}\neq \eta _{1}\}=\{k\geq 1:\omega _{k}\neq \omega
_{1}\}\cup \{jP:j\geq 1\}.
\end{equation*}%
Thus $\mathfrak{g}(\eta )=\gcd (\mathfrak{g}(\omega ),P)=1$. Corollary~\ref%
{gpos:positive} and Lemma~\ref{lem:templatelower} therefore imply $1<\lambda
_{\eta }=\func{spr}P_{u}\leq \lambda .$ By Lemma~\ref{bone:gap} we obtain 
\begin{equation*}
2^{1/(P-1)}\leq \func{spr}P_{u}\leq \lambda \leq 2^{1/P},
\end{equation*}%
which is impossible for $P\geq 2$.

Thus the Fourier coefficient vanishes for every $\zeta \in \mathbb{U}%
_{H}\setminus \{1\}$. Finite Fourier inversion gives $\mathbf{V}_{s}=%
\overline{\mathbf{V}}$ for every $0\leq s<H$.
\end{proof}

\section{Dimensions and Hausdorff measure}

\subsection{Hausdorff dimension and measure}

Fix $\omega \in \Omega $ with $\lambda _{\omega }>1$. Write $\lambda
=\lambda _{\omega }$ and $s_{\omega }=\log q/\log \lambda $. We first work
on $(\mathcal{T},d)$, the metric quotient of $\widehat{\rho }_{\omega }$,
with $\func{diam}(\mathcal{T},d)=1$. Write $\kappa :=\kappa _{\omega }$ and $%
o:=o_{\omega }$. Let $\iota _{a}$, $\xi $ and $f$ be as in (\ref%
{eq:tree-copies}) and (\ref{eq:tree-shift}).

For $w=w_{1}\cdots w_{n}\in \Sigma ^{n}$, set $\iota _{w}:=\iota
_{w_{1}}\circ \cdots \circ \iota _{w_{n}}$ and $\mathcal{T}_{w}:=\iota _{w}(%
\mathcal{T})$ with $\iota _{\varnothing }$ the identity. By (\ref%
{eq:dis-form}) and (\ref{eq:tree-copies}), we have $\func{diam}\mathcal{T}%
_{w}=\lambda ^{-n}$ and $\mathcal{T}=\bigcup_{u\in \Sigma ^{n}}\mathcal{T}%
_{u}.$ Let $\nu $ be the uniform Bernoulli measure on $\Omega $, that is, $%
\nu ([w])=q^{-\left\vert w\right\vert }$ for every $w\in \Sigma ^{\ast }.$
Define $\mu :=\kappa _{\ast }\nu $. Write $B(z,r)$ for the open ball in $(%
\mathcal{T},d)$ with centre $z$ and radius $r$.

\begin{lemma}
\label{lem:dim:mass} For every Borel set $A\subset \mathcal{T}$ and $w\in
\Sigma ^{\ast }$, we have 
\begin{equation}
\mu (\iota _{w}A)=q^{-|w|}\mu (A).  \label{eq:mea-sf}
\end{equation}%
There exist $C<\infty $ and $\alpha >0$ such that 
\begin{equation*}
q^{-1}r^{s_{\omega }}\leq \mu (B(z,r))\leq Cr^{\alpha }\text{ for all }z\in 
\mathcal{T}\text{ and }0<r<1.
\end{equation*}
\end{lemma}

\begin{proof}
Decomposing $\nu $ according to the first letter and using $\kappa
(ax)=\iota _{a}(\kappa x)$, we obtain 
\begin{equation}
\mu =q^{-1}\sum_{a\in \Sigma }(\iota _{a})_{\ast }\mu .
\label{eq:measure-identity}
\end{equation}%
By Corollary \ref{cor:phase-average}, $\overline{\rho }(o,f(o))=\overline{%
\rho }(\omega ,\sigma \omega )>0.$ Since $f(\xi )=o,$ we have $o\neq \xi .$
Set $m:=\sup_{z\in \mathcal{T}}\mu (\{z\})$. For $z\neq \xi ,$ there exists
a unique $a\in \Sigma $ such that $z\in \mathcal{T}_{a}.$ It follows from (%
\ref{eq:measure-identity}) that $\mu (\{z\})=q^{-1}\mu (\{fz\})\leq m/q.$
Since $\iota _{a}^{-1}(\{\xi \})=\{o\}$ for every $a\in \Sigma ,$ we have $%
\mu (\{\xi \})=\mu (\{o\})\leq m/q.$ Thus $m\leq m/q,$ and hence $m=0.$

Since $\iota _{a}$ is a homeomorphism onto the closed subtree $\mathcal{T}%
_{a}$, the image $\iota _{a}(A)$ is a Borel subset of $\mathcal{T}$ for
every Borel set $A\subset \mathcal{T}.$ By (\ref{eq:measure-identity}), we
have $\mu (\iota _{a}(A))=q^{-1}\mu (A).$ Iteration gives (\ref{eq:mea-sf}).
In particular, $\mu (\mathcal{T}_{w})=q^{-\left\vert w\right\vert }.$

Given $z\in \mathcal{T}$ and $0<r<1,$ let $n\geq 1$ be the least integer
such that $\lambda ^{-n}<r.$ Choose $w\in \Sigma ^{n}$ with $z\in \mathcal{T}%
_{w}.$ Since $\func{diam}(\mathcal{T}_{w},d)=\lambda ^{-n},$ we have $%
\mathcal{T}_{w}\subset B(z,r).$ By minimality of $n,$ one has $r\leq \lambda
^{-(n-1)},$ and hence 
\begin{equation*}
\mu (B(z,r))\geq \mu (\mathcal{T}_{w})=q^{-n}\geq q^{-1}r^{s_{\omega }}.
\end{equation*}

For the upper bound, set 
\begin{equation*}
M(r):=\sup_{z\in \mathcal{T}}\mu (B(z,r))\text{, }r>0.
\end{equation*}%
If $0<r\leq d(z,\xi ),$ then $B(z,r)$ is contained in the unique subtree $%
\mathcal{T}_{a}$\ containing $z.$ By (\ref{eq:tree-shift}) and the
similarity of $\iota _{a},$ we have $B(z,r)=\iota _{a}(B(fz,\lambda r)).$
Hence by (\ref{eq:mea-sf}) we have 
\begin{equation}
\mu (B(z,r))=q^{-1}\mu (B(fz,\lambda r)).  \label{eq:mea-1}
\end{equation}%
Since $\iota _{a}(o)=\xi $ for every $a\in \Sigma ,$ it follows that $B(\xi
,r)=\bigcup_{a\in \Sigma }\iota _{a}(B(o,\lambda r)).$ The sets in this
union intersect only at $\xi ,$ which has zero measure. Therefore 
\begin{equation}
\mu (B(\xi ,r))=\mu (B(o,\lambda r)).  \label{eq:mea-2}
\end{equation}

Let $R:=d(o,\xi )/(2\lambda )>0$ and assume that $0<r<R.$ If $r>d(z,\xi ),$
then $B(z,r)\subset B(\xi ,2r).$ Since $2\lambda r<d(o,\xi ),$ it follows
from (\ref{eq:mea-1}) and (\ref{eq:mea-2}) that 
\begin{equation*}
\mu (B(z,r))\leq \mu (B(\xi ,2r))=\mu (B(o,2\lambda r))=q^{-1}\mu
(B(fo,2\lambda ^{2}r)).
\end{equation*}

Let $L:=2\lambda ^{2}.$ In either case, using the monotonicity of $M,$ we
obtain 
\begin{equation}
M(r)\leq q^{-1}M(Lr)\text{ for }0<r<R.  \label{eq:mea-3}
\end{equation}%
Let $k$ be the least positive integer such that $L^{k}r\geq R.$ Iterating (%
\ref{eq:mea-3}), we have 
\begin{equation*}
M(r)\leq q^{-k}M(L^{k}r)\leq q^{-k}=L^{-k\alpha }\leq (r/R)^{\alpha },
\end{equation*}%
where $\alpha :=\log q/\log L>0.$ For $r\geq R,$ the same bound follows from 
$M(r)\leq 1.$ Taking $C:=R^{-\alpha }$ completes the proof.
\end{proof}

\begin{proposition}
\label{dim485:typical} For $\mu $-almost every $z\in \mathcal{T}$, 
\begin{equation*}
\lim_{r\downarrow 0}\frac{\log \mu (B(z,r))}{\log r}=s_{\omega }.
\end{equation*}
\end{proposition}

\begin{proof}
Let $C$ and $\alpha $ be the constants in Lemma \ref{lem:dim:mass}. Fix $%
\varepsilon >0$, $0<c<1$, and consider the compact set 
\begin{equation*}
F_{\varepsilon ,c}:=\bigcap_{k\geq 0}\{x\in \Omega :d(\kappa (\sigma
^{k}x),\xi )\geq c\lambda ^{-\varepsilon k}\}.
\end{equation*}%
By shift invariance of $\nu $ and Lemma~\ref{lem:dim:mass}, we have 
\begin{equation}
\nu (\Omega \setminus F_{\varepsilon ,c})\leq \sum_{k\geq 0}\mu (B(\xi
,c\lambda ^{-\varepsilon k}))\leq \frac{Cc^{\alpha }}{1-\lambda
^{-\varepsilon \alpha }}.  \label{eq:estimate-Fepsc}
\end{equation}

Let $R_{n}:=c\lambda ^{-(1+\varepsilon )n}$ for $n\geq 0$. Fix $n\geq 1$, $%
x\in F_{\varepsilon ,c}$ and $y\in \mathcal{T}\setminus \mathcal{T}_{\pi
_{n}x}$. Let $x^{\prime }\in \Omega $ satisfying $\kappa x^{\prime }=y$.
Then $k:=\left\vert x\wedge x^{\prime }\right\vert <n.$ As $x_{k+1}\neq
x_{k+1}^{\prime },$ by (\ref{eq:dis-form}) we have%
\begin{equation*}
d(\kappa x,y)=\lambda ^{-k}\left( d(\kappa (\sigma ^{k}x),\xi )+d(\xi
,\kappa (\sigma ^{k}x^{\prime }))\right) \geq c\lambda ^{-(1+\varepsilon
)k}>R_{n}.
\end{equation*}%
Hence $B(\kappa x,R_{n})\subset \mathcal{T}_{\pi _{n}x}$, and by (\ref%
{eq:mea-sf}) one has 
\begin{equation}
\mu (B(\kappa x,R_{n}))\leq \mu (\mathcal{T}_{\pi _{n}x})=q^{-n}.
\label{eq:mea-4}
\end{equation}%
The bound also holds for $n=0$ since $\mu (\mathcal{T})=1$.

Write $t:=s_{\omega }/(1+\varepsilon )$. For $z\in \kappa (F_{\varepsilon
,c})$ and $0<r\leq c$, let $n\geq 0$ be an integer such that $R_{n+1}<r\leq
R_{n}$. Since $\lambda ^{s_{\omega }}=q$, by (\ref{eq:mea-4}) we obtain 
\begin{equation}
\mu (B(z,r))\leq q^{-n}=qc^{-t}R_{n+1}^{t}\leq qc^{-t}r^{t}.
\label{eq:mass-upper-F}
\end{equation}

The compact sets $\kappa (F_{\varepsilon ,1/j})$ $(j\geq 2)$ are increasing.
Since $\mu (\kappa (F_{\varepsilon ,c}))\geq \nu (F_{\varepsilon ,c})$,
their union has full $\mu $-measure. Consequently, 
\begin{equation*}
\liminf_{r\downarrow 0}\frac{\log \mu (B(z,r))}{\log r}\geq \frac{s_{\omega }%
}{1+\varepsilon }
\end{equation*}%
for $\mu $-almost every $z\in \mathcal{T}$. Apply this conclusion with $%
\varepsilon =1/m$ $(m\geq 1)$ and take the intersection of the corresponding
sets of full $\mu $-measure. Then 
\begin{equation*}
\liminf_{r\downarrow 0}\frac{\log \mu (B(z,r))}{\log r}\geq s_{\omega }
\end{equation*}%
for $\mu $-almost every $z\in \mathcal{T}$. On the other hand, the lower
bound in Lemma~\ref{lem:dim:mass} implies 
\begin{equation*}
\limsup_{r\downarrow 0}\frac{\log \mu (B(z,r))}{\log r}\leq s_{\omega }\text{
for }z\in \mathcal{T}.
\end{equation*}%
This proves the assertion.
\end{proof}

We use the covering cost $(\func{diam}A)^{t}$ for $\mathcal{H}^{t}.$ For a
compact metric space $Y$ and $r>0$, let $N(Y,r)$ be the least number of open
balls of radius $r$ needed to cover $Y$.

\begin{proof}[Proof of Theorem~\protect\ref{thm:dimensions}]
Fix $0<t<s_{\omega }$ and write $\varepsilon :=s_{\omega }/t-1>0.$ For the
sets $F_{\varepsilon ,c}$ in the proof of Proposition \ref{dim485:typical},
the estimate (\ref{eq:estimate-Fepsc})\ implies that $\mu (\kappa
(F_{\varepsilon ,c}))\rightarrow 1$ as $c\downarrow 0$. Choose $0<c<1$ such
that $K:=\kappa (F_{\varepsilon ,c})$ has positive $\mu $-measure. Then (\ref%
{eq:mass-upper-F}) holds on $K$ with exponent $t.$

Let $\{A_{i}\}_{i}$ be a countable cover of $\mathcal{T}$ by nonempty sets
of diameter at most $c/2$, and write $b_{i}:=\func{diam}A_{i}$. For each $i$
with $A_{i}\cap K\neq \varnothing $ and $b_{i}>0$, take $z_{i}\in A_{i}\cap
K $. Then $A_{i}\subset B(z_{i},2b_{i})$ for $0<2b_{i}\leq c.$ The union of
the sets $A_{i}$ with $b_{i}=0$ has zero $\mu $-measure since $\mu $ is
nonatomic. Thus (\ref{eq:mass-upper-F}) gives 
\begin{equation*}
0<\mu (K)\leq \sum_{\substack{ A_{i}\cap K\neq \varnothing  \\ b_{i}>0}}\mu
(B(z_{i},2b_{i}))\leq 2^{t}qc^{-t}\sum_{i}b_{i}^{t}.
\end{equation*}%
It follows that $\mathcal{H}^{t}(\mathcal{T})>0$. Since $0<t<s_{\omega }$ is
arbitrary, $\dim _{\mathrm{H}}(\mathcal{T},d)\geq s_{\omega }.$

For $0<r<1$, let $n\geq 1$ satisfy $\lambda ^{-n}<r\leq \lambda ^{-(n-1)}.$
The sets $\mathcal{T}_{w}$ $(w\in \Sigma ^{n})$ cover $\mathcal{T}$ and have
diameter $\lambda ^{-n}<r$. Each is therefore contained in an open ball of
radius $r$. It follows that $N(\mathcal{T},r)\leq q^{n}\leq qr^{-s_{\omega
}}.$ Hence $\overline{\dim }_{\mathrm{B}}(\mathcal{T},d)\leq s_{\omega }$.
The standard inequalities between these dimensions now give 
\begin{equation*}
s_{\omega }\leq \dim _{\mathrm{H}}(\mathcal{T},d)\leq \underline{\dim }_{%
\mathrm{B}}(\mathcal{T},d)\leq \overline{\dim }_{\mathrm{B}}(\mathcal{T}%
,d)\leq s_{\omega }.
\end{equation*}

Since $\func{diam}\mathcal{T}_{w}=\lambda ^{-n}$ for $w\in \Sigma ^{n}$, we
have 
\begin{equation*}
M:=\mathcal{H}^{s_{\omega }}(\mathcal{T},d)\leq \liminf_{n\rightarrow \infty
}\sum_{w\in \Sigma ^{n}}(\func{diam}\mathcal{T}_{w})^{s_{\omega }}=1.
\end{equation*}%
Set $\delta :=\inf_{j\geq 0}d(f^{j}o,\xi ).$ For $z\in \mathcal{T}_{a},$ we
have $z=\iota _{a}(fz)$ by (\ref{eq:tree-shift}) and $\xi =\iota _{a}(o).$
Hence 
\begin{equation*}
d(z,\xi )=\lambda ^{-1}d(fz,o)\text{ and }\lambda \delta =\inf_{k\geq
1}d(\kappa (\sigma ^{k}\omega ),o).
\end{equation*}
Thus $\delta =0$ if $o$ is periodic or $\omega $ is recurrent.

Conversely, if $\delta =0,$ compactness of $\Omega $ and continuity of $%
\kappa $ give $x\in \overline{\{\sigma ^{k}\omega :k\geq 1\}}$ with $\kappa
x=o.$ If $x=\omega ,$ then $\omega $ is recurrent. Otherwise, let $%
k:=|x\wedge \omega |$. By (\ref{eq:tree-copies}), 
\begin{equation*}
f^{k}o\in \mathcal{T}_{x_{k+1}}\cap \mathcal{T}_{\omega _{k+1}}=\{\xi \},
\end{equation*}%
and hence $f^{k+1}o=o$ by (\ref{eq:tree-shift}). Consequently, $\delta >0$
if and only if $\omega $ is nonrecurrent and $o$ is nonperiodic.

We now prove that $M>0$ if and only if $\delta >0.$ Suppose first that $%
\delta >0.$ Given $r>0,$ let $n\geq 0$ be the least integer such that $%
\lambda ^{n}r\geq \delta .$ Since $\lambda ^{i}r<\delta \leq d(f^{i}o,\xi )$
for $0\leq i<n,$ it follows from (\ref{eq:mea-1}) that 
\begin{equation*}
\mu (B(o,r))\leq q^{-n}\leq (r/\delta )^{s_{\omega }}.
\end{equation*}%
For $z\in \mathcal{T},$ let $j\geq 0$ be the least integer such that $%
\lambda ^{j}r>d(f^{j}z,\xi ).$ By (\ref{eq:mea-1})--(\ref{eq:mea-2}) and the
bound at $o$, we have 
\begin{eqnarray*}
\mu (B(z,r)) &=&q^{-j}\mu (B(f^{j}z,\lambda ^{j}r))\leq q^{-j}\mu (B(\xi
,2\lambda ^{j}r)) \\
&=&q^{-j}\mu (B(o,2\lambda ^{j+1}r))\leq (2\lambda r/\delta )^{s_{\omega }}.
\end{eqnarray*}%
The covering argument above with $K=\mathcal{T}$ and $t=s_{\omega }$ gives $%
1\leq (4\lambda /\delta )^{s_{\omega }}M,$ so $M>0.$

Conversely, suppose that $M>0$. Let $\{A_{i}\}_{i}$ be any countable cover
of $\mathcal{T}$ by nonempty subsets of $\mathcal{T}$ with finite cost $%
L:=\sum_{i}(\func{diam}A_{i})^{s_{\omega }}$. For each $n\geq 1$, the sets $%
\iota _{w}(A_{i})$ $(w\in \Sigma ^{n})$ cover $\mathcal{T}$, have diameter
at most $\lambda ^{-n}$ and satisfy 
\begin{equation*}
\sum_{w\in \Sigma ^{n}}\sum_{i}(\func{diam}\iota _{w}(A_{i}))^{s_{\omega
}}=q^{n}\lambda ^{-ns_{\omega }}L=L.
\end{equation*}%
Letting $n\rightarrow \infty $ gives $M\leq L$. Since restricting the
diameters can only increase the infimum, $M=\inf L$ over all such covers.

Fix $r>0$ and set $J_{m}:=\{w\in \Sigma ^{m}:\mathcal{T}_{w}\subset B(o,r)\}$
for $m\geq 1$. The cover 
\begin{equation*}
\mathcal{T}=B(o,r)\cup \bigcup_{w\in \Sigma ^{m}\setminus
J_{m}}\bigcup_{i}\iota _{w}(A_{i})
\end{equation*}%
gives $M\leq (2r)^{s_{\omega }}+(1-q^{-m}|J_{m}|)L$. Taking the infimum over 
$\{A_{i}\}_{i}$, we obtain 
\begin{equation}
q^{-m}|J_{m}|M\leq (2r)^{s_{\omega }}.  \label{eq:mea-H-1}
\end{equation}

Since $\mathcal{T}_{wa}\subset \mathcal{T}_{w}$ for every $a\in \Sigma $ and 
$\func{diam}\mathcal{T}_{\pi _{m}x}=\lambda ^{-m}\rightarrow 0$, we have 
\begin{equation*}
\bigcup_{w\in J_{m}}[w]\uparrow \kappa ^{-1}(B(o,r)),\text{\ }%
q^{-m}|J_{m}|=\nu \left( \bigcup_{w\in J_{m}}[w]\right) \longrightarrow \mu
(B(o,r)).
\end{equation*}%
It follows from (\ref{eq:mea-H-1}) that $M\mu (B(o,r))\leq (2r)^{s_{\omega
}} $ for all $r>0$. Since $\mu (B(o,r))=1$ for $r>1$, 
\begin{equation}
0<C_{\ast }:=\sup_{r>0}\frac{\mu (B(o,r))}{r^{s_{\omega }}}\leq \frac{%
2^{s_{\omega }}}{M}<\infty .  \label{eq:mea-H-2}
\end{equation}

For $n\geq 0$, the similarity $\iota _{\pi _{n}\omega }$ maps $f^{n}o$ to $o$%
, so 
\begin{equation*}
\iota _{\pi _{n}\omega }(B(\xi ,r))\subset B(o,\lambda ^{-n}(r+d(f^{n}o,\xi
))).
\end{equation*}%
By (\ref{eq:mea-sf}), (\ref{eq:mea-2}) and (\ref{eq:mea-H-2}), we have 
\begin{eqnarray*}
\mu (B(o,\lambda r)) &=&\mu (B(\xi ,r))=q^{n}\mu (\iota _{\pi _{n}\omega
}(B(\xi ,r))) \\
&\leq &q^{n}C_{\ast }\lambda ^{-ns_{\omega }}(r+d(f^{n}o,\xi ))^{s_{\omega
}}=C_{\ast }(r+d(f^{n}o,\xi ))^{s_{\omega }}.
\end{eqnarray*}%
If $\delta =0$, taking the infimum over $n$ gives $\mu (B(o,\lambda r))\leq
C_{\ast }r^{s_{\omega }}$ for all $r>0$. Hence 
\begin{equation*}
C_{\ast }=\sup_{r>0}\frac{\mu (B(o,\lambda r))}{(\lambda r)^{s_{\omega }}}%
\leq \lambda ^{-s_{\omega }}C_{\ast }=\frac{C_{\ast }}{q},
\end{equation*}%
which contradicts $0<C_{\ast }<\infty $ and $q\geq 2$. Thus $\delta >0$.

By Theorems~\ref{thm:phase-limits} and~\ref{thm:phase-classification}, every
subsequential GH limit $Y$ is isometric to $(\mathcal{T},\rho_s/t_s)$ for
some $0\leq s<p_\omega$. Since $\rho_s/t_s$ is bi-Lipschitz equivalent to $d$
by Proposition~\ref{fib:phasezeros}, we have $\dim_{\mathrm{H}}Y=\dim_{%
\mathrm{B}}Y=s_\omega$ and $\mathcal{H}^{s_\omega}(Y)<\infty$. Moreover, $%
\mathcal{H}^{s_\omega}(Y)>0$ if and only if $M>0$, which proves the
assertion.
\end{proof}

\subsection{Spectral dimension}

Assume that $\lambda >1$. For $h=\rho _{s}$ or $h=\rho _{s}/t_{s}$,
Proposition~\ref{fib:phasezeros} and Lemma~\ref{lem:dim:mass} show that $(%
\mathcal{T},h)$ is a compact real tree and $\mu $ is a nonatomic probability
measure of full support. Let $\ell _{h}$ be the length measure on $(\mathcal{%
T},h)$. The measure $\ell _{h}$ vanishes on the set of leaves and satisfies $%
\ell _{h}([z,w])=h(z,w)$ for all $z,w\in \mathcal{T}$.

For a function $v$ absolutely continuous on every arc, let $|\nabla _{h}v|$
denote the absolute value of its derivative with respect to arc length. It
is defined $\ell _{h}$-almost everywhere and is independent of the
orientation of the arc. Following Athreya, Eckhoff and Winter~\cite{AEW13},
consider the Dirichlet form 
\begin{equation*}
\mathcal{E}_{h}(v,v):=\frac{1}{2}\int_{\mathcal{T}}|\nabla _{h}v|^{2}d\ell
_{h}\text{ on }L^{2}(\mathcal{T},\mu ).
\end{equation*}%
Its domain $\mathcal{D}_{h}$ consists of all continuous functions on $%
\mathcal{T}$ that are absolutely continuous on every arc and have finite
energy.

Write $\Vert \cdot \Vert _{2}$ for the norm in $L^{2}(\mathcal{T},\mu )$.
For $v\in \mathcal{D}_{h}$ and any finite family of pairwise disjoint arcs $%
[z_{i},w_{i}]$, the Cauchy--Schwarz inequality gives 
\begin{equation*}
\left( \sum_{i}|v(z_{i})-v(w_{i})|\right) ^{2}\leq 2\mathcal{E}%
_{h}(v,v)\sum_{i}h(z_{i},w_{i}).
\end{equation*}%
Thus each $v\in \mathcal{D}_{h}$\ is locally absolutely continuous in the
sense of \cite{AEW13}. Applying the estimate to a single arc shows that the
unit ball in the form norm $(\Vert v\Vert _{2}^{2}+\mathcal{E}%
_{h}(v,v))^{1/2}$ is equicontinuous, and uniformly bounded since $\min_{%
\mathcal{T}}|v|\leq \Vert v\Vert _{2}$. By the Arzel\`{a}--Ascoli theorem,
the embedding $\mathcal{D}_{h}\hookrightarrow L^{2}(\mathcal{T},\mu )$ is
compact. Hence the nonnegative Neumann Laplacian associated with $\mathcal{E}%
_{h}$ has compact resolvent.

Let $\mathcal{N}_{h}(x)$ denote the number of its eigenvalues in $[0,x]$
counted with multiplicity. The spectral dimension of $(\mathcal{T},h,\mu )$
is defined, whenever the limit exists, by 
\begin{equation*}
d_{\mathrm{sp}}(\mathcal{T},h,\mu ):=2\lim_{x\rightarrow \infty }\frac{\log 
\mathcal{N}_{h}(x)}{\log x}.
\end{equation*}

\begin{corollary}
\label{cor:phase-spectrum} For every $0\leq s<H$, $\mathcal{N}_{\rho
_{s}/t_{s}}(x)\asymp x^{\log q/\log (q\lambda )}$ as $x\rightarrow \infty ,$
where the comparison constants are independent of $s$. In particular, $d_{%
\mathrm{sp}}(\mathcal{T},\rho _{s}/t_{s},\mu )=2\log q/\log (q\lambda
)=2s_{\omega }/(1+s_{\omega }).$
\end{corollary}

\begin{proof}
Write $N_{s}:=\mathcal{N}_{\rho _{s}}$. By (\ref{eq:phasecopy}), $\rho
_{s}(\iota _{a}z,\iota _{a}w)=\lambda ^{-1}\rho _{s-1}(z,w)$ for $a\in
\Sigma ,$\ $z,w\in \mathcal{T}.$ For $v\in C(\mathcal{T})$, let $%
v_{a}:=v\circ \iota _{a}$. It follows from (\ref{eq:tree-copies}) that a
tuple $(v_{a})_{a\in \Sigma }$ of continuous functions defines a unique $%
v\in C(\mathcal{T})$ if and only if the values $v_{a}(o)$ agree. Since arcs
between distinct copies split at $\xi $, $v$ is absolutely continuous on
every arc if and only if each $v_{a}$ is.

For such a function $v$ and any Borel set $B\subset \mathcal{T}$, the change
of arc length under $\iota _{a}$ gives $\ell _{\rho _{s}}(\iota
_{a}B)=\lambda ^{-1}\ell _{\rho _{s-1}}(B)$ and $|\nabla _{\rho _{s}}v|\circ
\iota _{a}=\lambda |\nabla _{\rho _{s-1}}v_{a}|$ $\ell _{\rho _{s-1}}$-a.e.
Integration over the copies and (\ref{eq:mea-sf}) imply 
\begin{equation*}
\mathcal{E}_{\rho _{s}}(v,v)=\lambda \sum_{a\in \Sigma }\mathcal{E}_{\rho
_{s-1}}(v_{a},v_{a}),\text{ }\Vert v\Vert _{2}^{2}=q^{-1}\sum_{a\in \Sigma
}\Vert v_{a}\Vert _{2}^{2}.
\end{equation*}%
Consequently, $v\mapsto (v_{a})_{a\in \Sigma }$ identifies $\mathcal{D}%
_{\rho _{s}}$ with the subspace 
\begin{equation*}
\left\{ (v_{a})_{a\in \Sigma }\in \bigoplus_{a\in \Sigma }\mathcal{D}_{\rho
_{s-1}}:v_{a}(o)=v_{b}(o)\ \text{for all }a,b\in \Sigma \right\} .
\end{equation*}%
The subspace has codimension $q-1$, since the values at $o$ can be
prescribed independently by constant functions.

Write $A:=q\lambda $. For $v\in \mathcal{D}_{\rho _{s}}$, the inequality $%
\mathcal{E}_{\rho _{s}}(v,v)\leq Ax\Vert v\Vert _{2}^{2}$ is equivalent to 
\begin{equation}
\sum_{a\in \Sigma }\mathcal{E}_{\rho _{s-1}}(v_{a},v_{a})\leq x\sum_{a\in
\Sigma }\Vert v_{a}\Vert _{2}^{2}.  \label{eq:preceding ineq}
\end{equation}%
Using the min--max principle, $N_{s}(Ax)$ is the largest dimension of a
subspace of $\bigoplus_{a\in \Sigma }\mathcal{D}_{\rho _{s-1}}$ on which (%
\ref{eq:preceding ineq}) holds and whose elements satisfy the matching
conditions $v_{a}(o)=v_{b}(o)$ for $a,b\in \Sigma .$ Without the matching
conditions the maximum is $qN_{s-1}(x)$, since the direct sum consists of $q$
identical forms. Imposing the $q-1$ conditions on a maximizing subspace
reduces its dimension by at most $q-1$. Hence 
\begin{equation}
qN_{s-1}(x)-(q-1)\leq N_{s}(Ax)\leq qN_{s-1}(x)\text{ for }x\geq 0.
\label{eq:phase-counting}
\end{equation}%
Iterating (\ref{eq:phase-counting}), we obtain 
\begin{equation*}
1+q^{k}(N_{s-k}(x)-1)\leq N_{s}(A^{k}x)\leq q^{k}N_{s-k}(x)\text{ for }k\geq
0.
\end{equation*}%
Since $\mu $ is nonatomic, $L^{2}(\mathcal{T},\mu )$ is infinite
dimensional. Compactness of the resolvent thus implies that $%
N_{s}(x)\rightarrow \infty $ for every $s$. We may choose $x_{0}>0$ and $%
C<\infty $ such that $2\leq N_{s}(x_{0})\leq C$ for all $s$. For $%
A^{k}x_{0}\leq x<A^{k+1}x_{0}$, by monotonicity we have 
\begin{equation*}
q^{k}\leq N_{s}(A^{k}x_{0})\leq N_{s}(x)\leq N_{s}(A^{k+1}x_{0})\leq
Cq^{k+1}.
\end{equation*}%
Hence $N_{s}(x)\asymp x^{\log q/\log A}$ as $x\rightarrow \infty $.

Replacing $\rho _{s}$ by $\rho _{s}/t_{s}$ multiplies the energy by $t_{s}$
and leaves the $L^{2}(\mu )$ norm unchanged. Thus 
\begin{equation*}
\mathcal{N}_{\rho _{s}/t_{s}}(x)=N_{s}(x/t_{s})\asymp x^{\log q/\log
(q\lambda )}
\end{equation*}%
uniformly in $s$.
\end{proof}

\section{Examples}

Unless otherwise stated, we take $G=K_{2}$ on $\Sigma =\{0,1\}$ throughout
this section.

\begin{example}
\label{ex:period-nine-shift} Let $\omega $ and $\eta =\sigma \omega $ be as
in (\ref{eq:nine-words}). Write $\varphi :=(1+\sqrt{5})/2$ and let $L$ be
the unique solution of $x^{7}(x^{2}-2)=1$ in $(\sqrt{2},\infty )$. Then $%
(p_{\omega },\lambda _{\omega })=(3,\varphi ^{1/3})$ and\ $(p_{\eta
},\lambda _{\eta })=(1,L).$
\end{example}

\begin{proof}
Set $\tau :=(\omega _{3j})_{j\geq 1}=(100)^{\infty }$. Since $\mathfrak{g}%
(\tau )=\mathfrak{g}(\eta )=1$, by Corollary~\ref{gpos:positive} we have $%
\lambda _{\tau },\lambda _{\eta }>1$. For $(\theta ,m)\in \{(\tau ,3),(\eta
,9)\}$, define 
\begin{equation*}
b_{j}(\theta ):=\frac{\overline{\rho }_{\theta }(\theta ,\sigma ^{j}\theta )%
}{\overline{\rho }_{\theta }(\theta ,\sigma \theta )}\text{ for }j\geq 1.
\end{equation*}%
The denominator is positive by Corollary~\ref{cor:phase-average}. Since $%
\theta _{1}\neq \theta _{2}$ and $\sigma ^{m}\theta =\theta $, applying (\ref%
{eq:dis-form}) to $(\theta ,\sigma \theta )$ and $(\theta ,\sigma
^{m-1}\theta ),$ we obtain $b_{2}(\theta )=\lambda _{\theta }-1$ and $%
b_{m-1}(\theta )=\lambda _{\theta }^{-1}.$

For $\tau $ we obtain $\lambda _{\tau }-1=b_{2}(\tau )=\lambda _{\tau }^{-1}$%
, and hence $\lambda _{\tau }=\varphi $. Since $\omega =00\tau _{1}\,00\tau
_{2}\cdots $ and each row of $P_{00}$ has sum one, it follows from
Proposition~\ref{mu:paddinggrowth} that $\lambda _{\omega }=\max \{\func{spr}%
P_{00},\lambda _{\tau }^{1/3}\}=\varphi ^{1/3}.$

For $j\in \{2,4,6\}$, the words $\eta $ and $\sigma ^{j}\eta $ begin with $%
01 $ and $00$, respectively. Two applications of (\ref{eq:dis-form})
therefore give $b_{j+2}(\eta )=\lambda _{\eta }^{2}b_{j}(\eta )-b_{2}(\eta
). $ Iterating from $j=2$, we obtain 
\begin{equation*}
\lambda _{\eta }^{-1}=b_{8}(\eta )=(\lambda _{\eta }^{6}-\lambda _{\eta
}^{4}-\lambda _{\eta }^{2}-1)(\lambda _{\eta }-1).
\end{equation*}%
It follows that $\lambda _{\eta }^{7}(\lambda _{\eta }^{2}-2)=1$, and hence $%
\lambda _{\eta }>\sqrt{2}$. The function $x\mapsto x^{7}(x^{2}-2)$ increases
strictly from zero to infinity on $(\sqrt{2},\infty )$, so $\lambda _{\eta
}=L$.

As $\mathfrak{g}(\omega )=3$ and $\mathfrak{g}(\tau )=\mathfrak{g}(\eta )=1$%
, (\ref{eq:least-phase-index}) gives $p_{\omega }=3p_{\tau }=3$ and $p_{\eta
}=1$. Since $\varphi ^{1/3}<\sqrt{2}<L$, using Theorem~\ref{thm:dimensions}
we have 
\begin{equation*}
s_{\omega }=\frac{3\log 2}{\log \varphi }>\frac{\log 2}{\log L}=s_{\eta }.
\end{equation*}%
Corollary~\ref{cor:phase-spectrum} gives the same strict inequality for the
spectral dimensions.
\end{proof}

We next consider eventually periodic control words arising from level
Schreier graphs. Let $w,v\in\Sigma^\ast\setminus\{\varnothing\}$ have
distinct last letters. Set $k:=|w|$, $m:=|v|$ and $\omega:=wv^\infty$.

Regard $\Sigma ^{\ast }$ as the binary tree rooted at $\varnothing $ with
edges $\{t,ta\}$ for $t\in \Sigma ^{\ast }$ and $a\in \Sigma $. The group $%
K(w,v)$ of Bartholdi and Nekrashevych~\cite{BN08} is generated by the
automorphisms $s_{0},\ldots ,s_{k+m-1}$ of this rooted tree defined
recursively by 
\begin{equation*}
\begin{aligned} &s_0(at)=(1-a)t,\\
&s_{j+1}(\omega_{j+1}t)=\omega_{j+1}s_j(t) &&\text{for }0\leq j<k+m,\\
&s_i(at)=at &&\text{for }1\leq i<k+m,\ i\neq k,\ a\neq\omega_i, \end{aligned}
\end{equation*}%
where $a\in \Sigma $, $t\in \Sigma ^{\ast }$ and $s_{k+m}:=s_{k}$. Since $%
\omega _{k}\neq \omega _{k+m}$, the cases $j=k-1$ and $j=k+m-1$ specify the
action of $s_{k}$ on the two branches at the root.

For $n\geq 0$, let $\Gamma _{n}(w,v)$ be the simple undirected level-$n$
Schreier graph on $V_{n}$ with edge set 
\begin{equation*}
E(\Gamma _{n}(w,v)):=\left\{ \{x,s_{i}(x)\}:x\in V_{n},\text{ }0\leq i<k+m,%
\text{ }s_{i}(x)\neq x\right\} .
\end{equation*}%
Write $d_{\Gamma _{n}(w,v)}$ for its shortest-path metric with unit edge
lengths.

\begin{proposition}
\label{sch:reversal} For every $n\geq 0$, the reversal map 
\begin{equation*}
R_{n}:V_{n}\longrightarrow V_{n},\text{ }R_{n}(x_{1}\cdots
x_{n}):=x_{n}\cdots x_{1},
\end{equation*}%
is a graph isomorphism from $\Gamma _{n}(w,v)$ onto $G_{n}^{\omega }$.
\end{proposition}

\begin{proof}
The assertion holds for $n=0,1$ with the convention $R_{0}(\varnothing
)=\varnothing .$ Suppose that it holds for some $n\geq 1$ and write $%
A_{n}:=R_{n}(r_{n}^{\omega })=\omega _{n}\cdots \omega _{1}.$ By Bondarenko~%
\cite[Proposition~4]{Bondarenko04}, after loops are deleted and edge labels
are omitted, the map $x\mapsto xa$ identifies $\Gamma _{n}(w,v)$ with the
subgraph of $\Gamma _{n+1}(w,v)$ induced by $V_{n}a$ for each $a\in \Sigma $%
. The unique edge joining the two copies is $\{A_{n}0,A_{n}1\}$.

Since $R_{n+1}(xa)=aR_{n}(x)$ and $R_{n+1}(A_{n}a)=ar_{n}^{\omega },$ the
induction hypothesis implies that $R_{n+1}$ maps each copy on $V_{n}a$
isomorphically onto the copy of $G_{n}^{\omega }$ on $aV_{n}$. It maps the
connecting edge to $\{0r_{n}^{\omega },1r_{n}^{\omega }\}$, the unique edge
joining $0V_{n}$ and $1V_{n}$ in $G_{n+1}^{\omega }$ by Definition~\ref%
{def:substitution}. This completes the induction.
\end{proof}

By Proposition~\ref{sch:reversal}, 
\begin{equation*}
d_{\Gamma _{n}(w,v)}(x,y)=d_{n}^{\omega }(R_{n}x,R_{n}y)\text{ for }x,y\in
V_{n}\text{ and }n\geq 0.
\end{equation*}%
Thus for every $n\geq 1$, the graph $\Gamma _{n}(w,v)$ equipped with its
diameter-normalized shortest-path metric is isometric to $\mathsf{X}%
_{n}^{\omega }$. By Theorem~\ref{thm:main}, the normalized level Schreier
graphs converge in GH if and only if $\mathfrak{g}(\omega )=1$, in which
case the limit is $(\mathcal{T}_{\omega },d_{\omega })$.

\begin{example}
\label{ex:equal-dimension-phases} The groups $K(00,01)$ and $K(0100,01)$
have respective control words 
\begin{equation*}
u:=00(01)^{\infty }=0001(01)^{\infty },\text{ }u^{\prime }:=0100(01)^{\infty
}.
\end{equation*}%
Thus $u^{\prime }$ is obtained from $u$ by interchanging the second and
fourth letters. Although $\mathfrak{g}(u)=\mathfrak{g}(u^{\prime })=2$, the
normalized level Schreier graphs of $K(00,01)$ and $K(0100,01)$ have two and
four subsequential GH limits up to isometry, respectively.
\end{example}

\begin{proof}
Write $\zeta :=0111\cdots $ and $\chi :=10111\cdots $. Then 
\begin{equation*}
u=0\zeta _{1}\,0\zeta _{2}\cdots ,\text{ }u^{\prime }=0\chi _{1}\,0\chi
_{2}\cdots ,\text{ }\chi =1\zeta _{1}\,1\zeta _{2}\cdots .
\end{equation*}%
By Proposition~\ref{de:lambda2}, $\lambda _{\zeta }=2$. Since $\mathcal{P}%
_{2}=\{(0,1)\}$ and $P_{0}=P_{1}=(1)$, by Proposition~\ref{mu:paddinggrowth}
we have 
\begin{equation*}
\lambda _{u}=\lambda _{\chi }=\lambda _{\zeta }^{1/2}=\sqrt{2}\text{ and }%
\lambda _{u^{\prime }}=\lambda _{\chi }^{1/2}=2^{1/4}.
\end{equation*}

By direct inspection, we have $\mathfrak{g}(u)=\mathfrak{g}(u^{\prime })=%
\mathfrak{g}(\chi )=2$, $\mathfrak{g}(\zeta )=1.$ It follows from (\ref%
{eq:least-phase-index})\ that $p_{u}=p_{\chi }=2p_{\zeta }=2,$ $p_{u^{\prime
}}=2p_{\chi }=4.$

Fix $\theta \in \{u,u^{\prime }\}$. By (\ref{eq:conve-kL}) and Theorem~\ref%
{thm:phase-classification}, the $p_\theta$ residue classes modulo $p_\theta$
yield pairwise nonisometric GH limits. By Proposition~\ref{sch:reversal},
these correspond to the even and odd levels for $K(00,01)$ and to the four
residue classes modulo $4$ for $K(0100,01)$.

Since $\lambda _{\theta }=2^{1/p_{\theta }}$, Theorem~\ref{thm:dimensions}
and Corollary~\ref{cor:phase-spectrum} imply that for every phase limit $Y$
of $\theta $, 
\begin{equation*}
(\dim _{\mathrm{H}}Y,\dim _{\mathrm{B}}Y,d_{\mathrm{sp}})=\left( p_{\theta
},p_{\theta },\frac{2p_{\theta }}{1+p_{\theta }}\right) =%
\begin{cases}
(2,2,4/3), & \theta =u, \\ 
(4,4,8/5), & \theta =u^{\prime }.%
\end{cases}%
\qedhere
\end{equation*}
\end{proof}

To relate the diameter growth rates in Example~\ref%
{ex:equal-dimension-phases} to core entropy, we count closed walks in $%
\mathcal{G}_\omega$. The following lemma holds for every finite alphabet $%
\Sigma$ with $|\Sigma|\geq2$.

\begin{lemma}
\label{lem:closed-walk-growth} For $\omega\in\Omega$ and $n\geq1$, let $%
a_n(\omega)$ denote the number of closed directed walks of length $n$ in $%
\mathcal{G}_\omega$. Then 
\begin{equation*}
\limsup_{n\to\infty}a_n(\omega)^{1/n} = 
\begin{cases}
0, & \omega\text{ constant}, \\ 
\lambda_\omega, & \omega\text{ nonconstant}.%
\end{cases}%
\end{equation*}
\end{lemma}

\begin{proof}
Recall that $S_{n}:=\{(0,j):1\leq j\leq n\}.$\ Every closed directed walk of
length $n\geq 1$ contains an edge $(i,j)\rightarrow (0,i+1)$, since all
other edges increase the second coordinate. Since the first coordinate
increases by at most one per step, $i\leq n-1$. Thus the walk meets $S_{n}$.
Counting at most $n$ distinct cyclic permutations of each closed walk
starting in $S_{n}$, we obtain 
\begin{equation*}
a_{n}(\omega )\leq n\sum_{v\in S_{n}}(\mathcal{A}^{n}\mathbf{1})(v)\leq
n^{2}\Vert \mathcal{A}^{n}\Vert .
\end{equation*}%
By Proposition~\ref{lem:growth}, $\limsup_{n\rightarrow \infty }a_{n}(\omega
)^{1/n}\leq \lambda _{\omega }.$

If $\omega $ is constant, then every edge increases the second coordinate,
and hence $a_{n}(\omega )=0$ for all $n\geq 1$. Otherwise, let $p:=\min
\{j\geq 2:\omega _{j}\neq \omega _{1}\}$. As in the proof of Lemma~\ref%
{gpos:firstlayer}, there is a directed walk of length $p-j$ from $%
s_{j}=(0,j) $ to $s_{p-j}$ for every $1\leq j<p$. Taking $j=1$ and $j=p-1$
successively gives a closed walk of length $p$. Hence $a_{kp}(\omega )\geq 1$
for all $k\geq 1$, which proves the assertion when $\lambda _{\omega }=1$.

Suppose $\lambda _{\omega }>1$. Let $M\in \mathbb{N}$ satisfy $\delta
_{M}<\lambda _{\omega }$ and write $r:=\lambda _{\omega }^{-1}$. By
Proposition~\ref{prop:finite-renewal}, $\gamma (t):=\func{spr}\mathcal{F}%
_{M}(t)<1$ for $0<t<r$ and $\gamma (t)\rightarrow 1$ as $t\uparrow r$.
Taking traces in (\ref{eq:compressed-resolvent}), we have 
\begin{equation*}
M+\sum_{n\geq 1}a_{n}(\omega )t^{n}\geq \sum_{v\in S_{M}}\sum_{n\geq 0}t^{n}(%
\mathcal{A}^{n}\mathbf{1}_{\{v\}})(v)=\func{tr}((\mathcal{I}_{S_{M}}-%
\mathcal{F}_{M}(t))^{-1})\geq \frac{1}{1-\gamma (t)}.
\end{equation*}%
The last inequality follows from the Perron--Frobenius theorem and the fact
that $\func{Re}((1-\zeta )^{-1})>0$ whenever $|\zeta |<1$. Letting $%
t\uparrow r$ gives 
\begin{equation*}
\limsup_{n\rightarrow \infty }a_{n}(\omega )^{1/n}\geq r^{-1}=\lambda
_{\omega }
\end{equation*}%
by the Cauchy--Hadamard formula.
\end{proof}

\begin{remark}[Core entropy]
\label{rem:core-entropy} A \emph{labeled wedge}~\cite{Tiozzo16} assigns to
each pair $(k,\ell )\in \mathbb{N}^{2}$ with $k<\ell $ a label $N$
(non-separated) or $S$ (separated). Its directed graph has these pairs as
vertices. The set of out-neighbors of $(k,\ell )$ is 
\begin{equation*}
\begin{cases}
\{(k+1,\ell +1)\}, & \text{for label }N, \\ 
\{(1,k+1),(1,\ell +1)\}, & \text{for label }S.%
\end{cases}%
\end{equation*}%
For $\omega \in \Omega $, let $W_{\omega }$ label $(k,\ell )$ by $S$ if and
only if $\omega _{k}\neq \omega _{\ell }$. By (\ref{eq:transitions}), the
map $(i,j)\mapsto (i+1,j+1)$ is an isomorphism from $\mathcal{G}_{\omega }$
onto the directed graph of $W_{\omega }$ with the edge labels omitted.

For a rational external angle $\theta \in (0,1)$, set $x_{j}(\theta
):=2^{j-1}\theta \func{mod}1$ for $j\geq 1$ and $I_{\theta }:=(\theta
/2,(\theta +1)/2)$. In the labeled wedge associated with $\theta $ by Tiozzo~%
\cite{Tiozzo16}, a pair $(k,\ell )$ is separated precisely when one of $%
x_{k}(\theta ),x_{\ell }(\theta )$ lies in $I_{\theta }$ and the other in
the complementary open arc. Suppose that the orbit avoids $\partial
I_{\theta }$. Then this labeled wedge coincides with $W_{\omega }$, where $%
\omega _{j}:=\mathbf{1}_{\{x_{j}(\theta )\notin I_{\theta }\}}$ for $j\geq
1. $

Let $h(\theta )$ denote the core entropy of the postcritically finite
quadratic polynomial $f_{\theta }$ associated with $\theta $, that is, the
topological entropy of the restriction of $f_{\theta }$ to its Hubbard tree.
If $\omega $ is nonconstant, Tiozzo's formula~\cite{Tiozzo16} and Lemma~\ref%
{lem:closed-walk-growth} give $h(\theta )=\log \lambda _{\omega }.$

By direct iteration, we obtain 
\begin{equation*}
\begin{aligned} (12x_j(1/12))_{j\geq1} &=(1,2,\overline{4,8}),\\
(80x_j(33/80))_{j\geq1} &=(33,66,52,24,\overline{48,16,32,64}), \end{aligned}
\end{equation*}%
where the overline denotes periodic repetition. Neither orbit meets a
partition endpoint. The respective words are $u$ and $u^{\prime }$, and
hence Example~\ref{ex:equal-dimension-phases} gives $h(1/12)=\frac{1}{2}\log
2$ and $h(33/80)=\frac{1}{4}\log 2.$
\end{remark}

\section*{Competing Interests}

The author declares no conflicts of interest.

\section*{Use of generative AI}

During preparation of this manuscript, the author used ChatGPT (OpenAI) to
assist with language revision. Responsibility for the mathematical
arguments, citations, and final text rests with the author.

\end{document}